\documentclass[a4paper]{article}
\usepackage[top=25truemm,bottom=25truemm,left=20truemm,right=20truemm]{geometry}
\usepackage{amsmath,amsthm,amsfonts,amssymb,stmaryrd,indentfirst,tabularray,makecell,hhline,comment,mathtools,xcolor}
\usepackage[mathscr]{euscript}
\usepackage[shortlabels]{enumitem}
\usepackage[labelfont=rm]{caption}
\usepackage{titlesec}
\usepackage{tikz-cd}
\usepackage{pdfpages}

\usepackage{tikz}
\usetikzlibrary{calc, math, external}

\usepackage{url}
\usepackage[backref]{hyperref}
\hypersetup{
    colorlinks = true,
    linkcolor = [rgb]{0.3,0.55,0.25},
    citecolor = [rgb]{0.164,0.39,0.77},
    urlcolor = [rgb]{0.7,0.2,0.4}
}

\DeclareMathOperator{\id}{id}
\DeclareMathOperator{\Ker}{Ker}

\DeclareMathOperator{\ad}{ad}
\DeclareMathOperator{\Aut}{Aut}

\theoremstyle{plain}
\newtheorem{theorem}{Theorem}
\newtheorem*{theorem*}{Theorem}
\newtheorem{proposition}[theorem]{Proposition}
\newtheorem{lemdef}[theorem]{Lemma-Definition}
\newtheorem{lemma}[theorem]{Lemma}
\newtheorem{corollary}[theorem]{Corollary}

\theoremstyle{definition}
\newtheorem{definition}[theorem]{Definition}
\newtheorem{remark}[theorem]{Remark}

\newtheorem{notation}[theorem]{Notation}
\newtheorem{question}[theorem]{Question}

\numberwithin{theorem}{section}
\everymath{\displaystyle}
\allowdisplaybreaks

\titleformat{\section}{\large\scshape}{\thesection.}{3pt}{}
\titleformat{\subsection}{\scshape}{\thesubsection}{3pt}{}

\usepackage{titling}  
\pretitle{
	\begin{center}\Large\bfseries
}
\posttitle{
	\end{center}\ \\[-20pt]
}
\preauthor{
	\begin{center}\large
}
\postauthor{
	\end{center}\ \\[-60pt]
}

\newcommand{\strand}[3][1]{
	\draw[line width = 3.7*\linewidth, color = white] (#2*\braidwidth,\bottom) to[out=-90, in=90] (#3*\braidwidth,\bottom-\braidlength*#1);
	\draw[line width = \linewidth]  (#2*\braidwidth,\bottom) to[out=-90, in=90] (#3*\braidwidth,\bottom-\braidlength*#1);
}

\newcommand{\pow}[4]{
	\foreach \x in {#1} {
		\strand[0.6]{\x}{\x}
	}
	\draw[line width = \linewidth]  (#2*\braidwidth, \bottom - \braidlength*0.3) -- (#3*\braidwidth, \bottom - \braidlength*0.3);
	\node at (#2*\braidwidth*0.5 + #3*\braidwidth*0.5, \bottom - \braidlength*0.6) {$\scriptstyle #4$};
	\tikzmath{
		\bottom = \bottom - \braidlength*0.6;
	}
}

\newcommand{\br}[1]{
	\foreach \x/\y in {#1} {
		\strand{\x}{\y}
	}
	\tikzmath{
		\bottom = \bottom - \braidlength;
	}
}

\newcommand{\pp}[1]{
	\foreach \x [count = \i] in {#1} {
		\node at (\i*\braidwidth,\bottom - 0.15) {$\scriptstyle\mathstrut\x$};
	}
	\tikzmath{
		\bottom = \bottom - 0.3;
	}
}

\newcommand{\braid}[2][1]{
	\raisebox{-.5\height + 3pt}{
		\begin{tikzpicture}
			\tikzmath{
				\linewidth = 0.8;
				\braidwidth = 0.4;
				\braidlength = #1*0.65;
				\bottom = 0;
			}
			#2
		\end{tikzpicture}
	}
}

\title{Gluing Constructions of Higher Genus Associators}
\author{Benjamin ENRIQUEZ \thanks{Institut de Recherche Math\'ematique Avanc\'ee, UMR 7501, Universit\'e de Strasbourg et CNRS. 7 rue Ren\'e Descartes, 67000 Strasbourg, France. E-mail: \texttt{enriquez(at)math.unistra.fr}}\\Toyo TANIGUCHI \thanks{Graduate School of Mathematical Sciences, The University of Tokyo. 3-8-1, Komaba, Meguro-ku, Tokyo, 153-8914, Japan. E-mail: \texttt{toyo(at)ms.u-tokyo.ac.jp}}}
\date{}

\begin{document}
\maketitle

\begin{abstract}
\noindent In this paper, we present several maps between the torsors of higher genus associators, each corresponding to a gluing of surfaces along the boundary. This gives a way to inductively construct higher genus associators starting at genus 0, extending the construction of an elliptic associator by one of the authors in genus 1.
\end{abstract}

\noindent{\textit{MSC2020: 16T25, 17B65, 17B70, 18M75, 20F36, 20F40, 57K20, 57M05}

\setcounter{tocdepth}{1}
\tableofcontents

\section{Introduction}

The subject of associators started with the work of Drinfeld \cite{drinfeld}, motivated by formal quantization problems, and closely related with 1-formality for braid groups in genus 0. This work was later formalized in operadic language by Bar-Natan \cite{barnatan} and Fresse \cite{fresse}. Since then, it has found numerous applications in mathematics (see a review in \cite{willwacher}). Associators form a bi-torsor $\mathbf{Ass}$ over the (pro-unipotent) Grothendieck--Teichm\"uller group $\mathbf{GT}(-)$ and its graded variant $\mathbf{GRT}$ in the category of affine $\mathbb{Q}$-schemes (the dual category of commutative $\mathbb{Q}$-algebras); more precisely, $\mathbf{Ass}$ is a $\mathbb{Q}$-scheme, the groups $\mathbf{GT}(-)$ and $\mathbf{GRT}$ are $\mathbb{Q}$-group schemes, and for any commutative $\mathbb{Q}$-algebra $\mathbb{K}$, the set of $\mathbb{K}$-points $\mathbf{Ass}(\mathbb{K})$ is a bitorsor over $\mathbf{GT}(\mathbb{K})$ and $\mathbf{GRT}(\mathbb{K})$.

Generalizations of this theory corresponding to braid groups on genus $g\geq 1$ surfaces in the framework of bi-torsors in the category of affine $\mathbb{Q}$-schemes were then gradually introduced. In \cite{cee} and \cite{elliptic}, it was introduced the notion of elliptic associators corresponding to the $g=1$ case, based on work on 1-formality of braid groups for that genus and categorical considerations. Then, in \cite{gonzalez}, a notion of genus $g$ associators was proposed, based on the extension of the operadic formalism for \cite{fresse} to the context of modules over operads of (infinitesimal) braid groups in genus $g$. In \cite{ciw}, a similar such notion was also proposed, also based on modules over operads, originating in rational homotopy theory. In \cite{felder}, a proposal was made for the genus $g$ version of $\mathbf{GRT}$. It should be pointed out that these notions are not yet related with one another; however, in Section \ref{sec:equiv}, we show that the $\mathbb{Q}$-scheme $\mathbf{Ass}_1$ of genus 1 associators from \cite{gonzalez} and $\mathbf{Ell}$ of elliptic associators from \cite{elliptic} are naturally identified.

In this work, we will exclusively work with the notion from \cite{gonzalez}, which we call \emph{Gonzalez--Drinfeld associators}; the $\mathbb{Q}$-scheme of associators in this theory will be denoted $\mathbf{Ass}_g$, and that of Drinfeld associators by $\mathbf{Ass}$. There are forgetful maps $\mathbf{Ass}_g \to \mathbf{Ass}$ and $\mathbf{Ell} \to \mathbf{Ass}$; whereas the latter was known to be surjective (see \cite{elliptic}), the surjectivity of the former was not proved in \cite{gonzalez}. We also have the genus $g$ version of GT groups $\mathbf{GT}_g(-)$ and $\mathbf{GRT}_g$.

The purpose of this paper is to construct maps between $\mathbf{Ass}_g$ for various $g\geq 0$. Our main result (Theorems \ref{thm:inductive}, \ref{thm:torsorind}, \ref{thm:fusion} and \ref{thm:torsorfus}) is that there are maps of $\mathbb{Q}$-schemes
\[
	I_g\colon \mathbf{Ass}_g \to \mathbf{Ass}_{g+1},\quad I_{g,h}\colon \mathbf{Ass}_g \times_{\mathbf{Ass}} \mathbf{Ass}_h \to \mathbf{Ass}_{g+h}
\]
of bi-torsors, both over $\mathbf{Ass}$. The first map corresponds to the map obtained in \cite{cee} and \cite{elliptic} in the case of $g = 0$ under the identifications $\mathbf{Ass} = \mathbf{Ass}_0$ and $\mathbf{Ass}_1 = \mathbf{Ell}$. Let $\Sigma_{g,n}$ be a connected oriented surface of genus $g$ with $n$ punctures. Then, these maps correspond, in a sense which can be made precise (see Theorem \ref{thm:mg}), to the gluing maps
\[	
	\Sigma_{g,2} \to \Sigma_{g+1,0}\quad\mbox{and}\quad\Sigma_{g,1} \times \Sigma_{h,1} \to \Sigma_{g+h,0}.
\]
These maps can be combined to construct several maps of the form $\mathbf{Ass} \to \mathbf{Ass}_g$ over $\mathbf{Ass}$, thus showing the surjectivity of the forgetful map $\mathbf{Ass}_g \to \mathbf{Ass}$ and therefore of the map $\mathbf{GT}_g(-) \to \mathbf{GT}(-)$ of group schemes.

Throughout the paper, we work on a fixed commutative $\mathbb{Q}$-algebra $\mathbb{K}$. However, all the constructions are functorial in $\mathbb{K}$ and fits in the language of schemes mentioned above. As a result, the set $\mathbf{Ass}_g(\mathbb{K})$ of $\mathbb{K}$-points is non-empty for any $\mathbb{Q}$-algebra $\mathbb{K}$. It should be remarked that the second-named author showed that $\mathbf{Ass}_g(\mathbb{C})$ is non-empty in \cite{fkzb}. By a similar discussion given by Drinfeld \cite{drinfeld}, we can deduce that $\mathbf{Ass}_g(\mathbb{K})$ is (abstractly) non-empty for any such $\mathbb{K}$ as well; however, having the morphisms $I_g$ and $I_{g,h}$ further clarifies \emph{how} they are non-empty.

In \cite{nakamura2, nakamura1}, Nakamura constructed a splitting of the exact sequence
\begin{align}\label{eq:nakamura}
	1 \to \hat \Gamma_g^1 = \pi_1(M_{g,1} / \overline{\mathbb{Q}}) \to \pi_1(M_{g,1}/\mathbb{Q}) \to G_\mathbb{Q} \to 1
\end{align}
of profinite groups, based on a particular component at infinity of the boundary $\partial \overline{M_{g,1}}$ of the moduli space $M_{g,1}$ of genus $g$ curves with one marked point. On the other hand, a splitting of the surjective morphism $\mathbf{GT}_g(\mathbb{Q}_l) \to \mathbf{GT}(\mathbb{Q}_l)$ is given by the sequence of maps
\[
	\mathbf{GT}(-) = \mathbf{GT}_0(-) \xrightarrow{J_0} \mathbf{GT}_1(-) \xrightarrow{J_1}  \cdots \to \mathbf{GT}_g(-),
\]
given in Theorem \ref{thm:torsorind}. One should expect that pro-finite and pro-$l$ analogues of the forgetful map $\mathbf{GT}_g(-) \to \mathbf{GT}(-)$ of pro-algebraic groups can be constructed, that analogues of the constructions of this paper would give splittings of these morphisms, and that all these split morphisms would be related with each other by the standard path
\[
	\eqref{eq:nakamura} \to (\mbox{pro-finite GT groups}) \to (\mbox{pro-}l \mbox{ GT groups}) \to (\mbox{pro-unipotent GT groups over } \mathbb{Q}_l).
\]
For elliptic associators, a map of split exact morphisms $\eqref{eq:nakamura} \to (\mbox{pro-finite GT groups})$ was constructed in Theorem 8.4 of \cite{elliptic}.

Finally, as an auxiliary result, we will show that the discrete Grothendieck--Teichm\"uller group $\mathbf{GT}_g$ is isomorphic to the extended mapping class group in Proposition \ref{prop:mcgex}.\\

\noindent\textbf{Acknowledgements.} T.T.\ thanks Thomas Willwacher and Nariya Kawazumi for many helpful discussions on this subject. B.E.\ shows gratitude to Leila Schneps and Pierre Lochak. T.T.\ was supported by JSPS KAKENHI Grant Number 25KJ0734.\\

\noindent\textbf{Use of AI.} Generative AIs were minimally used only for the search of relevant literatures and well-known definitions or statements.\\

\section{Drinfeld--Kohno Lie Algebras} \label{sec:dkla}
\subsection{Framed Braids}
Let $\Sigma$ be a connected smooth surface, $M$ a finite set given with the discrete topology, and
\[
	\mathrm{Conf}_M(\Sigma) = \{ M \to \Sigma \mbox{ embeddings}\} \subset \Sigma^M
\]
be the configuration space of points on $\Sigma$ labelled by $M$. Define the \emph{framed configuration space} $\mathrm{Conf}^f_M(\Sigma)$ by the pull-back diagram
\[\begin{tikzcd}[cramped]
	\mathrm{Conf}^f_M(\Sigma) \arrow[r]\arrow[d] &(UT\Sigma)^M \arrow[d]\\
	\mathrm{Conf}_M(\Sigma) \arrow[r] & \Sigma^M
\end{tikzcd}\]
where $UT\Sigma = (T\Sigma\setminus 0_{T\Sigma}) / \mathbb{R}_{>0}$ is the unit tangent bundle over $\Sigma$.
The \emph{framed pure braid group} of $n$ points is defined by 
\[
	\mathrm{PB}^f_{\Sigma; M} = \pi_1(\mathrm{Conf}^f_M(\Sigma)).
\]
The choice of the base points are clarified later.

Let $D^2_I$ (resp. $\Sigma_{g,I}$) be the 2-disk (resp. connected oriented surface of genus $g$) with punctures labelled by another finite set $I$. We set
\begin{align*}
	\mathrm{PB}^f_{I;M} &= \mathrm{PB}^f_{D^2_I; M}\mbox{ and}\\
	\mathrm{PB}^f_{g,I; M} &= \mathrm{PB}^f_{\Sigma_{g,I}; M}.
\end{align*}
We also put $D^2 =D^2_\varnothing$ and $\Sigma_g = \Sigma_{g,\varnothing}$ and hence $\mathrm{PB}^f_{M} = \mathrm{PB}^f_{\varnothing; M}$ and $\mathrm{PB}^f_{g; M} = \mathrm{PB}^f_{g,\varnothing; M}$. We have the fibration
\[\begin{tikzcd}[cramped]
	\mathrm{Conf}^f_{M}(\Sigma_{g, I}) \arrow[r]& \mathrm{Conf}^f_{I\sqcup M}(\Sigma_g)\arrow[d]\\
	& \mathrm{Conf}^f_I(\Sigma_g)
\end{tikzcd}\]
where the vertical arrow is the map forgetting the points labelled by $M$. The homotopy exact sequence induces a (non-canonically split) exact sequence
\[
	1 \to \mathrm{PB}^f_{g,I; M} \to \mathrm{PB}^f_{g; I\sqcup M} \to \mathrm{PB}^f_{g; I} \to 1.
\]

In what follows, we introduce several variants of the \emph{Drinfeld--Kohno Lie Algebra} of infinitesimal braids $\mathfrak{t}^f_M$ and $\mathfrak{t}^f_{g,I;M}$ in terms of generators and relations. Nevertheless, it is instrumental to keep in mind that they may be obtained as the associated graded Lie algebras of these braid groups:
\begin{align}\label{eq:grpb}
	\mathfrak{t}^f_M \cong \mathrm{gr}(\mathrm{PB}^f_{M})\otimes_\mathbb{Z} \mathbb{K},\quad \mathfrak{t}^f_{g,I;M} \cong \mathrm{gr}^{\mathrm{PB}^f_{g; I\sqcup M}}(\mathrm{PB}^f_{g,I; M})\otimes_\mathbb{Z} \mathbb{K}.
\end{align}
Here, the former is with respect to the lower central series (LCS) on $\mathrm{PB}^f_{M}$, while the filtration on the latter is induced from the LCS on $\mathrm{PB}^f_{g; I\sqcup M}$ via the above-mentioned map $\mathrm{PB}^f_{g,I; M} \to \mathrm{PB}^f_{g; I\sqcup M}$. For the detail, see Corollary 1.34 of \cite{darnesuciu}.\\

\subsection{Variants of Drinfeld--Kohno Lie Algebras}

All Lie algebras below are over $\mathbb{K}$.

\begin{definition}\label{def:tfM}
Let $M$ be a finite set. The complete graded Lie algebra $\mathfrak{t}^f_M$ is generated by
\[
	t_{mn}\quad (m,n\in M)
\]
where $\deg(t_{mn}) = 2$, with the homogeneous relations given, for $m,n,p,q\in M$, by
\begin{align*}
\begin{aligned}
	&t_{mn} = t_{nm},\\
	&[t_{mn}, t_{pq}] = 0& &\mbox{if } \{m,n\}\cap\{p,q\}=\varnothing,\\
	&[t_{mn},t_{mp} + t_{np}] =  0.
\end{aligned}
\end{align*}
Then, $t_{mm}$ is central for any $m\in M$.
\end{definition}

Let $g\geq 0$ and $(V_g, \langle \cdot,\cdot\rangle)$ a symplectic free $\mathbb{K}$-module of rank $2g$. More concretely, $V_g \cong \mathbb{K}^{2g}$ is freely generated by the symbols $x^a, y^a$ for $1\leq a\leq g$ with the skew-symmetric pairing given by
\[
	\langle x^a,x^b\rangle = 0, \quad \langle y^a,y^b\rangle = 0 \quad \mbox{and}\quad \langle x^a,y^b\rangle = \delta_{ab}.
\]
for $1\leq a,b\leq g$, where $\delta_{ab}$ is Kronecker's delta.

\begin{definition}\label{def:tgM}
Let $M$ be a finite set. The complete graded Lie algebra $\mathfrak{t}_{g;M}^f$ is generated by 
\[
	t_{mn}\; (m,n\in M),\quad \mbox{and}\quad v_m\; (v\in V_g,\,m \in M)
\]
where $\deg(t_{mn}) = 2$ and $\deg(v_m) = 1$, with the homogeneous relations given, for any $m,n,p,q\in M$ and $v, w\in V_g$, by
\begin{align*}
&\begin{aligned}
	&t_{mn} = t_{nm},\\
	&[t_{mn}, t_{pq}] = 0& &\mbox{if } \{m,n\}\cap\{p,q\}=\varnothing,\\
	&[t_{mn},t_{mp} + t_{np}] =  0,\\
	&[v_m, w_n] = \langle v,w\rangle t_{mn}& &\mbox{if } m\neq n,\\
	&[v_p, t_{mn}] = 0& &\mbox{if } \{m,n\}\cap\{p\}=\varnothing,\\
	&[v_m + v_n, t_{mn}] = 0,
\end{aligned}\\
&\sum_{1\leq a\leq g} [x_m^a, y_m^a] + \sum_{r\in M\setminus\{m\}} t_{rm}= (g-1) t_{mm},
\end{align*}
and, furthermore, the map $V_g \to \mathfrak{t}_{g;M}^f\colon v \mapsto v_m$ is a linear map for each $m\in M$.
\end{definition}

When $M = \{1,\dotsc, s\}$ for $s\geq 0$, we simply denote them by $\mathfrak{t}^f_s$ and $\mathfrak{t}^f_{g; s}$.

\begin{notation}\label{not:subscript}
For finite sets $P$ and $Q$, we use shorthands such as
\[
	t_{PQ} = \sum_{p\in P, q\in Q} t_{pq} \quad\mbox{and}\quad z_P^Q = \sum_{p\in P, q\in Q} z^q_p.
\]
\end{notation}

\begin{lemdef}\label{lemdef:operadic_maps}
Let $M,M'$ be finite sets and $\phi\colon M' \to M$ be any map. We define the graded complete Lie algebra morphisms by
\begin{align*}
	&\phi^* \colon \mathfrak{t}^f_{M} \to \mathfrak{t}^f_{M'} &&\phi^* \colon \mathfrak{t}^f_{g;M} \to \mathfrak{t}^f_{g;M'}\\
	&t_{mn} \mapsto t_{\phi^{-1}(m)\phi^{-1}(n)}, &&t_{mn} \mapsto t_{\phi^{-1}(m)\phi^{-1}(n)},\\
	&& &v_m \mapsto v_{\phi^{-1}(m)},
\end{align*}
which we call the \emph{operadic map} associated with $\phi$. We have $(\phi\circ \psi)^* = \psi^*\circ \phi^*$ for composable $\phi$ and $\psi$.
\end{lemdef}
\begin{proof}
This is straightforward.
\end{proof}
In particular, by taking a bijection $\phi\colon M \to M$, the symmetric group $S_M$ acts on $\mathfrak{t}^f_M$ and $\mathfrak{t}^f_{g; M}$ as a permutation of subscripts.\\

Let $I$ and $M$ be finite sets. Parallel to braid groups, we have a morphism
\[
	\varepsilon_{I,M}\colon \mathfrak{t}^f_{I\sqcup M} \to \mathfrak{t}^f_{I}\quad\mbox{and}\quad\varepsilon_{I,M}\colon \mathfrak{t}^f_{g; I\sqcup M} \to \mathfrak{t}^f_{g;I}
\]
of Lie algebras given as the operadic map associated with the inclusion $I \to I\sqcup M$ (see Lemma-Definition \ref{lemdef:operadic_maps}). We want to study the kernels of these morphism, and in this virtue, we next introduce Lie algebras $\mathfrak{t}^f_{I;M}$ and $\mathfrak{t}^f_{g,I;M}$ and show in Theorem \ref{thm:exact} that these are indeed equal to the kernels of $\varepsilon_M$ above.

\begin{definition}\label{def:tfIM}
The complete graded Lie algebra $\mathfrak{t}_{I;M}^f$ is generated by 
\[
	t_{mn}\; (m,n\in M),\quad \mbox{and} \quad z_m^i \; (i\in I, m\in M)
\]
where $\deg(t_{mn}) = \deg(z_m^i) = 2$, with the homogeneous relations given, for any $m,n,p,q\in M$ and $i,j\in I$ by
\begin{align*}
&\begin{aligned}
	&t_{mn} = t_{nm},\\
	&[t_{mn}, t_{pq}] = [t_{mn}, z_p^i] = [z_m^i, z_p^j] = 0& &\mbox{if } \{m,n\}\cap\{p,q\}=\varnothing\mbox{ and } i\neq j,\\
	&[t_{mn},t_{mp} + t_{np}] = [t_{mn}, z_m^i + z_n^i] = [z_m^i, z_n^i + t_{mn}] = 0.
\end{aligned}
\end{align*}
\end{definition}
It is clear from the presentation that $\mathfrak{t}^f_{\varnothing; M} = \mathfrak{t}^f_M$.

\begin{definition}\label{def:tfgIM}
The complete graded Lie algebra $\mathfrak{t}_{g,I;M}^f$ is generated by 
\[
	t_{mn}\; (m,n\in M),\quad z_m^i\; (i\in I, m\in M)\quad  \mbox{and}\quad v_m\; (v\in V_g,\,m \in M)
\]
where $\deg(t_{mn}) = \deg(z_m^i) = 2$ and $\deg(v_m) = 1$, with the homogeneous relations given, for any $m,n,p,q\in M$, $i,j\in I$ and $v, w\in V_g$, by
\begin{align*}
&\begin{aligned}
	&t_{mn} = t_{nm},\\
	&[t_{mn}, t_{pq}] = [t_{mn}, z_p^i] = [z_m^i, z_p^j] = 0& &\mbox{if } \{m,n\}\cap\{p,q\}=\varnothing\mbox{ and } i\neq j,\\
	&[t_{mn},t_{mp} + t_{np}] = [t_{mn}, z_m^i + z_n^i] = [z_m^i, z_n^i + t_{mn}] = 0,\\
	&[v_m, w_n] = \langle v,w\rangle t_{mn}& &\mbox{if } m\neq n,\\
	&[v_p, t_{mn}] = [v_p, z_m^i] = 0& &\mbox{if } \{m,n\}\cap\{p\}=\varnothing,\\
	&[v_m + v_n, t_{mn}] = 0,
\end{aligned}\\
&\sum_{1\leq a\leq g} [x_m^a, y_m^a] + \sum_{k\in I} z_m^k + \sum_{r\in M\setminus\{m\}} t_{rm}= (g-1) t_{mm},
\end{align*}
and, furthermore, the map $V_g \to \mathfrak{t}_{g,I;M}^f\colon v \mapsto v_m$ is a linear map for each $m\in M$.
\end{definition}

Again, the identification $\mathfrak{t}^f_{g; M} = \mathfrak{t}^f_{g, \varnothing; M}$ is clear from the definitions. We adhere to the convention where the subscripts are for mobile points, while the superscripts indicate topological features on the corresponding surface; $i$ in $z_m^i$ and $a$ in $x_m^a$ are associated with the labels of punctures and genus pairs on $\Sigma_{g, I}$. We have a natural degree-preserving map
\begin{align}\label{eq:0tog}
	\mathfrak{t}^f_{I;M} \to \mathfrak{t}_{g,I;M}^f; t_{mn} \mapsto t_{mn}, z_m^i \mapsto z_m^i
\end{align}
of Lie algebras, corresponding to an embedding $D^2_I \hookrightarrow \Sigma_{g,I}$.

\subsection{Diagrams of Lie Algebras}
Now we present exact sequences relating these Lie algebras. For finite sets $I,J,M$, we have well-defined ``resurrection'' maps by
\begin{align*}
	\begin{aligned}
	r_{I,J, M}\colon \mathfrak{t}^f_{I\sqcup J;M} &\to \mathfrak{t}^f_{I; J\sqcup M}\\
	t_{mn} &\mapsto t_{mn}\\
	z^i_m &\mapsto z^i_m\\
	z^j_m &\mapsto t_{jm}\\
	&
	\end{aligned}\qquad\qquad
	\begin{aligned}
	r_{I,J, M}\colon \mathfrak{t}^f_{g,I\sqcup J;M} &\to \mathfrak{t}^f_{g, I; J\sqcup M}\\
	t_{mn} &\mapsto t_{mn}\\
	z^i_m &\mapsto z^i_m\\
	z^j_m &\mapsto t_{jm}\\
	v_m &\mapsto v_m
	\end{aligned}
\end{align*}
of Lie algebras, where $i\in I$, $j\in J$, $m\in M$ and $v\in V_g$. This is parallel to the group homomorphisms
\[
	 \mathrm{PB}^f_{I\sqcup J; M} \to \mathrm{PB}^f_{I; J\sqcup M} \quad\mbox{and}\quad \mathrm{PB}^f_{g,I\sqcup J; M} \to \mathrm{PB}^f_{g,I; J\sqcup M},
\]
where once-immobile points in $J$ are brought back to mobility.

\begin{theorem}\label{thm:exact}
For any $g\geq 0$ and finite sets $I$, $M$, the sequence
\[
	0 \to  \mathfrak{t}^f_{g,I;M} \xrightarrow{r_{\varnothing, I,M}} \mathfrak{t}^f_{g;I\sqcup M} \xrightarrow{\varepsilon_{I,M}} \mathfrak{t}^f_{g;I} \to 0
\]
is exact (and non-canonically split).
\end{theorem}
The proof will be given in Appendix \ref{sec:dproofs}.
\begin{corollary}\label{cor:exact}
For any $g\geq 0$ and finite sets $I,J, M$, the sequence
\[
	0 \to \mathfrak{t}^f_{g,I\sqcup J;M} \xrightarrow{r_{I,J,M}} \mathfrak{t}^f_{g,I;J\sqcup M} \xrightarrow{\varepsilon_{I,M}} \mathfrak{t}^f_{g,I;J} \to 0
\]
is exact (and non-canonically split).
\end{corollary}
\begin{proof}
This follows from Nine Lemma involving the sequence in the statement as the top row of the three-by-three diagram.
\end{proof}

Let $\infty$ be a letter disjoint from $I$ and $M$. An embedding $D^2_I \to \Sigma_{0,\{\infty\}\sqcup I}$ induces a group isomorphism $\mathrm{PB}^f_{I;M} \to \mathrm{PB}^f_{0,\{\infty\}\sqcup I;M}$ for any finite set $M$. Similarly, we have the following:
\begin{lemma}\label{lem:sphere}
The natural map
\[
	\mathfrak{t}^f_{I;M} \to \mathfrak{t}^f_{0,\{\infty\}\sqcup I; M}
\]
is an isomorphism of Lie algebras. 
\end{lemma}
\begin{proof}
By eliminating $z_m^\infty$ using the relation
\[
	z_m^{\infty} + \sum_{i\in I} z_m^i + \sum_{r\in M} t_{rm} = 0
\]
for $m\in M$, these two Lie algebras have an equivalent presentation under the above map.
\end{proof}

\begin{theorem}\label{thm:exactzero}
For any finite sets $I, M$, the sequence
\[
	0 \to  \mathfrak{t}^f_{I;M} \xrightarrow{r_{\varnothing, I,M}} \mathfrak{t}^f_{I\sqcup M} \xrightarrow{\varepsilon_{I,M}} \mathfrak{t}^f_{I} \to 0,
\]
is exact (and non-canonically split).
\end{theorem}
\begin{proof}
Applying Corollary \ref{cor:exact} with $I = \{\infty\}$, we have an exact sequence
\[
	0 \to \mathfrak{t}^f_{0,\{\infty\}\sqcup J;M} \xrightarrow{r_{\{\infty\},J,M}} \mathfrak{t}^f_{0,\{\infty\};J\sqcup M} \xrightarrow{\varepsilon_{I,M}} \mathfrak{t}^f_{0,\{\infty\};J} \to 0.
\]
We obtain the sequence in the statement via Lemma \ref{lem:sphere}.
\end{proof}

Next, for later use, we study $\mathfrak{t}^f_{g,I;M}$ in the case of $I = \{0\}$, where $0$ is a letter disjoint from $M$.

\begin{lemma}\label{lem:oncepunctured}
The complete graded Lie algebra $\mathfrak{t}^f_{g,\{0\};M}$ has the following presentation: the generators are
\[
	t_{mn}\; (m,n\in M)\quad \mbox{and}\quad v_m\; (v\in V_g,\,m \in M),
\]
with the homogeneous relations given, for any $m,n,p,q\in M$ and $v, w\in V_g$, by
\begin{align}\label{eq:rels_reduced}
&\begin{aligned}
	&t_{mn} = t_{nm},\\
	&[t_{mn}, t_{pq}] = 0& &\mbox{if } \{m,n\}\cap\{p,q\}=\varnothing\mbox{ and } i\neq j,\\
	&[t_{mn},t_{mp} + t_{np}] = 0,\\
	&[v_m, w_n] = \langle v,w\rangle t_{mn}& &\mbox{if } m\neq n,\\
	&[v_p, t_{mn}] = 0& &\mbox{if } \{m,n\}\cap\{p\}=\varnothing,\\
	&[v_m + v_n, t_{mn}] = 0,
\end{aligned}
\end{align}
and, furthermore, the map $V_g \to \mathfrak{t}_{g,\{0\};M}^f\colon v \mapsto v_m$ is a linear map for each $m\in M$.
\end{lemma}
\begin{proof}
The difference from the presentation in \ref{def:tfgIM} is that the generator $z_m^0$ and the relations
\begin{align}\label{eq:rels_missing}
&\begin{aligned}
	&[t_{mn}, z_p^0] = 0& &\mbox{if } \{m,n\}\cap\{p\}=\varnothing,\\
	&[v_p, z_m^0] = 0& &\mbox{if } m\neq p,\\
	&[t_{mn}, z_m^0 + z_n^0] = [z_m^0, z_n^0 + t_{mn}] = 0&
\end{aligned}
\end{align}
are missing. On the other hand, we have
\begin{align}\label{eq:relzm0}
	z_m^0 = -\sum_{1\leq a\leq g} [x_m^a, y_m^a] - \sum_{r\in M\setminus\{m\}} t_{rm} + (g-1) t_{mm}
\end{align}
in $\mathfrak{t}_{g,\{0\};M}^f$ for $m\in M$. Therefore, it suffices to show that  the relations \eqref{eq:rels_missing} follows from \eqref{eq:rels_reduced} under \eqref{eq:relzm0}.

\noindent (a) $[t_{mn}, z_p^0] = 0$ for $\{m,n\}\cap\{p\}=\varnothing$. We have
\begin{align*}
	[t_{mn}, z_p^0] &= \Big[t_{mn}, -\sum_{1\leq a\leq g} [x_p^a, y_p^a] - \sum_{r\in M\setminus\{p\}} t_{rp} + (g-1) t_{pp}\Big]\\
	&= -\sum_{1\leq a\leq g}  [t_{mn}, [x_p^a, y_p^a]] - \sum_{r\in M\setminus\{p,m,n\}} [t_{mn}, t_{rp}] + (g-1) [t_{mn}, t_{pp}].
\end{align*}
Using \eqref{eq:rels_reduced}, each term is equal to zero.

\noindent (b) $[v_p, z_m^0] = 0$ for $m \neq p$. We have
\begin{align*}
	[v_p, z_m^0] &= \Big[ v_p,-\sum_{1\leq a\leq g} [x_m^a, y_m^a] - \sum_{r\in M\setminus\{m\}} t_{rm} + (g-1) t_{mm} \Big]\\
	&= - \sum_{1\leq a\leq g} ([[v_p, x_m^a], y_m^a] + [x_m^a, [v_p, y_m^a]]) - \sum_{r\in M\setminus\{m\}} [v_p, t_{rm}] + (g-1) [v_p, t_{mm}]\\
	&= - \sum_{1\leq a\leq g} (\langle v, x^a\rangle [t_{pm}, y_m^a] + \langle v, y^a\rangle [x_m^a, t_{pm}]) - [v_p, t_{pm}] + 0\\
	&= [t_{pm}, v_m] - [v_p, t_{pm}]\\
	&= 0.
\end{align*}

\noindent (c) $[t_{mn}, z_m^0 + z_n^0] = 0$. First of all, we have
\[
	[x_m^a + x_n^a, y_m^a + y_n^a] = [x_m^a, y_m^a] +  [x_n^a, y_n^a] + 2t_{mn}.
\]
Therefore, we obtain
\begin{align*}
	[t_{mn}, z_m^0 + z_n^0] &= \Big[ t_{mn}, -\sum_{1\leq a\leq g} ([x_m^a, y_m^a] + [x_n^a, y_n^a]) - \sum_{r\in M\setminus\{m,n\}} (t_{rm} + t_{rn}) - 2t_{mn} + (g-1) (t_{mm} + t_{nn}) \Big]\\
	&= \Big[ t_{mn}, -\sum_{1\leq a\leq g} [x_m^a + x_n^a, y_m^a + y_n^a] - \sum_{r\in M\setminus\{m,n\}} (t_{rm} + t_{rn}) + (g-1) (t_{mm} + t_{nn} + 2t_{mn}) \Big],
\end{align*}
which is zero again by \eqref{eq:rels_reduced}.

\noindent (d) $[z_m^0, z_n^0 + t_{mn}] = 0$. If $m = n$, this is satisfied since $t_{mm}$ is central. In the case of  $m\neq n$, we have
\begin{align*}
	[z_m^0, z_n^0 + t_{mn}]  &= \Big[ z_m^0, -\sum_{1\leq a\leq g} [x_n^a, y_n^a] - \sum_{r\in M\setminus\{m,n\}} t_{rn} + (g-1) t_{nn} \Big].
\end{align*}
This is equal to zero by (a) and (b). This completes the proof.
\end{proof}

Finally, let $I, I', M, M'$ be finite sets. For any map $\phi\colon I'\sqcup M' \to I\sqcup  M$ with $\phi(I') \subset I$, we have commutative diagrams
\begin{align}\label{eq:tdiagssq}
\begin{tikzcd}[cramped, ampersand replacement=\&]
	\mathfrak{t}^f_{I\sqcup M} \arrow[r, "\varepsilon_{I,M}"]\arrow[d, "\phi^*"] \&\mathfrak{t}^f_{I} \arrow[d,"(\phi|_{I'})^*"]\\
	\mathfrak{t}^f_{I'\sqcup M'} \arrow[r, "\varepsilon_{I',M'}"] \& \mathfrak{t}^f_{I'}
\end{tikzcd}\qquad
\begin{tikzcd}[cramped, ampersand replacement=\&]
	\mathfrak{t}^f_{g;I\sqcup M} \arrow[r, "\varepsilon_{I,M}"]\arrow[d, "\phi^*"] \&\mathfrak{t}^f_{g;I} \arrow[d,"(\phi|_{I'})^*"]\\
	\mathfrak{t}^f_{g;I'\sqcup M'} \arrow[r, "\varepsilon_{I',M'}"] \& \mathfrak{t}^f_{g;I'}
\end{tikzcd}
\end{align}
by the functoriality of the operadic maps, and we obtain the maps denoted (again) by
\begin{align}\label{eq:tdiags}
	\phi^*\colon \mathfrak{t}^f_{I;M} \to \mathfrak{t}^f_{I';M'}.\qquad \phi^*\colon \mathfrak{t}^f_{g,I;M} \to \mathfrak{t}^f_{g,I';M'}
\end{align}
by taking the horizontal kernel of each diagram in \eqref{eq:tdiagssq} using Theorem \ref{thm:exactzero} and Corollary \ref{cor:exact}, respectively. The resurrection maps
\[
	r_{I,J, M}\colon \mathfrak{t}^f_{I\sqcup J;M} \to \mathfrak{t}^f_{I; J\sqcup M},\qquad r_{I,J, M}\colon \mathfrak{t}^f_{g,I\sqcup J;M} \to \mathfrak{t}^f_{g, I; J\sqcup M}.
\]
are retrieved as the special case of $\phi = \id\colon I \sqcup (J \sqcup M) \to  (I \sqcup J) \sqcup M$.\\

\section{Gonzalez--Drinfeld Associators}\label{sec:gda}
We review the definition of a genus $g$ version of Drinfeld associators based on \cite{gonzalez}, which we call \emph{Gonzalez--Drinfeld associators}. The operadic reformulation of Drinfeld associators are explained in \cite{barnatan} and \cite{fresse}. Also see \cite{merkulov} for a survey.

\subsection{Preliminaries on Operads and Modules}
Let $\mathbf{O}$ be an operad over a symmetric monoidal category (SMC) $\mathcal{C}$ equipped with the tensor product $\otimes$ and the unit $\mathbf{1}_\mathcal{C}$. For finite sets $M$, $N_m$ $(m\in M)$ and $N = \coprod_{m\in M} N_m$, we denote the structure map of $\mathbf{O}$ by\vspace{-10pt}
\begin{align*}
	\circ\colon \mathbf{O}(M) \otimes \bigotimes_{m\in M}  \mathbf{O}(N_m) \to \mathbf{O}(N).
\end{align*}
For $m\in M$, we denote the induced partial composition map by
\begin{align*}
	\circ_m\colon \mathbf{O}(M) \otimes \mathbf{O}(N_m) \to \mathbf{O}(M\setminus \{m\} \sqcup N_m).
\end{align*}

In this paper, operads are \emph{pointed} in the sense that $\mathbf{O}(\varnothing)$ is naturally identified with the unit $\mathbf{1}_\mathcal{C}$. Under this convention, we have the \emph{deletion map}
\begin{align*}
	\mathbf{O}(M)\cong \mathbf{O}(M) \otimes \mathbf{O}(\varnothing) \xrightarrow{\circ_m} \mathbf{O}(M\setminus \{m\})
\end{align*}
for each $m\in M$. For finite sets $M$ and $N$, we define the map
\begin{align*}
	\varepsilon_{N,M}^\mathbf{O} \colon \mathbf{O}(M\sqcup N) \to \mathbf{O}(N)
\end{align*}
by the composition of deletion maps $\circ_m$ for each $m\in M$.

For an $\mathbf{O}$-module $\mathbf{P}$, we can also define
\begin{align*}
	\varepsilon_{N,M}^\mathbf{P} \colon \mathbf{P}(M\sqcup N) \to \mathbf{P}(N)
\end{align*}
in a similar way using the module action:
\begin{align*}
	\mathbf{P}(M)\cong \mathbf{P}(M) \otimes \mathbf{O}(\varnothing) \xrightarrow{\circ_m} \mathbf{P}(M\setminus \{m\}).
\end{align*}

\subsection{Parenthesised Total Orders}
We start with the operads $\mathbf{TO}$ and $\mathbf{PaTO}$ over the SMC of sets with the cartesian product, described as follows. For a finite set $M$, $\mathbf{TO}(M)$ is the set of total orders on $M$, which can be regarded as a rooted planar tree with only one vertex whose leaves are labelled by $M$. For example, we have $d\,b\,c\,a \in \mathbf{TO}(\{a,b,c,d\})$, which indicates the total order $d<b<c<a$ on the set $\{a,b,c,d\}$. Next, $\mathbf{PaTO}(M)$ is the set of \emph{parenthesised total orders} over $M$: the latter consists of pairs of a rooted binary planar tree and a bijection between the set of leaves and $M$ (hence induces a total order on $M$). We thus have the natural projection $\mathbf{PaTO}(M) \to \mathbf{TO}(M)$ forgetting the parenthesisation. For example, we have $d((bc)a)\in \mathbf{PaTO}(\{a,b,c,d\})$, whose image is $d\,b\,c\,a \in \mathbf{TO}(\{a,b,c,d\})$.
The operadic composition maps on both $\mathbf{TO}$ and $\mathbf{PaTO}$ are induced by the concatenation of trees. For example, the composition of $a(bc) \in \mathbf{PaTO}(\{a,b,c\})$ and $ed \in \mathbf{PaTO}(\{d,e\})$ at the $b$-th slot is $a((ed)c) \in \mathbf{PaTO}(\{a,c,d,e\})$. Since $\mathbf{TO}(\varnothing)$ and $\mathbf{PaTO}(\varnothing)$ are singletons, they are pointed operads. The operad $\mathbf{PaTO}$ is usually denoted as $\mathbf{Pa}$ in the literature.

Let $]{-}1,1[$ be the open interval and $\mathrm{Conf}_M(]{-}1,1[)$ the configuration space of $M$ points on $]{-}1,1[$. The set of all such total orders is naturally bijective to the set $\pi_0(\mathrm{Conf}_M(]{-}1,1[))$ of connected components of the configuration space. In this case, each connected component is contractible and hence $1$-connected. Therefore, for any topological space $X$ provided with an embedding $\iota\colon ]{-}1,1[ {}\hookrightarrow X$, any element $A \in \pi_0(\mathrm{Conf}_M(]{-}1,1[))$ gives $1$-connected $\iota(A) \subset \mathrm{Conf}_M(X)$ so that it makes sense to refer to $A$ as a base point of $\mathrm{Conf}_M(X)$ via $\iota$.

\subsection{Braids on a Disk}
Next, we describe the operad $\mathbf{PaB}^f$ in the SMC of groupoids, which has $\mathbf{PaTO}$ as the operad of underlying objects. For a finite set $M$ and $p, q\in \mathbf{PaTO}(M)$, the morphism set is given by
\begin{align*}
	\mathbf{PaB}^f(M)(p, q) &= \pi_1(\mathrm{Conf}_M^f(D^2); p, q).
\end{align*}
Here, $p, q\in \mathbf{PaTO}(M)$ are regarded as base points in the manner explained above, with the standard inclusion $\iota\colon ]{-}1,1{[} \hookrightarrow D^2$. The groupoid structure on each $\mathbf{PaB}^f(M)$ is given by the composition of paths. The operadic composition map is described as follows. First of all, a tubular neighbourhood of each strand of a framed braid is identified with the cylinder $D^2 \times [0,1]$, which is unique up to homotopy. For $\alpha \in \mathbf{PaB}^f(M)$ and $\beta_m \in \mathbf{PaB}^f(N_m)$, the operadic composition $\alpha \circ (\beta_m)_{m\in M}$ is the framed braid where $m$-th tubular neighbourhood is replaced with the cylinder containing $\beta_m$. The empty braid gives the sole element in $\mathbf{PaB}^f(\varnothing)$.

For any operad $\mathbf{O}$ over the SMC of groupoids with objects $\mathbf{PaTO}$, we write $\mathbf{O}(M)(p, q)$ as $\mathbf{O}(p, q)$ since the set $M$ can be inferred from $p$ or $q$. Three notable morphisms in $\mathbf{PaB}^f$ are:
\begin{align*}
	R^{1,2} &= \braid{
		\pp{1, 2}
		\br{1/2, 2/1}
		\pp{2, 1}
	} \in \mathbf{PaB}^f(12, 21),\\
	\Phi^{1,2,3} &= \braid{
		\pp{[1, 2], 3}
		\br{1/1, 2/2, 3/3}
		\pp{1, [2, 3]}
	} \in \mathbf{PaB}^f((12)3, 1(23)),\\
	F^{1,2} &= \braid[0.5]{
		\pp{1, 2}
		\br{1/1, 1.2/0.8, 2/2}
		\br{0.8/1.2, 1/1, 2/2}
		\pp{1, 2}
	} \in \mathbf{PaB}^f(12, 12),
\end{align*}
where, in the last diagram, the twisting lines indicate the framing. Our conventions are:
\begin{itemize}
	\item The diagrams are read from top to bottom, which are written from left to right in equations;
	\item All tangent vectors are pointing rightwards in any braid diagram on a disk without the framing indicated.
\end{itemize}

We use superscripts to indicate the composition with the trivial braids and permutation of indices. For example, we have
\begin{align*}
	R^{1,2(34)} &:= R^{1,2} \circ_2 \id_{2(34)},\mbox{ and}\\
	\Phi^{\varnothing, 2,1} &:= \Phi \circ (\mbox{the empty braid}, \id_2, \id_1) = \id_{21}.
\end{align*}

The operad $\mathbf{PaB}^f$ leads to two more operads $\widehat{\mathbb{K}\mathbf{PaB}}{}^f$ and $\mathbf{PaCD}^f$ in the SMC of complete Hopf groupoids over $\mathbb{K}$ (the multi-object version of a complete Hopf algebra; see 9.0.2 of \cite{fresse} for the detail), both having $\mathbf{PaTO}$ as the operad of underlying objects. For a finite set $M$, we define $\widehat{\mathbb{K}\mathbf{PaB}}{}^f(M)$ as the completion by the augmentation ideal of the $\mathbb{K}$-linearisation $\mathbb{K}\mathbf{PaB}^f(M)$, and $\mathbf{PaCD}^f$ by 
\begin{align*}
	\mathbf{PaCD}^f(p, q) &= U(\mathfrak{t}^f_M)
\end{align*}
for $p, q\in \mathbf{PaTO}(M)$. Here, $U$ is the functor taking the completed universal enveloping algebra. The operad structure of $\mathbf{PaCD}^f$ is obtained by applying the functor $U$ to morphism
\begin{align}\label{eq:PaCDstr}
	\phi^* + \sum_{m\in M} \mathrm{incl}_M^*  \colon\mathfrak{t}^f_M \oplus \bigoplus_{m\in M} \mathfrak{t}^f_{N_m} &\to \mathfrak{t}^f_N
\end{align}
of Lie algebras. Here, $\phi \colon N \to M$ is the map given by $\phi(n) = m$ if $n\in N_m$, and $\mathrm{incl}_m\colon N_m \to N$ is the canonical inclusion. The relations in Definition \ref{def:tfM} assures that the image of each summand in \eqref{eq:PaCDstr} commutes with the others so that it is well-defined. $\mathbf{PaCD}^f$ is pointed since $U(\mathfrak{t}^f_\varnothing) = U(0) = \mathbb{K}$, which is the unit of the SMC of (complete) Hopf groupoids.\\

Now we recall Drinfeld associators, which were first introduced in \cite{drinfeld}, and then given an equivalent definition in \cite{fresse} in terms of isomorphisms of operads of \emph{unframed} braids. We use another equivalent definition provided in \cite{gonzalez} in terms of framed braids. 

\begin{definition}[\cite{gonzalez}, Proposition 2.12]
A \emph{Drinfeld associator} over $\mathbb{K}$ is an isomorphism
\begin{align}\label{eq:drinfeldassoc}
	Z\colon \widehat{\mathbb{K}\mathbf{PaB}}{}^f \to \mathbf{PaCD}^f
\end{align}
of operads in the SMC of complete Hopf groupoids over $\mathbb{K}$, which is the identity map on the objects $\mathbf{PaTO}$. We denote the set of all Drinfeld associators over $\mathbb{K}$ by $\mathbf{Ass}(\mathbb{K})$. The \emph{Grothendieck--Teichm\"uller groups} are the groups of object-preserving automorphisms of these operads:
\[
	\mathbf{GT}(\mathbb{K}) = \Aut(\widehat{\mathbb{K}\mathbf{PaB}}{}^f),\quad \mathbf{GRT}(\mathbb{K}) = \Aut(\mathbf{PaCD}^f)
\]
so that the triple $(\mathbf{GT}(\mathbb{K}), \mathbf{Ass}(\mathbb{K}), \mathbf{GRT}(\mathbb{K}))$ automatically gives a bi-torsor.
\end{definition}

In the original formulation in \cite{drinfeld}, an isomorphism \eqref{eq:drinfeldassoc} is described as a pair
\[
	(\varphi, \lambda) \in \exp(L(e_0, e_1)) \times \mathbb{K}^\times,
\]
where $L(e_0, e_1)$ is the complete free Lie algebra in two variables $e_0$ and $e_1$. The correspondence is given by
\[
	Z(\varphi^{1,2,3}) = \varphi(t_{12}, t_{23}),\quad Z(R^{1,2}) = e^{\lambda t_{12}/2}\quad\mbox{and}\quad Z(F^{1,2}) = e^{\lambda t_{11}/2}.
\]
The Lie series $\varphi$ satisfies the set of equations known as the \emph{pentagon} and the \emph{hexagon equation}, as well as some normalisation (see Appendix \ref{sec:equiv}). The scalar $\lambda$ is called the \emph{coupling constant} of $Z$. We assume the coupling constant of Drinfeld associators to be $1$ throughout the paper for the ease of computations, but everything in below works as well for any coupling constant.

\subsection{Braids on Closed Surfaces}

Now we move on to the genus $g$ case. Fix a closed oriented surface $\Sigma_g$ of genus $g$ with an embedded disk $D^2\hookrightarrow \Sigma_g$, via which we regard an element of $\mathbf{PaTO}(M)$ as a base point in $\mathrm{Conf}_M^f(\Sigma_g)$. Then, the operad module $\mathbf{PaB}^f_g$ in the SMC of groupoids over $\mathbf{PaB}^f$ has $\mathbf{PaTO}$ as the operad module of objects, and the morphism set is given by
\begin{align*}
	\mathbf{PaB}^f_g(p, q) &= \pi_1(\mathrm{Conf}_M^f(\Sigma_g); p, q).
\end{align*}
The groupoid structure is again given by the composition of paths, and the module structure over $\mathbf{PaB}^f$ is given by the similar procedure to the case of $D^2$: replacing each framed strand in $\Sigma_g \times [0,1]$ with the cylinder. In particular, we have a natural morphism of $\mathbf{PaB}^f$-modules
\[
	\mathbf{PaB}^f \to \mathbf{PaB}^f_g; \alpha \mapsto \id_1 \circ_1 \alpha,
\]
where $\id_1$ lives in $\mathbf{PaB}^f_g(1, 1)$. We simply denote this $\id_1 \circ_1 \alpha$ as $\alpha$ from now on.

Correspondingly, there are two operads $\widehat{\mathbb{K}\mathbf{PaB}}{}^f_g$ and $\mathbf{PaCD}^f_g$ in the SMC of Hopf groupoids, both having $\mathbf{PaTO}$ as the operad module of objects. For a finite set $M$, we define $\widehat{\mathbb{K}\mathbf{PaB}}{}^f_g(M)$ as the completion by the augmentation ideal of $\mathbb{K}\mathbf{PaB}^f_g(M)$. Then, $\widehat{\mathbb{K}\mathbf{PaB}}{}^f_g$ is naturally a module over $\widehat{\mathbb{K}\mathbf{PaB}}{}^f$. On the other hand, the morphism set of $\mathbf{PaCD}^f_g$ is given by
\[
	\mathbf{PaCD}^f_g(p,q) = U(\mathfrak{t}_{g;M}^f)
\]
for $p,q\in \mathbf{PaTO}(M)$. The module structure of $\mathbf{PaCD}^f_g$ over $\mathbf{PaCD}^f$ is obtained by applying the functor $U$ to the composition
\begin{align}\label{eq:PaCD_action}
	\mathfrak{t}^f_{g;M} \oplus \bigoplus_{m\in M} \mathfrak{t}^f_{N_m} \xrightarrow{\phi^* \oplus \sum_{m\in M} \mathrm{incl}_m^*} \mathfrak{t}^f_{g;N}\oplus \mathfrak{t}^f_N \to \mathfrak{t}^f_{g;N}\oplus\mathfrak{t}^f_{g;N} \xrightarrow{\mathrm{add}} \mathfrak{t}^f_{g; N}.
\end{align}
where the second arrow is obtained from \eqref{eq:0tog}. The composition is a Lie algebra morphism since the restriction to each summand is a Lie algebra morphism, and the images of the summands commute due to the relations in Definition \ref{def:tgM}.

\begin{definition}[\cite{gonzalez}, Definition 3.16]
A \emph{Gonzalez--Drinfeld (GD) associator} over $\mathbb{K}$ in genus $g$ is a pair $(Z, Z_g)$ of isomorphisms
\begin{align*}
	Z\colon \widehat{\mathbb{K}\mathbf{PaB}}{}^f \to \mathbf{PaCD}^f,\\
	Z_g\colon \widehat{\mathbb{K}\mathbf{PaB}}{}_g^f \to \mathbf{PaCD}^f_g
\end{align*}
such that $Z$ is a Drinfeld associator, and $Z_g$ is a module map over $Z$ in the SMC of complete Hopf groupoids. We denote the set of all genus $g$ GD associators over $\mathbb{K}$ by $\mathbf{Ass}_g(\mathbb{K})$. The genus $g$ \emph{Grothendieck--Teichm\"uller groups} are the group of object-preserving isomorphisms of operad modules:
\[
	\mathbf{GT}_g(\mathbb{K}) = \Aut(\widehat{\mathbb{K}\mathbf{PaB}}{}^f, \widehat{\mathbb{K}\mathbf{PaB}}{}^f_g),\quad \mathbf{GRT}_g(\mathbb{K}) = \Aut(\mathbf{PaCD}^f, \mathbf{PaCD}^f_g).
\]
Namely, an element of each group consists of an automorphism $\mathsf{F}$ of operads together with an automorphism of operad modules over $\mathsf{F}$.
\end{definition}

Note that we have a forgetful map
\[
	\mathbf{Ass}_g(\mathbb{K}) \to \mathbf{Ass}(\mathbb{K}): (Z, Z_g) \mapsto Z.
\]
We use the finite presentation of $\mathbf{PaB}^f_g$ given in Theorem 3.6 of \cite{gonzalez}. The original statement contains some typo, and the below is the corrected one:

\begin{theorem}\label{thm:finpres}
Let $g\geq 0$. As a $\mathbf{PaB}^f$-module in the category of groupoids having $\mathbf{PaTO}$ as a $\mathbf{PaTO}$-module of objects, $\mathbf{PaB}^f_g$ is generated by $A^{1,2}_a, B^{1,2}_a\in \mathbf{PaB}^f_g(12, 12)$ $(1\leq a\leq g)$ with the relations given by
\begin{enumerate}
	\item[$(\mathrm{R}_g)$]$ W_a^{\varnothing, 1} = \id_1$\quad for $W = A, B$ and $1\leq a\leq g$;
	\item[$(\mathrm{D}_g)$] $W^{(12)3,\varnothing}_a = \Phi^{1,2,3}W^{1,23}_aR^{1,23} \Phi^{2,3,1}W^{2,31}_aR^{2,31} \Phi^{3,1,2}W^{3,12}_aR^{3,12}$ \quad for $W = A, B$ and $1\leq a \leq g$;
	\item[$(\mathrm{N}_g)$] $\left( \Phi^{1,2,3}W_b^{1,23}(\Phi^{1,2,3})^{-1}, R^{1,2}\Phi^{2,1,3}V_a^{2,13}(\Phi^{2,1,3})^{-1} (R^{1,2})^{-1} \right) = \id_{(12)3}$ \quad for $W, V\in \{A,B\}$ and $1\leq a<b\leq g$;
	\item[$(\mathrm{E}1_g)$] $R^{1,2}R^{2,1} = \left( R^{1,2}\Phi^{2,1,3}A_a^{2,13}(\Phi^{2,1,3})^{-1}R^{2,1}, \Phi^{1,2,3}B_a^{1,23}(\Phi^{1,2,3})^{-1} \right)$ \quad for $1\leq a\leq g$;
	\item[$(\mathrm{E}2_g)$] $R^{1,2}R^{2,1}(F^{1,2})^{2(1-g)} = ((A_g^{1,2})^{-1}, B^{1,2}_g)\cdots ((A^{1,2}_1)^{-1}, B^{1,2}_1)$.
\end{enumerate}
\end{theorem}
\noindent The proof of the corrected statement works as was presented in \cite{gonzalez} \emph{mutatis mutandis}. The corresponding picture of generators $A_a^{1,2}$ and $B_a^{1,2}$ are given in Figure \ref{fig:generators}, where the framing is given by the (unit) velocity vector of these simple curves. The genus $g$ is not present in the symbols $A_a^{1,2}$ and $B_a^{1,2}$ as it can be always inferred from the context.\\

\begin{figure}
\centerline{\includegraphics[scale=1]{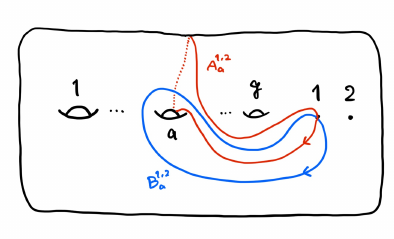}}
\caption{The picture of generators $A_a^{1,2}$ and $B_a^{1,2}$.}
\label{fig:generators}
\end{figure}

We have a more convenient relation in place of $(\mathrm{D}_g)$:

\begin{lemma}[\cite{gonzalez}, Lemma 3.8]\label{lem:gonz38}
Under $(\mathrm{R}_g)$, the pentagon and the hexagon equations, $(\mathrm{D}_g)$ is equivalent to the following:
\begin{enumerate}
	\item[$(\mathrm{D}'_g)$] $W^{12,3}_a = \Phi^{1,2,3}W^{1,23}_a(\Phi^{1,2,3})^{-1}R^{1,2}\Phi^{2,1,3}W^{2,13}_a(\Phi^{2,1,3})^{-1}R^{2,1}$ \quad for $W = A, B$ and $1\leq a \leq g$.
\end{enumerate}
\end{lemma}

We need the following lemma for a finite presentation of $\mathbf{Ass}_g$.

\begin{lemma}\label{lem:hopfgrpd}
Let $\mathscr{A}$ and $\mathscr{B}$ be topological Hopf groupoids over $\mathbb{K}$ with the same set of objects $S$, and $F\colon \mathscr{A} \to \mathscr{B}$ a morphism of topological Hopf groupoids being identity on the objects. Suppose that there is an invertible element in $\mathscr{A}(p,q)$ for each $p,q\in S$. Then, $F$ is an isomorphism of topological Hopf groupoids if and only if the restriction
\[
	F(p,p)\colon \mathscr{A}(p,p) \to \mathscr{B}(p,p)
\]
to some object $p\in S$ is an isomorphism of topological Hopf algebras.
\end{lemma}
\begin{proof}
The ``if'' part is clear. We show the ``only if'' part, so suppose that $F(p,p)$ is an isomorphism. Pick an invertible element $\gamma \in\mathscr{A}(p,q)$ for $q\in S$. Then, $F(p,q)$, which is already known to be a coalgebra morphism, is decomposed as
\[
	\mathscr{A}(p,q) \xrightarrow{\cdot\gamma^{-1}} \mathscr{A}(p,p) \xrightarrow{F(p,p)} \mathscr{B}(p,p) \xrightarrow{\cdot F(p,q)(\gamma)} \mathscr{B}(p,q).
\]
Since both multiplications are isomorphism of topological vector spaces, so is $F(p,q)$. We conclude that $F$ is an isomorphism.
\end{proof}

\begin{lemma}\label{lem:finpres}
A genus $g$ GD associator is equivalent to the data of
\begin{itemize}
	\item a Drinfeld associator $(\varphi, \lambda)$ and
	\item a tuple of $2g$ elements $\alpha^{1,2}_a , \beta^{1,2}_a \in \exp(\mathfrak{t}^f_{g; 2})$ $(1\leq a\leq g)$,
\end{itemize}
satisfying the relations in $\exp(\mathfrak{t}^f_{g;n})$ corresponding to $(\mathrm{R}_g)$, $(\mathrm{D}'_g)$, $(\mathrm{N}_g)$, $(\mathrm{E}1_g)$ and $(\mathrm{E}2_g)$, where $n = 1,3,3,3,2$ in this order. The correspondence is given by $\alpha^{1,2}_a = Z_g(A^{1,2}_a)$ and $\beta^{1,2}_a = Z_g(B^{1,2}_a)$.
\end{lemma}

For example, the relation in $\mathfrak{t}^f_{g; 3}$ corresponding to $(\mathrm{D}'_g)$ for $\alpha_a^{1,2}$ reads
\begin{align*}
	\alpha_a^{12,3} = \varphi(t_{12}, t_{23}) \alpha_a^{1,23}\varphi(t_{12}, t_{23})^{-1} e^{\lambda t_{12}/2}\varphi(t_{21}, t_{13})\alpha_a^{2,13}\varphi(t_{21}, t_{13}) e^{\lambda t_{21}/2}.
\end{align*}
\begin{proof} This is sketched in Theorem 3.17 of \cite{gonzalez}; for the sake of clarity, we give the proof here.
Suppose that we are given $(Z, Z_g)\in \mathbf{Ass}_g(\mathbb{K})$. Denote the group-like part of $\mathbf{PaCD}^f_g$ by $\mathbb{G}\mathbf{PaCD}^f_g$; this is an operad in the SMC of groupoids having $\mathbf{PaTO}$ as objects, and we have
\[
	\mathbb{G}\mathbf{PaCD}^f_g(p,q) = \exp(\mathfrak{t}^f_{g, M}) \subset U(\mathfrak{t}^f_{g, M})
\]
for $p,q\in\mathbf{PaTO}(M)$. Then, the elements $Z_g(A^{1,2}_a), Z_g(B^{1,2}_a)$ live in $\mathbb{G}\mathbf{PaCD}^f_g(12,12) = \exp(\mathfrak{t}^f_{g; 2})$ since $A^{1,2}_a$ and $B^{1,2}_a$ are group-like and $Z_g$ is a collection of isomorphisms of Hopf groupoids. It is clear that the elements $Z_g(A^{1,2}_a), Z_g(B^{1,2}_a)$ must satisfy the relations in Theorem \ref{thm:finpres}.

Conversely, suppose that we are given a Drinfeld associator $(\varphi, \lambda)$ and a tuple $(\alpha_a^{1,2}, \beta_a^{1,2})_{1\leq a\leq g}$ of such elements. As we mentioned above, the pair $(\varphi, \lambda)$ recovers an isomorphism
\[
	Z\colon \widehat{\mathbb{K}\mathbf{PaB}}{}^f \to \mathbf{PaCD}^f.
\]
By Theorem \ref{thm:finpres}, the tuple $(\alpha_a^{1,2}, \beta_a^{1,2})_{1\leq a\leq g}$ gives a morphism $\mathbf{PaB}^f_g \to \mathbb{G}\mathbf{PaCD}^f_g$, and we extend this linearly to obtain a continuous morphism
\[
	Z_g\colon \widehat{\mathbb{K}\mathbf{PaB}}{}^f_g \to \mathbf{PaCD}^f_g
\]
of modules over $Z$. We will show that this is automatically an isomorphism.

Let $M$ be a finite set and take $p\in \mathbf{PaTO}(M)$. By Lemma \ref{lem:hopfgrpd}, $Z_g$ is an isomorphism if and only if its restriction
\[
	Z_g(p,p) \colon \widehat{\mathbb{K}\mathbf{PaB}}{}^f_g(p,p) \to \mathbf{PaCD}^f_g(p,p)
\]
is an isomorphism for each $M$. Thus, our task is to show that $Z_g(p,p)$ is an isomorphism. By the Milnor--Moore theorem (see Theorem 7.3.26 (b) of \cite{fresse}), it is equivalent to the group-like part
\[
	\mathbb{G}(Z_g(p,p)) \colon \mathrm{PB}^f_{g; M}(\mathbb{K}) \to \exp(\mathfrak{t}^f_{g;M})
\]
being an isomorphism. Here, $\mathrm{PB}^f_{g; M}(\mathbb{K})$ is the Malcev completion of $\mathrm{PB}^f_{g; M}$ over $\mathbb{K}$. We know that the associated graded Lie algebra of $\mathrm{PB}_{g,M}^f$ is $\mathfrak{t}_{g;M}^f$ as mentioned in Section \ref{sec:dkla} (which can be shown using the result of \cite{fkzb}, for example), so we have a morphism
\[
	\theta_M := \mathrm{gr}\,\mathbb{G}(Z_g(p,p))\colon \mathfrak{t}_{g;M}^f\to\mathfrak{t}_{g;M}^f
\]
of graded Lie algebras. We can show that this only depends on $M$, which justifies the notation $\theta_M$. We get $\theta_M(t_{mn}) = t_{mn}$ for $m,n\in M$ since $Z_g$ is a morphism over a Drinfeld associator. Furthermore, the assignment $M \mapsto \theta_M$ is natural in the sense that, for a map $\phi\colon M' \to M$ of finite sets, we have $\phi^* \circ \theta_M = \theta_{M'}\circ \phi^*$. In particular, for finite sets $I$ and $M$, we have the map $\theta_{I; M}\colon \mathfrak{t}^f_{g, I; M} \to \mathfrak{t}^f_{g, I; M}$ as a restriction of $\theta_{I\sqcup M}$ using Corollary \ref{cor:exact}.

Let $\mathfrak{g}^{(1)}$ be the degree-$1$ part of a graded Lie algebra $\mathfrak{g}$. We have $\mathfrak{t}_{g;M}^f\!{}^{(1)} \cong V_g^{\oplus M}$. Now consider the case $M = \{1,2\}$. The map $\theta_{\{1,2\}}\colon \mathfrak{t}_{g;\{1,2\}}^f \to \mathfrak{t}_{g;\{1,2\}}^f$ satisfies
\[
	\theta_{\{1,2\}} (\sum_a [x_1^a, y_1^a] + t_{12} + (1-g)t_{11}) = 0
\]
and $\theta_{\{1,2\}}(t_{mn}) = t_{mn}$. Therefore, the restriction $\theta_{\{2\};\{1\}}\colon \mathfrak{t}_{g,\{2\};\{1\}}^f \to \mathfrak{t}_{g,\{2\};\{1\}}^f$, where
\[
	\mathfrak{t}_{g,\{2\};\{1\}}^f \cong L(x_1^a, y_1^a) \oplus \mathbb{K}t_{11},
\]
preserves the symplectic form on $V_g$ and hence the further restriction 
\[
	s:= \theta_{\{2\};\{1\}}^{(1)}\colon V_g\to V_g
\]
to the degree-$1$ part is an isomorphism, namely $s\in\mathrm{Sp}(V_g, \langle\cdot,\cdot \rangle)$.

Now let $M$ be any finite set, $m\in M$ and consider the commutative diagram
\[\begin{tikzcd}[cramped]
	\mathfrak{t}_{g,\{2\};\{1\}}^f \arrow[r, "\theta_{\{2\};\{1\}}"]\arrow[d, "\phi^*"] &\mathfrak{t}_{g,\{2\};\{1\}}^f \phantom{,}\arrow[d, "\phi^*"]\\
	\mathfrak{t}_{g;M}^f \arrow[r, "\theta_M"] & \mathfrak{t}_{g;M}^f,
\end{tikzcd}\]
where $\phi\colon M \to \{1,2\}$ is given by $\phi(m) = 1$ and $\phi(n) = 2$ if $n\neq m$ obtained in \eqref{eq:tdiags}. Restricting the above to the degree-$1$ part, we have another commutative diagram
\[\begin{tikzcd}[cramped]
	V_g \arrow[r, "s"]\arrow[d, "\phi^*"] &V_g\phantom{,}\arrow[d, "\phi^*"]\\
	V_g^{\oplus M} \arrow[r, "\theta_M^{(1)}"] & V_g^{\oplus M},
\end{tikzcd}\]
and the vertical arrows are the inclusions to the $m$-th summand of $V_g^{\oplus M}$. By varying $m$, we find that $\theta_M^{(1)}$ is $M$ copies of $s$, and hence an isomorphism. Then, $\theta_M$ is also an isomorphism since $\mathfrak{t}_{g;M}^f$ is generated by $\mathfrak{t}_{g;M}^f\!{}^{(1)}$ and $\{t_{mm}\}_{m\in M}$. Lastly, since both $\mathrm{PB}^f_{g; M}(\mathbb{K})$ and $\exp(\mathfrak{t}^f_{g;M})$ are complete in the category of $\mathbb{K}$-pro-unipotent groups, $\mathbb{G}(Z_g(p,p))$ is also an isomorphism.
\end{proof}
\ \\

\noindent\textbf{Part I: The Inductive Construction.}

As mentioned in Introduction, we give two constructions of genus $g$ GD associators from lower-genus GD associators in this paper, and the first one occupies the next three sections. More specifically, we will give a map
\[
	I_g\colon \mathbf{Ass}_g \to \mathbf{Ass}_{g+1}
\]
of schemes (specified with the finite presentation of GD associators) over the forgetful map to $\mathbf{Ass}$. We note that this construction was worked out in \cite{cee} and \cite{elliptic} for $g=1$ case.

A rational-homotopy-theoretic definition (expected to be equivalent to ours in some sense) and construction of genus $g$ associator was given in \cite{ciw}, where they gave a procedure of attaching handles to a sphere to obtain a closed genus $g$ surface on the level of rational models for configuration spaces. The one in \cite{cee} and \cite{elliptic}, and thus our first construction, is also a handle-attaching argument; in this sense, what we will explain below is essentially parallel to \cite{ciw}.

\section{The Base Case: $g=0$}\label{sec:genus_zero}
This short section deals with the construction of genus $0$ GD associators. This case is due to the cyclic formality of $E_2$-operad, and treated in Lemma 3.2 of \cite{ciw}, for example. We record the following statement for the sake of clarity.

\begin{proposition}
There is a natural isomorphism $\mathbf{Ass} \to \mathbf{Ass}_0$ of $\mathbb{Q}$-schemes over $\mathbf{Ass}$. Therefore, $\mathbf{Ass}_0(\mathbb{K})$ is not empty for any commutative $\mathbb{Q}$-algebra $\mathbb{K}$.
\end{proposition}
\begin{proof}
Let
\[
	Z\colon \widehat{\mathbb{K}\mathbf{PaB}}{}^f \to \mathbf{PaCD}^f
\]
be a Drinfeld associator over $\mathbb{K}$. By Lemma \ref{lem:finpres}, we only have to check that $Z$ preserves the relations corresponding to the ones listed in Theorem \ref{thm:finpres}. However, since $g = 0$, all of them are void except for $(\mathrm{E}2_0)$: $R^{1,2}R^{2,1}(F^{1,2})^{2} = 1$. The corresponding relation reads
\[
	e^{\lambda t_{12}} e^{\lambda t_{11}} = 1
\]
in $\exp(\mathfrak{t}^f_{0;2})$, which is a consequence from the last relation $t_{12} = - t_{11}$ in Definition \ref{def:tgM}. Therefore, any Drinfeld associator gives rise to a genus $0$ GD associator $(Z, Z_0)$. We now have a morphism
\[
	\mathbf{Ass}(\mathbb{K}) \to \mathbf{Ass}_0(\mathbb{K}): Z \mapsto (Z, Z_0),
\]
which is naturally an isomorphism, where its inverse is given by the forgetful map  $\mathbf{Ass}_0(\mathbb{K}) \to \mathbf{Ass}(\mathbb{K})$.
\end{proof}

The topological description of the above is as follows. We have a natural embedding $\mathbb{C} \hookrightarrow \mathbb{P}^1$ between surfaces and the induced map $\mathbf{PaB}^f \to \mathbf{PaB}^f_0$. We also have the natural morphism $\mathbf{PaCD}^f \to \mathbf{PaCD}^f_0$ induced by the quotient map $\mathfrak{t}^f_M \to \mathfrak{t}^f_{0;M}$. Then, the above proposition says that $Z$ descends to the map $\widehat{\mathbb{K}\mathbf{PaB}}{}^f_0 \to \mathbf{PaCD}^f_0$. This completes the genus $0$ case.\\

\section{The Inductive Step}
Let $g\geq 0$. The goal of this section is to define a morphism $I_g\colon \mathbf{Ass}_g \to \mathbf{Ass}_{g+1}$ of schemes over $\mathbf{Ass}$.

\subsection{The Morphism between Lie Algebras}
Let $M$ be a finite set and put $\mathbf{2} = \{\bar 1, \bar 2\}$ where the letters $\bar 1$ and $\bar 2$ are disjoint from $M$.

\begin{lemdef}\label{lemdef:gplus1}
We define the Lie algebra morphism $\mu_{g;M}\colon \mathfrak{t}^f_{g,\mathbf{2};M} \to \mathfrak{t}^f_{g+1;M}$ by
\begin{align*}
	t_{mn} &\mapsto t_{mn},\\
	z_m^{\bar 1}&\mapsto \frac{\ad{x_m^{g+1}}}{1 - e^{\ad{x_m^{g+1}}}}(y_m^{g+1}) - \frac{t_{mm}}2,\\
	z_m^{\bar 2} &\mapsto \frac{\ad{x_m^{g+1}}}{1 - e^{-\ad{x_m^{g+1}}}}(y_m^{g+1}) - \frac{t_{mm}}2,\mbox{ and}\\
	v_m &\mapsto v_m
\end{align*}
where $m,n\in M$, $v\in V_g$ and $1\leq a\leq g$. Then, this map
\begin{enumerate}[(1)]
	\item is well-defined, and
	\item is compatible with operadic maps $\phi^*$.
\end{enumerate}
\end{lemdef}
The proof will be given in Appendix \ref{sec:dproofs}.

\begin{lemma}\label{lem:conj}
Let $M$ be a finite set, and put $\mu = \mu_{g;M\sqcup\{*\}} \colon\mathfrak{t}^f_{g,\mathbf{2};M\sqcup\{*\}} \to \mathfrak{t}^f_{g+1;M\sqcup\{*\}}$. For $m,n\in M$, we have
\begin{align*}
	e^{\ad x_*^{g+1}} \mu(t_{mn}) &= \mu(t_{mn}),\\
	e^{\ad x_*^{g+1}} \mu(z_m^{\bar 1} + t_{m*}) &= \mu(z_m^{\bar 1}),\\
	e^{\ad x_*^{g+1}} \mu(z_m^{\bar 2}) &= \mu(z_m^{\bar 2} + t_{m*})\mbox{ and}\\
	e^{\ad x_*^{g+1}} \mu(z_*^{\bar 1}) &= \mu(-z_*^{\bar 2} - t_{**}).
\end{align*}
in $\mathfrak{t}_{g+1; M\sqcup \{*\}}^f$.
\end{lemma}
\begin{proof}
We proceed by the direct computation:
\begin{align*}
	e^{\ad x_*^{g+1}} \mu(t_{mn}) &= e^{\ad x_*^{g+1}}(t_{mn}) = t_{mn} = \mu(t_{mn}),\\
	e^{\ad x_*^{g+1}} \mu(z_m^{\bar 1} + t_{m*}) &= e^{\ad x_*^{g+1}}\Big( \frac{\ad{x_m^{g+1}}}{1 - e^{\ad{x_m^{g+1}}}}(y_m^{g+1}) - \frac{t_{mm}}2 + t_{m*}\Big)\\
	&= \frac{\ad{x_m^{g+1}}}{1 - e^{\ad{x_m^{g+1}}}}(y_m^{g+1}) - \frac{t_{mm}}2 + \frac{e^{\ad x_*^{g+1}} - 1}{\ad x_*^{g+1}} \Big( \frac{\ad{x_m^{g+1}}}{1 - e^{\ad{x_m^{g+1}}}}(t_{m*}) \Big) + e^{\ad{x_*^{g+1}}}(t_{m*})\\
	&= \mu(z_m^{\bar 1}),\\
	e^{\ad x_*^{g+1}} \mu(z_m^{\bar 2}) &= e^{\ad x_*^{g+1}} \Big( \frac{\ad{x_m^{g+1}}}{1 - e^{-\ad{x_m^{g+1}}}}(y_m^{g+1}) - \frac{t_{mm}}2 \Big)\\
	&=  \frac{\ad{x_m^{g+1}}}{1 - e^{-\ad{x_m^{g+1}}}}(y_m^{g+1}) - \frac{t_{mm}}2 + \frac{e^{\ad x_*^{g+1}} - 1}{\ad x_*^{g+1}} \Big( \frac{\ad{x_m^{g+1}}}{1 - e^{-\ad{x_m^{g+1}}}}(t_{m*}) \Big)\\
	&= \mu(z_m^{\bar 2} + t_{m*}),\mbox{ and}\\
	e^{\ad x_*^{g+1}} \mu(z_*^{\bar 1}) &= e^{\ad x_*^{g+1}}\Big( \frac{\ad{x_*^{g+1}}}{1 - e^{\ad{x_*^{g+1}}}}(y_*^{g+1}) - \frac{t_{**}}2 \Big)\\
	&= - \frac{\ad{x_*^{g+1}}}{1 - e^{-\ad{x_*^{g+1}}}}(y_*^{g+1}) - \frac{t_{**}}2 \\
	&= \mu(-z_*^{\bar 2} - t_{**}).
\end{align*}
This completes the proof.
\end{proof}

\subsection{The Formula for the Genus $g+1$ Case}\label{subsec:formula_for_g+1}
We put
\begin{align*}
	E_M^\mathbf{PaTO} := \{\ell \in \mathbf{PaTO}(\mathbf{2}\sqcup M): \varepsilon_{\mathbf{2},M}^\mathbf{PaTO}(\ell) = \bar 1\bar 2\}.
\end{align*}
For $\mathbf{P} \in \{\mathbf{PaB}^f,\mathbf{PaB}^f_g,\mathbb{G}\mathbf{PaCD}^f,\mathbb{G}\mathbf{PaCD}^f_g\}$ and $\ell,\ell' \in E_M^\mathbf{PaTO}$, we put
\begin{align}\label{eq:kerP}
	E_M^\mathbf{P}(\ell, \ell') &:= \{\alpha \in \mathbf{P}(\ell, \ell') : \varepsilon_{\mathbf{2},M}^\mathbf{P}(\alpha) = \id_{\bar 1\bar 2}\}.
\end{align}
Let $(Z, Z_g)\in \mathbf{Ass}_g(\mathbb{K})$ be a genus $g$ GD associator over $\mathbb{K}$. For $\ell,\ell' \in E_M^\mathbf{PaTO}$, we also have the following commutative diagram
\begin{align}\label{eq:diagz}
\begin{tikzcd}[cramped, ampersand replacement=\&]
	\mathbf{PaB}^f_g(\ell, \ell') \arrow[r, "\varepsilon_{\mathbf{2},M}^{\mathbf{PaB}^f_g}"]\arrow[d, "Z_g({\ell, \ell'})"] \& \mathbf{PaB}^f_g(\bar 1\bar 2, \bar 1\bar 2) \arrow[d, "Z_g({\bar 1\bar 2,\bar 1\bar 2)}"]\\
	\mathbb{G}\mathbf{PaCD}^f_g(\ell, \ell') \arrow[r, "\varepsilon_{\mathbf{2},M}^{\mathbb{G}\mathbf{PaCD}^f_g}"] \& \mathbb{G}\mathbf{PaCD}^f_g(\bar 1\bar 2, \bar 1\bar 2),
\end{tikzcd}
\end{align}
which allows us to define a map $Z'_g$ as the composition
\begin{align}\label{def:zgg}
	\begin{aligned}
	Z'_g &\colon E_M^{\mathbf{PaB}^f_g}(\ell, \ell') \xrightarrow{Z_g} E_M^{\mathbf{PaCD}^f_g}(\ell, \ell') \cong \exp(\mathfrak{t}^f_{g, \mathbf{2}; M})\xrightarrow{\mu_{g;M}} \exp(\mathfrak{t}_{g+1;M}^f).
	\end{aligned}
\end{align}
Here, the first arrow labelled by $Z_g$ is induced by \eqref{eq:diagz}, and the isomorphism in the middle is given by Theorem \ref{thm:exact}. We drop $\ell$ and $\ell'$ from the notation $Z'_g$, but they are always inferred from its argument.

\begin{lemma}\label{lem:parallelstrands}
Let $M$ be a finite set and $*$ a letter disjoint from $\mathbf{2}\sqcup M$. In addition, let $\ell, \ell'\in E_M^\mathbf{PaTO}$ and $\alpha \in E_M^{\mathbf{PaB}^f}(\ell, \ell')$.
\begin{enumerate}[(a)]
	\item We have $\ell \circ_{\bar 1} (*\bar 1)$, $\ell \circ_{\bar 2} (\bar 2*) \in E_{M\sqcup \{*\}}^\mathbf{PaTO}$. The same holds for $\ell'$;
	\item Let $\beta\in\mathbf{PaB}^f(p, q)$ be any of the followings:
	\begin{align*}
		\begin{aligned}
		\alpha\circ_{\bar 1} \id_{*\bar 1} \in \mathbf{PaB}^f(\ell \circ_{\bar 1} (*\bar 1), \ell'\circ_{\bar 1} (*\bar 1)),\\
		\alpha\circ_{\bar 2} \id_{\bar 2*} \in \mathbf{PaB}^f(\ell \circ_{\bar 2} (\bar 2*), \ell'\circ_{\bar 2} (\bar 2*)),
		\end{aligned}\qquad
		\begin{aligned}
		R^{*, \bar 1}R^{\bar 1, *} \in \mathbf{PaB}^f(\ell \circ_{\bar 1} (*\bar 1), \ell \circ_{\bar 1} (*\bar 1)),\\
		R^{\bar 2, *}R^{*, \bar 2}\in\mathbf{PaB}^f(\ell \circ_{\bar 2} (\bar 2*), \ell \circ_{\bar 2} (\bar 2*)).
		\end{aligned}
	\end{align*}
	Then, we have $p,q \in E_M^\mathbf{PaTO}$ by (a), and the image of $\beta$ by $\mathbf{PaB}^f \to \mathbf{PaB}^f_g$ lies in $E_M^{\mathbf{PaB}^f_g}(p,q)$; and
	\item The followings hold in $\exp(\mathfrak{t}^f_{g+1; M\sqcup\{*\}})$:
	\begin{align}
		e^{\ad x_*^{g+1}}Z'_g (\alpha\circ_{\bar 1} \id_{*\bar 1}) &= Z'_g (\alpha\circ_{\bar 2} \id_{\bar 2*}),\label{eq:aaconj}\\
		e^{\ad x_*^{g+1}}Z'_g (R^{*, \bar 1}R^{\bar 1, *}) &= Z'_g ((R^{*, \bar 2})^{-1}(R^{\bar 2, *})^{-1}) e^{-t_{**}},\label{eq:rrconj}
	\end{align}
	\end{enumerate}
	where the various arguments of $Z'_g$ are viewed as elements of $E_M^{\mathbf{PaB}^f_g}(p,q)$ by (b).
\end{lemma}
\begin{proof}
(a) is clear. (b) We have
\begin{align*}
	\varepsilon_{\mathbf{2}, M\sqcup \{*\}}^{\mathbf{PaB}^f}(\alpha\circ_{\bar 1} \id_{*\bar 1}) = \varepsilon_{\mathbf{2}, M\sqcup \{*\}}^{\mathbf{PaB}^f}(\alpha\circ_{\bar 2} \id_{\bar 2*}) &= \varepsilon_{\mathbf{2}, M}^{\mathbf{PaB}^f}(\alpha) = \id_{\bar 1\bar 2},\\
	\varepsilon_{\mathbf{2}, M\sqcup \{*\}}^{\mathbf{PaB}^f}(R^{*, \bar 1}R^{\bar 1, *}) = \varepsilon_{\mathbf{2}, M\sqcup \{*\}}^{\mathbf{PaB}^f}(R^{\bar 2, *}R^{*, \bar 2}) &= \id_{\bar 1\bar 2}
\end{align*}
so that these elements indeed lie in $E_M^{\mathbf{PaB}^f_g}(p,q)$ for suitable $p$ and $q$.

\noindent (c) We show \eqref{eq:aaconj}. The condition $\alpha \in E_M^{\mathbf{PaB}^f}(\ell, \ell')$, namely $\varepsilon^{\mathbf{PaB}^f}_{\mathbf{2}, M}(\alpha) = \id_{\bar 1\bar 2}$, implies $Z(\alpha)\in\exp(\mathfrak{t}^f_{\mathbf{2};M})$ by the operadicity of $Z$ and Theorem \ref{thm:exactzero}. Therefore, using the presentation in Definition \ref{def:tfIM}, we can write $Z(\alpha) = F(t_{mn}, z_m^{\bar 1}, z_m^{\bar 2})$ for some infinite series $F$ with $m,n \in M$. Put $\mu = \mu_{g;M\sqcup \{*\}}$ as in Lemma \ref{lem:conj}. Then, by the definition of $Z'_g$, we have
\begin{align*}
	Z'_g (\alpha\circ_{\bar 1} \id_{*\bar 1}) &= \mu\big(Z_g(\alpha\circ_{\bar 1} \id_{*\bar 1})\big)\\
	&= \mu\big(Z_g(\alpha)\circ_{\bar 1} 1_{*\bar 1}\big)\\
	&= \mu\big(F(t_{mn}, z_m^{\bar 1}, z_m^{\bar 2})\circ_{\bar 1} \id_{*\bar 1}\big)\\
	&= \mu\big(F(t_{mn}, z_m^{\bar 1} + t_{m*}, z_m^{\bar 2})\big),
\end{align*}
where the first equality is the definition of $Z'_g$, and the third comes from that $Z_g$ is a module map over $Z$ combined with the map \eqref{eq:0tog}. Likewise, we have
\begin{align*}
	Z'_g (\alpha\circ_{\bar 2} \id_{\bar 2}) = \mu\big(F(t_{mn}, z_m^{\bar 1}, z_m^{\bar 2} + t_{m*})\big).
\end{align*}
Applying Lemma \ref{lem:conj} yields the equality \eqref{eq:aaconj}. As for \eqref{eq:rrconj}, we compute
\begin{align*}
	e^{\ad x_*^{g+1}}Z'_g (R^{*, \bar 1}R^{\bar 1, *}) &= e^{\ad x_*^{g+1}} \mu(e^{z_*^{\bar1}})\\
	&= \mu(e^{-z_*^{\bar2}-t_{**}})\\
	&= Z'_g ((R^{*, \bar 2})^{-1}(R^{\bar 2, *})^{-1}) e^{-t_{**}}
\end{align*}
using Lemma \ref{lem:conj}. This completes the proof.
\end{proof}

Now we describe the map $I_g\colon \mathbf{Ass}_g \to \mathbf{Ass}_{g+1}$. Define $X^{1,2}\in \mathbf{PaB}_g^f((\bar 1 \bar 2)(12), 1(2 (\bar1 \bar 2)))$ by
\[
	X^{1,2} = R^{\bar 1 \bar 2, 12} \Phi^{1,2,\bar 1\bar 2} = \braid{
		\pp{[\bar1, \bar 2], [1, 2]}
		\br{1/3, 2/4, 3/1, 4/2}
		\pp{1, [2, [\bar1, \bar2]]}
	}.
\]
Recall that the operad module $\mathbf{PaB}^f_g$ is generated by
\[
	A_a^{1,2}, B_a^{1,2} \in \mathbf{PaB}^f_g(12, 12)
\]
with $1\leq a\leq g$.

\begin{theorem}\label{thm:inductive}
Let $(Z, Z_g)\in \mathbf{Ass}_g(\mathbb{K})$ as above. There is a unique morphism
\[
	I_g(Z_g)\colon \widehat{\mathbb{K}\mathbf{PaB}}{}^f_{g+1} \to \mathbf{PaCD}^f_{g+1}
\]
of operad modules over $Z$ satisfying
\begin{align*}
	I_g(Z_g)(W_a^{1,2}) &= Z'_g(X^{1, 2} W_a^{1,2(\bar 1\bar 2)} (X^{1, 2})^{-1}),\\
	I_g(Z_g)(A_{g+1}^{1,2}) &= Z'_g\bigg( \braid[0.6]{
		\pp{[\bar 1, \bar 2], [1, 2]}
		\br{1/1, 2/3, 3/2, 4/4}
		\br{1/1, 2/3, 3/2, 4/4}
		\pp{[\bar 1, \bar 2], [1, 2]}
	} \bigg)e^{t_{11}/2},\mbox{ and}\\
	I_g(Z_g)(B_{g+1}^{1,2}) &= Z'_g\bigg( \braid{
		\pp{[\bar 1, \bar 2], [1, 2]}
		\br{1/2, 2/3, 3/1, 4/4}
		\pp{[[1, \bar 1], \bar 2], 2}
	} \bigg) \,e^{-x^{g+1}_1} Z'_g\bigg( \braid[1]{
		\pp{[\bar 1, [\bar 2, 1]], 2}
		\br{1/1, 2/2, 3/3, 4/4}
		\pp{[\bar 1, \bar 2], [1, 2]}
	}\bigg)e^{t_{11}/2},
\end{align*}
where $1\leq a\leq g$, $W \in \{A, B\}$, and all equalities take place in $\exp(\mathfrak{t}^f_{g+1;2})$. Here, various expressions in $Z'_g$ are well-defined, as their arguments (a priori elements of $\mathbf{PaB}^f_g(p,q)$ for suitable $p$ and $q$) are checked to belong to $E_M^{\mathbf{PaB}^f_g}(p,q)$. This defines a map
\[
	I_g\colon \mathbf{Ass}_g \to \mathbf{Ass}_{g+1}: (Z, Z_g) \mapsto (Z, I_g(Z_g))
\]
of $\mathbb{Q}$-schemes over $\mathbf{Ass}$.
\end{theorem}
We note that, in the first expression, $W_a^{1,2}$ in the left-hand side lives in $\mathbf{PaB}^f_{g+1}$ while $W_a^{1,2(\bar 1\bar 2)}$ is in $\mathbf{PaB}^f_g$. The proof of the above theorem will be given in the next section.

\begin{figure}[b]
\caption{The picture of attaching a degenerated handle by gluing two points $\bar 1$ and $\bar 2$.}
\label{fig:gluing_inductive}
\centerline{\includegraphics[scale=0.8]{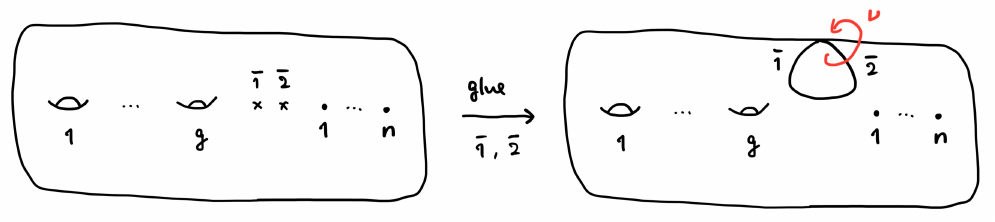}}
\end{figure}

\begin{remark}\label{rem:dehn}
The construction of the map $I_g$ above is motivated by the gluing of the surface depicted in Figure \ref{fig:gluing_inductive}. There is an action of the Dehn twist indicated by a red arrow on $\Sigma_{g+1,1}$, which makes the map $I_g$ on $\mathbb{K}$-points into one-parameter family of maps $I^\nu_g\colon \mathbf{Ass}_g(\mathbb{K}) \to \mathbf{Ass}_{g+1}(\mathbb{K})$ depending on $\nu\in\mathbb{K}$ in the following way.

First of all, for $g\geq 0$, let $\mathbf{U}_g$ be a maximal unipotent algebraic subgroup of $\mathrm{Sp}(2g,-)$. For any $\mathbb{Q}$-group scheme extension $\mathbf{R}$ of $\mathrm{Sp}(2g,-)$ by a pro-unipotent scheme, where we denote the projection by $\mathbf{R} \xrightarrow{p} \mathrm{Sp}(2g,-)$, the fibered product $\mathbf{R} \times_{\mathrm{Sp}(2g,-)} \mathbf{U}_g$ is also pro-unipotent. In particular, for any element $r \in \mathbf{R}(\mathbb{Q})$ with $p(r) \in \mathbf{U}_g(\mathbb{Q}) \subset \mathrm{Sp}(2g,\mathbb{Q})$, there is a $\mathbb{Q}$-group scheme morphism $\mathbb{G}_\mathrm{a} \to \mathbf{R}$ such that $\mathbb{G}_\mathrm{a}(\mathbb{Q}) = \mathbb{Q} \to \mathbf{R}(\mathbb{Q})$ takes $1$ to $r$.

We denote by $\Gamma_{g,1}$ the mapping class group of $\Sigma_g$ fixing the embedded $D^2$ pointwise (see Section \ref{sec:iii} for the precise definition). Let $\Gamma_{g,1}(-)$ be the relative completion of $\Gamma_{g,1} \to \mathrm{Sp}(2g,\mathbb{Q})$ (see \cite{hain} for the details), and $\tau\in \Gamma_{g,1}$ given by the Dehn twist along a simple curve. Set $\mathbf{R} = \Gamma_{g,1}(-)$ and $r = (\mbox{the image of } \tau \mbox{ in }\Gamma_{g,1}(\mathbb{Q}))$, whose further image in $\mathrm{Sp}(2g,\mathbb{Q})$ is indeed unipotent and therefore contained in a suitable $\mathbf{U}_g(\mathbb{Q})$. By the discussion above, we obtain a group scheme morphism $\mathbb{G}_\mathrm{a} \to \Gamma_{g,1}(-)$ such that $\mathbb{Q} \to \Gamma_{g,1}(\mathbb{Q})$ takes $1$ to the image of $\tau$ in $\Gamma_{g,1}(\mathbb{Q})$.

Next, let $\mathbf{GT}_g = \Aut(\mathbf{PaB}^f, \mathbf{PaB}^f_g)$ (denoted without the parentheses, as opposed to $\mathbf{GT}_g(-)$) be the discrete group of object-preserving automorphisms of operad modules over the SMC of groupoids. We have a diagram of natural group morphisms
\[\begin{tikzcd}[cramped]
	\mathbf{GT}_g \arrow[r]\arrow[d]& \mathbf{GT}_g(\mathbb{Q}) \arrow[d]\\
	\mathrm{Sp}(2g,\mathbb{Z}) \arrow[r] & \mathrm{Sp}(2g,\mathbb{Q}),
\end{tikzcd}\]
where the left vertical arrow is given, for each $(\mathsf{F}, \mathsf{F}_g)\in \mathbf{GT}_g$ by restricting $\mathsf{F}_g$ to the abelianisation of $\mathbf{PaB}^f_g(\{1\}) = \mathrm{PB}^f_{g;1}$ and further taking the quotient to obtain an automorphism of $H_1(\Sigma_g;\mathbb{Z})$. The right vertical arrow is similarly given, whose kernel is pro-unipotent.

In Section \ref{sec:iii}, we will construct a group morphism $\Gamma_{g,1} \to \mathbf{GT}_g$ so that the composition $\Gamma_{g,1} \to \mathbf{GT}_g \to \mathrm{Sp}(2g,\mathbb{Z})$ coincides with the natural map. We have a map $\Gamma_{g,1}(-) \to \mathbf{GT}_g(-)$ of extensions of $\mathrm{Sp}(2g,-)$ by pro-unipotent $\mathbb{Q}$-group schemes due to the universality of the relative completion. Thus, we obtain the composition $\mathbb{G}_\mathrm{a} \to \Gamma_{g,1}(-) \to \mathbf{GT}_g(-)$.

Finally, let $\tau \in \Gamma_{g+1,1}$ be the Dehn twist indicated by a red arrow in Figure \ref{fig:gluing_inductive}. The above composition in the case of genus $g+1$ yields the morphism $\mathbb{G}_\mathrm{a} \to \mathbf{GT}_{g+1}(-)$ such that, for any $\mathbb{Q}$-algebra $\mathbb{K}$, the map between their $\mathbb{K}$-points is given by $\mathbb{K} \to \mathbf{GT}_{g+1}(\mathbb{K}); \nu \mapsto (\id, \tau^\nu)$ where
\[
	\tau^\nu\colon \widehat{\mathbb{K}\mathbf{PaB}}{}^f_{g+1} \to \widehat{\mathbb{K}\mathbf{PaB}}{}^f_{g+1}
\]
is given by
\begin{align*}
	\tau^\nu(W^{1,2}_a) = W^{1,2}_a,\quad  \tau^\nu(A^{1,2}_{g+1}) = A^{1,2}_{g+1},\quad \mbox{and}\quad \tau^\nu(B^{1,2}_{g+1}) = B_{g+1}^{1,2}(A_{g+1}^{1,2})^\nu
\end{align*}
for $1\leq a\leq g$ and $W = A,B$. Then, we put
\begin{align*}
	I^\nu_g \colon \mathbf{Ass}_g(\mathbb{K}) &\to \mathbf{Ass}_{g+1}(\mathbb{K})\\
	(Z, Z_g) &\mapsto (Z, I_g(Z_g)\circ \tau^\nu)
\end{align*}
for $\nu\in\mathbb{K}$, which reads
\begin{align*}
	I^\nu_g(Z_g)(W_a^{1,2}) &= Z'_g(X^{1, 2} W_a^{1,2(\bar 1\bar 2)} (X^{1, 2})^{-1}),\\
	I^\nu_g(Z_g)(A_{g+1}^{1,2}) &= Z'_g\bigg( \braid[0.6]{
		\pp{[\bar 1, \bar 2], [1, 2]}
		\br{1/1, 2/3, 3/2, 4/4}
		\br{1/1, 2/3, 3/2, 4/4}
		\pp{[\bar 1, \bar 2], [1, 2]}
	} \bigg)e^{t_{11}/2},\mbox{ and}\\
	I^\nu_g(Z_g)(B_{g+1}^{1,2}) &= Z'_g\bigg( \braid{
		\pp{[\bar 1, \bar 2], [1, 2]}
		\br{1/2, 2/3, 3/1, 4/4}
		\pp{[[1, \bar 1], \bar 2], 2}
	} \bigg) \,e^{-x^{g+1}_1} Z'_g\bigg( \braid[0.6]{
		\pp{[\bar 1, [\bar 2, 1]], 2}
		\pow{1, 2, 3, 4}{2}{3}{\nu}
		\br{1/1, 2/2, 3/3, 4/4}
		\pp{[\bar 1, \bar 2], [1, 2]}
	}\bigg)e^{(\nu + 1)t_{11}/2}.
\end{align*}
Here, a line between $i$-th and $j$-th strand with the label $\nu$ indicates the factor $(R^{i,j } R^{j,i})^\nu$.\\
\end{remark}

\section{Proof of the Inductive Step}
In this section, we give a proof of Theorem \ref{thm:inductive}. By Lemma \ref{lem:finpres}, the proof is reduced to showing that the $2(g+1)$-tuple
\[
	\big( I_g(Z_g)(A_a^{1,2}), I_g(Z_g)(B_a^{1,2}) \big)_{1\leq a\leq g+1}
\]
satisfies the relations corresponding to $(\mathrm{R}_{g+1})$, $(\mathrm{D}'_{g+1})$, $(\mathrm{N}_{g+1})$, $(\mathrm{E}1_{g+1})$ and $(\mathrm{E}2_{g+1})$ in Theorem \ref{thm:finpres}. In the following, each calculation starts with the declaration of the form $(\mathrm{X})$ $S = T$, which is any of the above five, and it is immediately followed by the proof of the corresponding relation. Before the calculation starts, we note that $Z'_g$ is compatible with operadic maps $\phi^*$ by Lemma-Definition \ref{lemdef:gplus1} (2); for example, we have $Z'_g(X^{1,23}) = Z'_g(X^{1,2})^{1,23}$.\\

\noindent $(\mathrm{R}_{g+1})$ $W^{\varnothing, 1}_a = \id_1$.

Let $1\leq a\leq g$. We compute
\begin{align*}
	I_g(Z_g)(W_a^{1,2})^{\varnothing, 1} &= Z'_g(X^{1, 2} W_a^{1,2(\bar 1\bar 2)} (X^{1, 2})^{-1})^{\varnothing, 1}\\
	&= Z'_g(X^{\varnothing, 1} W_a^{\varnothing,1(\bar 1\bar 2)} (X^{\varnothing, 1})^{-1})\\
	&\overset{(\mathrm{R}_g)}{=} Z'_g(\id_{1(\bar 1\bar 2)}) = 1,\\
	I_g(Z_g)(A_{g+1}^{1,2})^{\varnothing, 1} &= Z'_g\bigg( \braid{
		\pp{[\bar 1, \bar 2], 1}
		\br{1/1, 2/2, 3/3}
		\pp{[\bar 1, \bar 2], 1}
	} \bigg) = 1,\mbox{ and}\\
	I_g(Z_g)(B_{g+1}^{1,2})^{\varnothing, 1} &= Z'_g\bigg( \braid{
		\pp{[\bar 1, \bar 2], 1}
		\br{1/1, 2/2, 3/3}
		\pp{[\bar 1, \bar 2], 1}
	} \bigg) \cdot 1\cdot Z'_g\bigg( \braid[1]{
		\pp{[\bar 1, \bar 2], 1}
		\br{1/1, 2/2, 3/3}
		\pp{[\bar 1, \bar 2], 1}
	}\bigg) = 1.
\end{align*}
This shows $(\mathrm{R}_{g+1})$.\\

\noindent $(\mathrm{D}'_{g+1})$ $W^{12,3}_a = \Phi^{1,2,3}W^{1,23}_a(\Phi^{1,2,3})^{-1}R^{1,2}\Phi^{2,1,3}W^{2,13}_a(\Phi^{2,1,3})^{-1}R^{2,1}$ for $W = A, B$ and $1\leq a \leq g+1$.

Let $1\leq a\leq g$. We compute
\begin{align*}
	I_g(Z_g)(W^{1,2}_a)^{12,3} &= Z'_g(X^{1, 2} W_a^{1,2(\bar 1\bar 2)} (X^{1, 2})^{-1})^{12, 3}\\
	&= Z'_g(X^{12, 3} W_a^{12,3(\bar 1\bar 2)} (X^{12, 3})^{-1})\\
	&\overset{(\mathrm{D}'_{g})}{=} Z'_g\Big(X^{12, 3} \Phi^{1,2,3(\bar 1\bar 2)}W^{1,2(3(\bar 1\bar 2))}_a(\Phi^{1,2,3(\bar 1\bar 2)})^{-1}R^{1,2}\\
	&\qquad \Phi^{2,1,3(\bar 1\bar 2)}W^{2,1(3(\bar 1\bar 2))}_a(\Phi^{2,1,3(\bar 1\bar 2)})^{-1}R^{2,1}(X^{12, 3})^{-1} \Big)\\
	&= Z'_g\Big(X^{12, 3} \Phi^{1,2,3(\bar 1\bar 2)} (\Phi^{2,3,\bar 1\bar 2})^{-1} W^{1,(23)(\bar 1\bar 2)}_a \Phi^{2,3,\bar 1\bar 2} (\Phi^{1,2,3(\bar 1\bar 2)})^{-1} (X^{12, 3})^{-1} R^{1,2}\\
	&\qquad X^{21, 3} \Phi^{2,1,3(\bar 1\bar 2)} (\Phi^{1,3,\bar 1\bar 2})^{-1} W^{2,(13)(\bar 1\bar 2)}_a \Phi^{1,3,\bar 1\bar 2} (\Phi^{2,1,3(\bar 1\bar 2)})^{-1}(X^{21, 3})^{-1} R^{2,1} \Big)\\
	&=: P.
\end{align*}
Now we use
\begin{align}\label{eq:xpp}
	X^{12, 3} \Phi^{1,2,3(\bar 1\bar 2)} (\Phi^{2,3,\bar 1\bar 2})^{-1} &= \braid{
		\pp{[\bar 1, \bar 2], [[1, 2], 3]}
		\br{1/4, 2/5, 3/1, 4/2, 5/3}
		\pp{[1, 2], [3, [\bar 1, \bar 2]]}
		\br{1/1, 2/2, 3/3, 4/4, 5/5}
		\pp{1, [2, [3, [\bar 1, \bar 2]]]}
		\br{1/1, 2/2, 3/3, 4/4, 5/5}
		\pp{1, [[2, 3], [\bar 1, \bar 2]]}
	} = \braid[1.1]{
		\pp{[\bar 1, \bar 2], [[1, 2], 3]}
		\br{1/1, 2/2, 3/3, 4/4, 5/5}
		\pp{[\bar 1, \bar 2], [1, [2, 3]]}
		\br{1/4, 2/5, 3/1, 4/2, 5/3}
		\pp{1, [[2, 3], [\bar 1, \bar 2]]}
	} = \Phi^{1,2,3} X^{1, 23} 
\end{align}
to obtain
\begin{align*}
	P &= Z'_g\Big(\Phi^{1,2,3} X^{1, 23}  W^{1,(23)(\bar 1\bar 2)}_a (X^{1, 23})^{-1} (\Phi^{1,2,3})^{-1} R^{1,2} \Phi^{2,1,3} X^{2, 13}  W^{2,(13)(\bar 1\bar 2)}_a (X^{2, 13})^{-1} (\Phi^{2,1,3})^{-1} R^{2,1} \Big)\\
	&= \varphi(t_{12},t_{23}) I_g(Z_g)(W_a^{1,2})^{1,23} \varphi(t_{12},t_{23})^{-1} e^{t_{12}/2} \varphi(t_{21},t_{13}) I_g(Z_g)(W_a^{1,2})^{2,13} \varphi(t_{21},t_{13})^{-1} e^{t_{12}/2}.
\end{align*}
This was the case $1\leq a\leq g$. For $a = g+1$, we first deal with $W = A$, in which case, we have
\begin{align*}
	I_g(Z_g)(A_{g+1}^{1,2})^{12,3} &= Z'_g\Big( \braid[0.6]{
		\pp{[\bar 1, \bar 2], [[1, 2], 3]}
		\br{1/1, 2/4, 3/2, 4/3, 5/5}
		\br{1/1, 2/3, 3/4, 4/2, 5/5}
		\pp{[\bar 1, \bar 2], [[1, 2], 3]}
	} \Big)e^{(t_{11} + t_{22} + 2t_{12})/2},
\end{align*}
On the other hand, we have
\begin{align*}
	&\varphi(t_{12},t_{23}) I_g(Z_g)(A_{g+1}^{1,2})^{1,23} \varphi(t_{12},t_{23})^{-1} e^{t_{12}/2} \varphi(t_{21},t_{13}) I_g(Z_g)(A_{g+1}^{1,2})^{2,13} \varphi(t_{21},t_{13})^{-1} e^{t_{12}/2}\\
	&= Z'_g\Bigg(\braid[0.55]{
		\pp{[\bar 1, \bar 2], [[1, 2], 3]}
		\br{1/1, 2/3, 3/2, 4/4, 5/5}
		\br{1/1, 2/3, 3/2, 4/4, 5/5}
		\br{1/1, 2/2, 3/4, 4/3, 5/5}
		\br{1/1, 2/3, 3/2, 4/4, 5/5}
		\br{1/1, 2/3, 3/2, 4/4, 5/5}
		\br{1/1, 2/2, 3/4, 4/3, 5/5}
		\pp{[\bar 1, \bar 2], [[1, 2], 3]}
	}\Bigg) e^{(t_{11} + t_{22})/2} = Z'_g\Bigg(\braid[0.55]{
		\pp{[\bar 1, \bar 2], [[1, 2], 3]}
		\br{1/1, 2/4, 3/2, 4/3, 5/5}
		\br{1/1, 2/3, 3/4, 4/2, 5/5}
		\br{1/1, 2/2, 3/4, 4/3, 5/5}
		\br{1/1, 2/2, 3/4, 4/3, 5/5}
		\pp{[\bar 1, \bar 2], [[1, 2], 3]}
	}\Bigg) e^{(t_{11} + t_{22})/2},
\end{align*}
so they are equal. For $W = B$, we have
\begin{align*}
	e^{t_{12}/2} I_g(Z_g)(B_{g+1}^{1,2})^{12,3} e^{-t_{12}/2} &= e^{(t_{11} + t_{22} + 2t_{12})/2} Z'_g\bigg( \braid[0.6]{
		\pp{[\bar 1, \bar 2], [[2, 1], 3]}
		\br{1/2, 2/3, 3/4, 4/1, 5/5}
		\br{1/1, 2/3, 3/4, 4/2, 5/5}
		\pp{[[[1, 2], \bar 1], \bar 2], 3}
	} \bigg) \,e^{-x^{g+1}_1 - x^{g+1}_2} Z'_g\bigg( \braid[1]{
		\pp{[\bar 1, [\bar 2, [1, 2]]], 3}
		\br{1/1, 2/2, 4/3, 3/4, 5/5}
		\pp{[\bar 1, \bar 2], [[2, 1], 3]}
	}\bigg)\\
	&= e^{(t_{11} + t_{22} + 2t_{12})/2} Z'_g\bigg( \braid{
		\pp{[\bar 1, \bar 2], [[2, 1], 3]}
		\br{1/3, 2/4, 3/1, 4/2, 5/5}
		\pp{[[[2, 1], \bar 1], \bar 2], 3}
	} \bigg) \,e^{-x^{g+1}_1 - x^{g+1}_2} Z'_g\bigg( \braid[1]{
		\pp{[\bar 1, [\bar 2, [2, 1]]], 3}
		\br{1/1, 2/2, 3/3, 4/4, 5/5}
		\pp{[\bar 1, \bar 2], [[2, 1], 3]}
	}\bigg)\\
	&=: e^{(t_{11} + t_{22} + 2t_{12})/2} Z'_g( P_1 ) e^{-x^{g+1}_1 - x^{g+1}_2} Z'_g( P_2 ).
\end{align*}
On the other hand, we have
\begin{align*}
	&e^{t_{12}/2} \varphi(t_{12}, t_{23}) I_g(Z_g)(B_{g+1}^{1,2})^{1,23} \varphi(t_{12}, t_{23})^{-1}e^{t_{12}/2} \varphi(t_{21}, t_{13}) I_g(Z_g)(B_{g+1}^{1,2})^{2,13} \varphi(t_{21}, t_{13})^{-1}\\
	&= Z'_g\bigg( \braid{
		\pp{[\bar 1, \bar 2], [[2, 1], 3]}
		\br{1/2, 2/3, 3/4, 4/1, 5/5}
		\pp{[[1, \bar 1], \bar 2], [2, 3]}
	} \bigg) \,e^{-x^{g+1}_1} Z'_g\bigg( \braid[0.6]{
		\pp{[\bar 1, [\bar 2, 1]], [2, 3]}
		\br{1/1, 2/2, 3/4, 4/3, 5/5}
		\br{1/2, 2/3, 3/1, 4/4, 5/5}
		\pp{[[2, \bar 1], \bar 2], [1, 3]}
	}\bigg) \,e^{-x^{g+1}_2} Z'_g\bigg( \braid{
		\pp{[\bar 1, [\bar 2, 2]], [1, 3]}
		\br{1/1, 2/2, 3/3, 4/4, 5/5}
		\pp{[\bar 1, \bar 2], [[2, 1], 3]}
	}\bigg) e^{(t_{11} + t_{22})/2}\\
	&= Z'_g\bigg( \braid{
		\pp{[\bar 1, \bar 2], [[2, 1], 3]}
		\br{1/2, 2/3, 3/4, 4/1, 5/5}
		\pp{[[1, \bar 1], \bar 2], [2, 3]}
	} \bigg) \,e^{-x^{g+1}_1} Z'_g\bigg( \braid[0.6]{
		\pp{[\bar 1, [\bar 2, 1]], [2, 3]}
		\br{1/2, 2/3, 3/4, 4/1, 5/5}
		\pp{[[2, \bar 1], [\bar 2, 1]], 3}
		\br{1/1, 2/2, 3/3, 4/4, 5/5}
		\pp{[[2, \bar 1], \bar 2], [1, 3]}
	}\bigg) \,e^{-x^{g+1}_2} Z'_g\bigg( \braid{
		\pp{[\bar 1, [\bar 2, 2]], [1, 3]}
		\br{1/1, 2/2, 3/3, 4/4, 5/5}
		\pp{[\bar 1, \bar 2], [[2, 1], 3]}
	}\bigg) e^{(t_{11} + t_{22})/2}.
\end{align*}
Now we focus on the middle diagram of the right-hand side. Within the top half, the strands labelled by $\bar 2$ and $1$ are parallel and inside the innermost parenthesis, which means that we can apply Lemma \ref{lem:parallelstrands} (c). The bottom half also has the same type of parallel strands, namely $2$ and $\bar 1$. Therefore, the above is equal to
\begin{align*}
	&Z'_g\bigg( \braid{
		\pp{[\bar 1, \bar 2], [[2, 1], 3]}
		\br{1/2, 2/3, 3/4, 4/1, 5/5}
		\pp{[[1, \bar 1], \bar 2], [2, 3]}
	} \bigg) Z'_g\bigg( \braid{
		\pp{[[1, \bar 1], \bar 2], [2, 3]}
		\br{1/2, 2/3, 3/4, 4/1, 5/5}
		\pp{[[2, [1, \bar 1]], \bar 2], 3}
	}\bigg) \,e^{- x^{g+1}_1 - x^{g+1}_2}\\
	&\qquad Z'_g\bigg( \braid{
		\pp{[\bar 1, [[\bar 2, 2], 1]], 3}
		\br{1/1, 2/2, 3/3, 4/4, 5/5}
		\pp{[\bar 1, [\bar 2, 2]], [1, 3]}
	}\bigg) Z'_g\bigg( \braid{
		\pp{[\bar 1, [\bar 2, 2]], [1, 3]}
		\br{1/1, 2/2, 3/3, 4/4, 5/5}
		\pp{[\bar 1, \bar 2], [[2, 1], 3]}
	}\bigg) e^{(t_{11} + t_{22})/2}\\
	&= Z'_g\bigg( \braid[0.6]{
		\pp{[\bar 1, \bar 2], [[2, 1], 3]}
		\br{1/2, 2/3, 3/4, 4/1, 5/5}
		\br{1/2, 2/3, 3/4, 4/1, 5/5}
		\pp{[[2, [1, \bar 1]], \bar 2], 3}
	}\bigg) \,e^{-x^{g+1}_1 - x^{g+1}_2}  Z'_g\bigg( \braid{
		\pp{[\bar 1, [[\bar 2, 2], 1]], 3}
		\br{1/1, 2/2, 3/3, 4/4, 5/5}
		\pp{[\bar 1, \bar 2], [[2, 1], 3]}
	}\bigg) e^{(t_{11} + t_{22})/2}\\
	&=: Z'_g( P_3 ) e^{-x^{g+1}_1 - x^{g+1}_2}  Z'_g( P_4 ) e^{(t_{11} + t_{22})/2}.
\end{align*}
Now we compare these two; we have
\begin{align*}
	P_1^{-1}P_3 = \braid{
		\pp{[[[2, 1], \bar 1], \bar 2], 3}
		\br{3/1, 4/2, 1/3, 2/4, 5/5}
		\pp{[\bar 1, \bar 2], [[2, 1], 3]}
		\br{1/2, 2/3, 3/4, 4/1, 5/5}
		\br{1/2, 2/3, 3/4, 4/1, 5/5}
		\pp{[[2, [1, \bar 1]], \bar 2], 3}
	} = \braid[0.6]{
		\pp{[[[2, 1], \bar 1], \bar 2], 3}
		\br{1/2, 2/1, 3/3, 4/4, 5/5}
		\br{1/2, 2/1, 3/3, 4/4, 5/5}
		\pp{[[2, [1, \bar 1]], \bar 2], 3}
	},\quad 
	P_4P_2^{-1} = \braid[0.6]{
		\pp{[\bar 1, [[\bar 2, 2], 1]], 3}
		\br{1/1, 2/2, 3/3, 4/4, 5/5}
		\pp{[\bar 1, \bar 2], [[2, 1], 3]}
		\br{1/1, 2/2, 3/3, 4/4, 5/5}
		\pp{[\bar 1, [\bar 2, [2, 1]]], 3}
	} = \braid{
		\pp{[\bar 1, [[\bar 2, 2], 1]], 3}
		\br{1/1, 2/2, 3/3, 4/4, 5/5}
		\pp{[\bar 1, [\bar 2, [2, 1]]], 3}
	}
\end{align*}
so that 
\begin{align}
	&e^{-t_{12}} Z'_g(P_1^{-1}P_3) e^{-x^{g+1}_1 - x^{g+1}_2} Z'_g(P_4P_2^{-1})\nonumber\\
	&= e^{-t_{12}} Z'_g\bigg(\braid[0.6]{
		\pp{[[[2, 1], \bar 1], \bar 2], 3}
		\br{1/2, 2/1, 3/3, 4/4, 5/5}
		\br{1/2, 2/1, 3/3, 4/4, 5/5}
		\pp{[[2, [1, \bar 1]], \bar 2], 3}
	}\bigg)\, e^{-x^{g+1}_1 - x^{g+1}_2} Z'_g\bigg(\braid{
		\pp{[\bar 1, [[\bar 2, 2], 1]], 3}
		\br{1/1, 2/2, 3/3, 4/4, 5/5}
		\pp{[\bar 1, [\bar 2, [2, 1]]], 3}
	}\bigg)\nonumber\\
	&= Z'_g\bigg(\braid{
		\pp{[[[2, 1], \bar 1], \bar 2], 3}
		\br{1/1, 2/2, 3/3, 4/4, 5/5}
		\pp{[[2, [1, \bar 1]], \bar 2], 3}
	}\bigg)\, e^{-x^{g+1}_1 - x^{g+1}_2} Z'_g\bigg(\braid{
		\pp{[\bar 1, [[\bar 2, 2], 1]], 3}
		\br{1/1, 2/2, 3/3, 4/4, 5/5}
		\pp{[\bar 1, [\bar 2, [2, 1]]], 3}
	}\bigg)\nonumber\\
	&= \mu_{g;3}(\varphi(t_{21}, z_1^{\bar 1})) e^{-x^{g+1}_1 - x^{g+1}_2} \mu_{g;3}(\varphi(z^{\bar 2}_2, t_{21})).\label{eq:Dg+1B}
\end{align}
Since we have
\[
	e^{x^{g+1}_1 + x^{g+1}_2}\mu_{g;3}(z^{\bar 1}_1) = \mu_{g;3}(-z^{\bar 2}_1 - t_{12} - t_{11}) e^{x^{g+1}_1 + x^{g+1}_2}
\]
by Lemma \ref{lem:conj}, the expression \eqref{eq:Dg+1B} is equal to
\begin{align*}
	&e^{-x^{g+1}_1 - x^{g+1}_2} \mu_{g;3}\big(\varphi(t_{21}, -z^{\bar 2}_1 - t_{21} - t_{11})\varphi(z^{\bar 2}_2, t_{21})\big)\\
	&= e^{-x^{g+1}_1 - x^{g+1}_2} \mu_{g;3}\big(\varphi(t_{21}, z^{\bar 2}_2)\varphi(z^{\bar 2}_2, t_{21})\big)\\
	&= e^{-x^{g+1}_1 - x^{g+1}_2}.
\end{align*}
This completes the proof of $(\mathrm{D}'_{g+1})$.\\

\noindent$(\mathrm{N}_{g+1})$ $\left( \Phi^{1,2,3}W_b^{1,23}(\Phi^{1,2,3})^{-1}, R^{1,2}\Phi^{2,1,3}V_a^{2,13}(\Phi^{2,1,3})^{-1} (R^{1,2})^{-1} \right) = \id_{(12)3}$ for $W, V\in \{A,B\}$ and $1\leq a<b\leq g+1$.

For $1\leq a<b\leq g$, we compute
\begin{align*}
	& \left( \varphi(t_{12}, t_{23}) I_g(Z_g)(W_b^{1,2})^{1,23} \varphi(t_{12}, t_{23})^{-1}, e^{t_{12}/2} \varphi(t_{21}, t_{13}) I_g(Z_g)(V_a^{1,2})^{2,13}\varphi(t_{21}, t_{13})^{-1} e^{-t_{12}/2} \right)\\
	&= Z'_g \Big( \Phi^{1,2,3} X^{1, 23} W_b^{1,(23)(\bar 1\bar 2)} (X^{1, 23})^{-1} (\Phi^{1,2,3})^{-1} ,\\
	&\qquad \qquad R^{1,2}\Phi^{2,1,3} X^{2, 13} V_a^{2,(13)(\bar 1\bar 2)} (X^{2, 13})^{-1} (\Phi^{2,1,3})^{-1}(R^{1,2})^{-1} \Big).
\end{align*}
By \eqref{eq:xpp}, the above is equal to
\begin{align*}
	&Z'_g \Big( X^{12, 3} \Phi^{1,2,3(\bar 1\bar 2)} (\Phi^{2,3,\bar 1\bar 2})^{-1} W_b^{1,(23)(\bar 1\bar 2)} \Phi^{2,3,\bar 1\bar 2} (\Phi^{1,2,3(\bar 1\bar 2)})^{-1} (X^{12, 3})^{-1},\\
	&\qquad \quad R^{1,2} X^{21, 3} \Phi^{2,1,3(\bar 1\bar 2)} (\Phi^{1,3,\bar 1\bar 2})^{-1} V_a^{2,(13)(\bar 1\bar 2)} \Phi^{1,3,\bar 1\bar 2}(\Phi^{2,1,3(\bar 1\bar 2)})^{-1} (X^{21, 3})^{-1} (R^{1,2})^{-1} \Big)\\
	&= Z'_g \left( X^{12, 3} \Big(\Phi^{1,2,3(\bar 1\bar 2)} W_b^{1,2(3(\bar 1\bar 2))} (\Phi^{1,2,3(\bar 1\bar 2)})^{-1}, R^{1,2}  \Phi^{2,1,3(\bar 1\bar 2)} V_a^{2,1(3(\bar 1\bar 2))} (\Phi^{2,1,3(\bar 1\bar 2)})^{-1} (R^{1,2})^{-1} \Big) (X^{12, 3})^{-1} \right)\\
	&= 1.
\end{align*}

For $1\leq a\leq g$ and $b = g+1$, we start with the case $W = A$. In that case, we have
\begin{align*}
	&\Big( \varphi(t_{12}, t_{23}) I_g(Z_g)(A_{g+1}^{1,2})^{1,23} \varphi(t_{12}, t_{23})^{-1}, e^{t_{12}/2} \varphi(t_{21}, t_{13}) I_g(Z_g)(V_a^{1,2})^{2,13}\varphi(t_{21}, t_{13})^{-1} e^{-t_{12}/2} \Big)\\
	&= Z'_g\Big(\Big( \Phi^{1,2,3} \braid[0.6]{
		\pp{[\bar 1, \bar 2], [1, [2, 3]]}
		\br{1/1, 2/3, 3/2, 4/4, 5/5}
		\br{1/1, 2/3, 3/2, 4/4, 5/5}
		\pp{[\bar 1, \bar 2], [1, [2, 3]]}
	} (\Phi^{1,2,3})^{-1}, R^{1,2}\Phi^{2,1,3} X^{2, 13} V_a^{2, (13)(\bar 1\bar 2)} (X^{2, 13})^{-1} (\Phi^{2,1,3})^{-1} (R^{1,2})^{-1} \Big)\Big)\\
	&= Z'_g\left( X^{12, 3} R^{1,2}\Phi^{2,1,3(\bar 1\bar 2)} \Big( Q, V_a^{2, 1(3(\bar 1\bar 2))} \Big) (\Phi^{2,1,3(\bar 1\bar 2)})^{-1} (R^{1,2})^{-1} (X^{12, 3})^{-1} \right)
\end{align*}
where 
\begin{align*}
	Q := (\Phi^{2,1,3(\bar 1\bar 2)})^{-1} (R^{1,2})^{-1} (X^{12, 3})^{-1} \Phi^{1,2,3} \braid[0.6]{
		\pp{[\bar 1, \bar 2], [1, [2, 3]]]}
		\br{1/1, 2/3, 3/2, 4/4, 5/5}
		\br{1/1, 2/3, 3/2, 4/4, 5/5}
		\pp{[\bar 1, \bar 2], [1, [2, 3]]]}
	} (\Phi^{1,2,3})^{-1} X^{12, 3} R^{1,2}\Phi^{2,1,3(\bar 1\bar 2)}
	&= \braid[0.6]{
		\pp{2, [1, [3, [\bar 1, \bar 2]]]}
		\br{1/1, 2/2, 4/5, 5/3, 3/4}
		\br{1/1, 2/3, 3/2, 4/4, 5/5}
		\br{1/1, 2/3, 3/2, 4/4, 5/5}
		\br{1/1, 2/2, 5/4, 3/5, 4/3}
		\pp{2, [1, [3, [\bar 1, \bar 2]]]}
	}
\end{align*}
so that $ \Big( Q, V_a^{2, 1(3(\bar 1\bar 2))} \Big) = 1$ as $Q$ is a braid inside $1(3(\bar 1\bar 2))$. This shows the case $W = A$. 

For $W = B$, we compute
\begin{align*}
	&\Big(\varphi(t_{12}, t_{23}) I_g(Z_g)(B_{g+1}^{1,2})^{1,23} \varphi(t_{12}, t_{23})^{-1}, e^{t_{12}/2} \varphi(t_{21}, t_{13}) I_g(Z_g)(V_a^{1,2})^{2,13}\varphi(t_{21}, t_{13})^{-1} e^{-t_{12}/2} \Big)\\
	&= \Big( Z'_g\bigg( \braid{
		\pp{[\bar 1, \bar 2], [[1, 2], 3]]}
		\br{1/2, 2/3, 3/1, 4/4, 5/5}
		\pp{[[1, \bar 1], \bar 2], [2, 3]}
	} \bigg) \,e^{-x^{g+1}_1} Z'_g\bigg( \braid{
		\pp{[\bar 1, [\bar 2, 1]], [2, 3]}
		\br{1/1, 2/2, 3/3, 4/4, 5/5}
		\pp{[\bar 1, \bar 2], [[1, 2], 3]}
	}\bigg),\\
	&\qquad Z'_g(R^{1,2}\Phi^{2,1,3} X^{2, 13} V_a^{2, (13)(\bar 1\bar 2)} (X^{2, 13})^{-1}(\Phi^{2,1,3})^{-1} (R^{1,2})^{-1}) \Big)\\
	&= Z'_g(R^{1,2}\Phi^{2,1,3} X^{2, 13}) \Big( Q, Z'_g(V_a^{2, (13)(\bar 1\bar 2)})\Big) Z'_g((X^{2, 13})^{-1}(\Phi^{2,1,3})^{-1} (R^{1,2})^{-1})
\end{align*}
where
\begin{align*}
	Q &:= Z'_g\bigg( (X^{2, 13})^{-1}(\Phi^{2,1,3})^{-1} (R^{1,2})^{-1} \braid{
		\pp{[\bar 1, \bar 2], [[1, 2], 3]]}
		\br{1/2, 2/3, 3/1, 4/4, 5/5}
		\pp{[[1, \bar 1], \bar 2], [2, 3]}
	} \bigg) \,e^{-x^{g+1}_1} Z'_g\bigg( \braid{
		\pp{[\bar 1, [\bar 2, 1]], [2, 3]}
		\br{1/1, 2/2, 3/3, 4/4, 5/5}
		\pp{[\bar 1, \bar 2], [[1, 2], 3]}
	} R^{1,2}\Phi^{2,1,3} X^{2, 13} \bigg)\\
	&= Z'_g\bigg( \braid[1]{
		\pp{2, [[1, 3], [\bar 1,\bar 2]]}
		\br{4/1, 5/2, 1/3, 2/4, 3/5}
		\br{1/1, 2/2, 4/3, 3/4, 5/5}
		\br{1/2, 2/3, 3/1, 4/4, 5/5}
		\pp{[[1, \bar 1], \bar 2], [2, 3]}
	} \bigg) \,e^{-x^{g+1}_1} Z'_g\bigg( \braid[1]{
		\pp{[\bar 1, [\bar 2, 1]], [2, 3]}
		\br{1/2, 2/3, 3/4, 4/1, 5/5}
		\pp{2, [\bar 1, [[\bar 2, 1], 3]]}
		\br{1/1, 2/4, 3/5, 4/2, 5/3}
		\pp{2, [[1, 3], [\bar 1,\bar 2]]}
	} \bigg)\\
	&\overset{\ref{lem:parallelstrands}}= Z'_g\bigg( \braid[1]{
		\pp{2, [[1, 3], [\bar 1,\bar 2]]}
		\br{4/1, 5/2, 1/3, 2/4, 3/5}
		\br{1/1, 2/2, 4/3, 3/4, 5/5}
		\br{1/2, 2/3, 3/1, 4/4, 5/5}
		\pp{[[1, \bar 1], \bar 2], [2, 3]}
		\br{1/2, 2/3, 3/4, 4/1, 5/5}
		\pp{2, [[1, \bar 1], [\bar 2, 3]]}
	} \bigg) \,e^{-x^{g+1}_1} Z'_g\bigg( \braid[1]{
		\pp{2, [\bar 1, [[\bar 2, 1], 3]]}
		\br{1/1, 2/4, 3/5, 4/2, 5/3}
		\pp{2, [[1, 3], [\bar 1,\bar 2]]}
	} \bigg)\\
	&= Z'_g\bigg( \braid[1]{
		\pp{2, [[1, 3], [\bar 1,\bar 2]]}
		\br{1/1, 2/2, 4/3, 5/4, 3/5}
		\pp{2, [[1, \bar 1], [\bar 2, 3]]}
	} \bigg) \,e^{-x^{g+1}_1} Z'_g\bigg( \braid[1]{
		\pp{2, [\bar 1, [[\bar 2, 1], 3]]}
		\br{1/1, 2/4, 3/5, 4/2, 5/3}
		\pp{2, [[1, 3], [\bar 1,\bar 2]]}
	} \bigg).
\end{align*}

Now that we have
\[
	Z_g(V_a^{2, 1}) \in \exp(\mathfrak{t}_{g,\{1\};\{2\}}^f) \cong \exp(L(x_2^b, y_2^b; 1\leq b\leq g) \oplus \mathbb{K}t_{22}),
\]
$Z_g(V_a^{2, (13)(\bar 1\bar 2)})$ can also be expressed using only $x_2^b$, $y_2^b \,(1\leq b\leq g)$ and $t_{22}$ in $\exp(\mathfrak{t}_{g,\mathbf{2};3}^f)$, and so is $Z'_g(V_a^{2, (13)(\bar 1\bar 2)})$ in $\exp(\mathfrak{t}_{g+1;3}^f)$. On the other hand, $Q$ is the image of a series in $t_{13}, z_i^{\bar 1}, z_i^{\bar 2} (i=1,3), x_1^{g+1}$ by $\mu_{g; 3}$. These elements mutually commute; for example, we have
\[
	[x_2^b, \mu_{g;3}(z_i^{\bar 1})] = \Big[x_2^b, \frac{\ad{x_i^{g+1}}}{1 - e^{\ad{x_i^{g+1}}}}(y_i^{g+1}) - \frac{t_{ii}}2\Big],
\]
which is zero by the relation $[x_2^b, x_i^{g+1}] = [x_2^b, y_i^{g+1}] = 0$ when $b\neq g+1$ and $i\neq 2$. Therefore, we have
\[
	\Big( Q, Z'_g(V_a^{2, (13)(\bar 1\bar 2)})\Big) = 1
\]
and this completes the proof of $(\mathrm{N}_{g+1})$.\\

\noindent $(\mathrm{E}1_{g+1})$ $R^{1,2}R^{2,1} = \left( R^{1,2}\Phi^{2,1,3}A_a^{2,13}(\Phi^{2,1,3})^{-1}R^{2,1}, \Phi^{1,2,3}B_a^{1,23}(\Phi^{1,2,3})^{-1} \right)$ for $1\leq a\leq g+1$.

For $1\leq a\leq g$, we have
\begin{align*}
	&\left( e^{t_{12}/2} \varphi(t_{21}, t_{13}) I_g(Z_g)(A_a^{1,2})^{2,13} \varphi(t_{21}, t_{13})^{-1} e^{t_{12}/2}, \varphi(t_{12}, t_{23}) I_g(Z_g)(B_a^{1,2})^{1,23} \varphi(t_{12}, t_{23})^{-1} \right)\\
	&= Z'_g\Big(\Big(R^{1,2}\Phi^{2,1,3}X^{2, 13} A_a^{2,(13)(\bar 1\bar 2)} (X^{2, 13})^{-1}(\Phi^{2,1,3})^{-1} R^{2,1}, \Phi^{1,2,3} X^{1, 23} B_a^{1,(23)(\bar 1\bar 2)} (X^{1, 23})^{-1}(\Phi^{1,2,3})^{-1} \Big)\Big)\\
	&\overset{\eqref{eq:xpp}}= Z'_g\Big(\Big(R^{1,2} X^{21, 3} \Phi^{2,1,3(\bar 1\bar 2)} (\Phi^{1,3,\bar 1\bar 2})^{-1} A_a^{2,(13)(\bar 1\bar 2)} \Phi^{1,3,\bar 1\bar 2} (\Phi^{2,1,3(\bar 1\bar 2)})^{-1} (X^{21, 3} )^{-1} R^{2,1},\\
	&\qquad \quad X^{12, 3} \Phi^{1,2,3(\bar 1\bar 2)} (\Phi^{2,3,\bar 1\bar 2})^{-1} B_a^{1,(23)(\bar 1\bar 2)} \Phi^{2,3,\bar 1\bar 2} (\Phi^{1,2,3(\bar 1\bar 2)} )^{-1} (X^{12, 3})^{-1}\Big)\Big)\\
	&= Z'_g\Big(X^{12, 3}  \Big(R^{1,2} \Phi^{2,1,3(\bar 1\bar 2)}A_a^{2,1(3(\bar 1\bar 2))} (\Phi^{2,1,3(\bar 1\bar 2)})^{-1} R^{2,1}, \Phi^{1,2,3(\bar 1\bar 2)} B_a^{1,2(3(\bar 1\bar 2))} (\Phi^{1,2,3(\bar 1\bar 2)} )^{-1} \Big) (X^{12, 3})^{-1}\Big)\\
	&\overset{(\mathrm{E}1_{g})}= Z'_g\Big(X^{12, 3} R^{1,2}R^{2,1} (X^{12, 3})^{-1}\Big)\\
	&= e^{t_{12}}.
\end{align*}

For $a = g+1$, we have
\begin{align*}
	& \left( e^{t_{12}/2} \varphi(t_{21}, t_{13}) I_g(Z_g)(A_{g+1}^{1,2})^{2,13} \varphi(t_{21}, t_{13})^{-1} e^{t_{12}/2}, \varphi(t_{12}, t_{23}) I_g(Z_g)(B_{g+1}^{1,2})^{1,23} \varphi(t_{12}, t_{23})^{-1} \right)\\
	&= \Big( Z'_g\bigg(\braid[0.6]{
		\pp{[\bar 1, \bar 2], [[1, 2], 3]}
		\br{1/1, 2/3, 3/4, 4/2, 5/5}
		\br{1/1, 2/4, 3/2, 4/3, 5/5}
		\pp{[\bar 1, \bar 2], [[1, 2], 3]}
	} \bigg), Z'_g\bigg(\braid{
		\pp{[\bar 1, \bar 2], [[1, 2], 3]}
		\br{1/2, 2/3, 3/1, 4/4, 5/5}
		\pp{[[1, \bar 1], \bar 2], [2, 3]}
	} \bigg) \,e^{-x^{g+1}_1} Z'_g\bigg( \braid{
		\pp{[\bar 1, [\bar 2, 1]], [2, 3]}
		\br{1/1, 2/2, 3/3, 4/4, 5/5}
		\pp{[\bar 1, \bar 2], [[1, 2], 3]}
	}\bigg)\Big)\\
	&= Z'_g\bigg(\braid[0.6]{
		\pp{[\bar 1, \bar 2], [[1, 2], 3]}
		\br{1/1, 2/3, 3/4, 4/2, 5/5}
		\br{1/1, 2/4, 3/2, 4/3, 5/5}
		\br{1/2, 2/3, 3/1, 4/4, 5/5}
		\pp{[[1, \bar 1], \bar 2], [2, 3]}
	} \bigg) e^{-x^{g+1}_1} Z'_g\bigg( \braid[0.6]{
		\pp{[\bar 1, [\bar 2, 1]], [2, 3]}
		\br{1/1, 4/2, 2/3, 3/4, 5/5}
		\br{1/1, 3/2, 4/3, 2/4, 5/5}
		\pp{[\bar 1, [\bar 2, 1]], [2, 3]}
	} \bigg) e^{x^{g+1}_1} Z'_g\bigg(\braid{
		\pp{[[1, \bar 1], \bar 2], [2, 3]}
		\br{2/1, 3/2, 1/3, 4/4, 5/5}
		\pp{[\bar 1, \bar 2], [[1, 2], 3]}
	}\bigg)\\
	&= Z'_g\bigg(\braid[0.6]{
		\pp{[\bar 1, \bar 2], [[1, 2], 3]}
		\br{1/1, 2/3, 3/4, 4/2, 5/5}
		\br{1/1, 2/4, 3/2, 4/3, 5/5}
		\br{1/2, 2/3, 3/1, 4/4, 5/5}
		\pp{[[1, \bar 1], \bar 2], [2, 3]}
		\br{1/1, 2/2, 4/3, 3/4, 5/5}
		\br{1/1, 2/2, 4/3, 3/4, 5/5}
		\pp{[[1, \bar 1], \bar 2], [2, 3]}
		\br{2/1, 3/2, 1/3, 4/4, 5/5}
		\pp{[\bar 1, \bar 2], [[1, 2], 3]}
	}\bigg) = Z'_g\bigg(\braid[0.6]{
		\pp{[\bar 1, \bar 2], [[1, 2], 3]}
		\br{1/1, 2/2, 4/3, 3/4, 5/5}
		\br{1/1, 2/2, 4/3, 3/4, 5/5}
		\pp{[\bar 1, \bar 2], [[1, 2], 3]}
	}\bigg) = e^{t_{12}}.
\end{align*}
This completes the proof of (E$1_{g+1}$).\\

\noindent $(\mathrm{E}2_{g+1})$ $R^{1,2}R^{2,1}(F^{1,2})^{-2g} = ((A_{g+1}^{1,2})^{-1}, B^{1,2}_{g+1})\cdots ((A^{1,2}_1)^{-1}, B^{1,2}_1)$.

We compute
\begin{align*}	
	&\big(I_g(Z_g)(A_{g+1}^{1,2})^{-1}, I_g(Z_g)(B^{1,2}_{g+1})\big) \cdots \big(I_g(Z_g)(A^{1,2}_1)^{-1}, I_g(Z_g)(B^{1,2}_1)\big)\\
	&= \big(I_g(Z_g)(A_{g+1}^{1,2})^{-1}, I_g(Z_g)(B^{1,2}_{g+1})\big)\cdot Z'_g\big(X^{1, 2} ((A_g^{1,2(\bar 1\bar 2)})^{-1}, B^{1,2(\bar 1\bar 2)}_g)\cdots ((A^{1,2(\bar 1\bar 2)}_1)^{-1}, B^{1,2(\bar 1\bar 2)}_1) (X^{1, 2})^{-1}\big)\\
	&\overset{(\mathrm{E}2_{g+1})}= \Big(Z'_g\bigg(\braid[0.6]{
		\pp{[\bar 1, \bar 2], [1, 2]}
		\br{1/1, 3/2, 2/3, 4/4}
		\br{1/1, 3/2, 2/3, 4/4}
		\pp{[\bar 1, \bar 2], [1, 2]}
	}\bigg),  Z'_g\bigg( \braid{
		\pp{[\bar 1, \bar 2], [1, 2]}
		\br{1/2, 2/3, 3/1, 4/4}
		\pp{[[1, \bar 1], \bar 2], 2}
	} \bigg) \,e^{-x^{g+1}_1} Z'_g\bigg( \braid{
		\pp{[\bar 1, [\bar 2, 1]], 2}
		\br{1/1, 2/2, 3/3, 4/4}
		\pp{[\bar 1, \bar 2], [1, 2]}
	}\bigg)\Big)\\
	&\qquad \quad Z'_g\big(X^{1, 2} R^{1,2(\bar 1\bar 2)}R^{2(\bar 1\bar 2),1}(F^{1,2(\bar 1\bar 2)})^{2(1-g)}(X^{1, 2})^{-1}\big)\\
	&= Z'_g\bigg(\braid[0.6]{
		\pp{[\bar 1, \bar 2], [1, 2]}
		\br{1/1, 3/2, 2/3, 4/4}
		\br{1/1, 3/2, 2/3, 4/4}
		\pp{[\bar 1, \bar 2], [1, 2]}
		\br{1/2, 2/3, 3/1, 4/4}
		\pp{[[1, \bar 1], \bar 2], 2}
	} \bigg) \,e^{-x^{g+1}_1} Z'_g\bigg( \braid[0.6]{
		\pp{[\bar 1, [\bar 2, 1]], 2}
		\br{1/1, 2/2, 3/3, 4/4}
		\pp{[\bar 1, \bar 2], [1, 2]}
		\br{1/1, 2/3, 3/2, 4/4}
		\br{1/1, 2/3, 3/2, 4/4}
		\pp{[\bar 1, \bar 2], [1, 2]}
		\br{1/1, 2/2, 3/3, 4/4}
		\pp{[\bar 1, [\bar 2, 1]], 2}
	}\bigg)\, e^{x^{g+1}_1} Z'_g\bigg( \braid{
		\pp{[[1, \bar 1], \bar 2], 2}
		\br{2/1, 3/2, 1/3, 4/4}
		\pp{[\bar 1, \bar 2], [1, 2]}
		\br{1/3, 2/4, 3/1, 4/2}
		\br{1/4, 2/1, 3/2, 4/3}
		\br{1/2, 2/3, 3/4, 4/1}
		\br{3/1, 4/2, 1/3, 2/4}
		\pp{[\bar1,\bar2], [1, 2]}
	}\bigg) Z'_g((F^{1,2(\bar 1\bar 2)})^{2(1-g)})\\
	&= Z'_g\bigg(\braid[0.6]{
		\pp{[\bar 1, \bar 2], [1, 2]}
		\br{1/1, 3/2, 2/3, 4/4}
		\br{1/2, 2/1, 3/3, 4/4}
		\pp{[[1, \bar 1], \bar 2], 2}
	} \bigg) \,e^{-x^{g+1}_1} Z'_g\bigg( \braid[0.6]{
		\pp{[\bar 1, [\bar 2, 1]], 2}
		\br{1/1, 2/3, 3/2, 4/4}
		\br{1/1, 2/3, 3/2, 4/4}
		\pp{[\bar 1, [\bar 2, 1]], 2}
	}\bigg)\, e^{x^{g+1}_1} Z'_g\bigg( \braid[0.8]{
		\pp{[[1, \bar 1], \bar 2], 2}
		\br{1/4, 2/1, 3/2, 4/3}
		\br{1/1, 2/2, 3/4, 4/3}
		\pp{[\bar1,\bar2], [1, 2]}
	}\bigg) Z'_g((F^{1,2(\bar 1\bar 2)})^{2(1-g)})\\
	&\overset{\ref{lem:conj}}= Z'_g\bigg(\braid[0.6]{
		\pp{[\bar 1, \bar 2], [1, 2]}
		\br{1/1, 3/2, 2/3, 4/4}
		\br{1/2, 2/1, 3/3, 4/4}
		\pp{[[1, \bar 1], \bar 2], 2}
		\br{2/1, 1/2, 3/3, 4/4}
		\br{2/1, 1/2, 3/3, 4/4}
		\pp{[[1, \bar 1], \bar 2], 2}
		\br{1/4, 2/1, 3/2, 4/3}
		\br{1/1, 2/2, 3/4, 4/3}
		\pp{[\bar1,\bar2], [1, 2]}
	}\bigg) e^{-t_{11}} Z'_g((F^{1,2(\bar 1\bar 2)})^{2(1-g)})\\
	&= e^{t_{12} - gt_{11}}.
\end{align*}
This completes the proof of $(\mathrm{E}2_{g+1})$ and of Theorem \ref{thm:inductive}.\qed\\

Finally, we give a topological description of the construction of $I_g(Z_g)$ in Theorem \ref{thm:inductive}.

\begin{definition}
A $\mathbf{PaB}^f$-module $\mathbf{PaB}^f_g(\mathbf{2}; -)$ in the SMC of groupoids is defined as follows. For each finite set $M$, the groupoid $\mathbf{PaB}^f_g(\mathbf{2}; M)$ is specified by
\begin{align*}
	\mathrm{Ob}(\mathbf{PaB}^f_g(\mathbf{2}; M)) &= \mathbf{PaTO}(M)\mbox{ and}\\
	\mathbf{PaB}^f_g(\mathbf{2}; M)(p,q) &= E_M^{\mathbf{PaB}^f_g}((\bar 1\bar 2)p, (\bar 1\bar 2)q)
\end{align*}
for $p,q\in \mathbf{PaTO}(M)$, where $E_M^{\mathbf{PaB}^f_g}$ was defined in \eqref{eq:kerP}. We denote by $\widehat{\mathbb{K}\mathbf{PaB}}{}^f_g(\mathbf{2}; -)$ the completion with respect to the filtration induced from the inclusion $\mathbb{K}\mathbf{PaB}^f_g(\mathbf{2}; -) \subset \mathbb{K}\mathbf{PaB}{}^f_g$.

Next, we define a natural morphism $m_{g;-}\colon \mathbf{PaB}^f_g(\mathbf{2}; -) \to \mathbf{PaB}^f_{g+1}$ of operad modules over $\mathbf{PaB}^f$ as the map induced to the fundamental groupoids from an embedding $\Sigma_{g,2} \hookrightarrow \Sigma_{g+1, 0}$ as in Figure \ref{fig:gluing_inductive}. This induces a continuous morphism
\[
	m_g\colon \widehat{\mathbb{K}\mathbf{PaB}}{}^f_g(\mathbf{2}; -) \to \widehat{\mathbb{K}\mathbf{PaB}}{}^f_{g+1}
\]
on the completions.

Finally, we define a $\mathbf{PaCD}^f$-module $\mathbf{PaCD}^f_g(\mathbf{2}; -)$ as follows. For each finite set $M$, we set
\begin{align*}
	\mathrm{Ob}(\mathbf{PaCD}^f_g(\mathbf{2}; M)) &= \mathbf{PaTO}(M) \mbox{ and}\\
	\mathbf{PaCD}^f_g(\mathbf{2}; M)(p,q) &= U(\mathfrak{t}^f_{g,\mathbf{2}; M}).
\end{align*}
The collection of maps $\mu_{g;M}\colon \mathfrak{t}^f_{g,\mathbf{2}; M} \to \mathfrak{t}^f_{g+1;M}$ for various $M$ naturally gives rise to a morphism
\[
	\mu_{g;-}\colon \mathbf{PaCD}^f_g(\mathbf{2}; -) \to \mathbf{PaCD}^f_{g+1} 
\]
of $\mathbf{PaCD}^f$-modules by Lemma-Definition \ref{lemdef:gplus1}.
\end{definition}

\begin{remark}
We expect the Lie algebra morphism $\mu_{g;M}\colon \mathfrak{t}^f_{g,\mathbf{2}; M} \to \mathfrak{t}^f_{g+1;M}$ to be obtained as the associated graded morphism of $m_{g;M} \colon \mathrm{PB}^f_{g,\mathbf{2}; M} \to \mathrm{PB}^f_{g+1; M}$ with respect to suitable filtrations. We note that $\mu_{g;M}$ is \emph{not} graded with respect to the grading explained in Section \ref{sec:dkla}, so we must use a filtration on $\mathrm{PB}^f_{g+1; M}$ different than the lower central series.
\end{remark}

Then, the gluing in Figure \ref{fig:gluing_inductive} and the construction of $I_g$ in Theorem \ref{thm:inductive} are precisely related in the following way:

\begin{theorem}\label{thm:mg}
For each $(Z, Z_g) \in \mathbf{Ass}_g(\mathbb{K})$, we have the commutative diagram
\begin{align}\label{eq:diagzgig}
\begin{tikzcd}[cramped, ampersand replacement=\&]
	 \widehat{\mathbb{K}\mathbf{PaB}}{}^f_g(\mathbf{2}; -) \arrow[r, "Z_g"]\arrow[d, "m_{g;-}"] \& \mathbf{PaCD}^f_g(\mathbf{2}; -) \arrow[d, "\mu_{g;-}"]\\
	 \widehat{\mathbb{K}\mathbf{PaB}}{}^f_{g+1} \arrow[r, "I_g(Z_{g})"] \&\mathbf{PaCD}^f_{g+1} 
\end{tikzcd}
\end{align}
of modules over
\begin{align}\label{eq:diagzid}
\begin{tikzcd}[cramped, ampersand replacement=\&]
	 \widehat{\mathbb{K}\mathbf{PaB}}{}^f \arrow[r, "Z"]\arrow[d, "\id"] \& \mathbf{PaCD}^f\phantom{.} \arrow[d, "\id"]\\
	  \widehat{\mathbb{K}\mathbf{PaB}}{} \arrow[r, "Z"] \&\mathbf{PaCD}^f.
\end{tikzcd}
\end{align}
\end{theorem}
\begin{proof}
First of all, \eqref{eq:diagzgig} is a diagram of modules over  \eqref{eq:diagzid}. In addition, the diagram \eqref{eq:diagzid} is clearly commutative. Moreover, $\mathbf{PaB}^f_g(\mathbf{2}; -)$ is linearly dense in $\widehat{\mathbb{K}\mathbf{PaB}}{}^f_g(\mathbf{2}; -)$ and all of the morphisms in \eqref{eq:diagzgig}  are continuous. Therefore, it is enough to show that \eqref{eq:diagzgig} commutes on some set of generators of $\mathbf{PaB}^f_g(\mathbf{2}; -)$ as a $\mathbf{PaB}^f$-module.

We put $C = \braid[0.6]{
	\pp{[\bar 1, \bar 2], [1, 2]}
	\br{1/1, 2/3, 3/2, 4/4}
	\br{1/1, 2/3, 3/2, 4/4}
	\pp{[\bar 1, \bar 2], [1, 2]}
}$ and $S = \{X^{1, 2} W_a^{1,2(\bar 1\bar 2)} (X^{1, 2})^{-1}\;(1\leq a\leq g), C\}$. We show that $S$ is such a set of generators. Let $\mathcal{P}$ be the $\mathbf{PaB}^f$-submodule of $\mathbf{PaB}^f_g(\mathbf{2}; -)$ generated by the identity braids and $S$. Then, what we want to show is $\mathcal{P}(M) = \mathbf{PaB}^f_g(\mathbf{2}; M)$, for any finite set $M$. For $p, q \in \mathbf{PaTO}(M)$, we have a map
\begin{align}\label{eq:pabtop}
	\mathbf{PaB}^f(M)(p,q) &\to \mathcal{P}(M)(p,q)\\
	\alpha &\mapsto \id_{(\bar 1\bar 2) 1} \circ_1 \alpha.\nonumber
\end{align}
In particular, $\mathcal{P}(M)(p,q)$ is non-empty. Then, for a fixed $p\in\mathbf{PaTO}(M)$, the equality $\mathcal{P}(M)(p,q) = \mathbf{PaB}^f_g(\mathbf{2}; M)(p,q)$ holds for all $q$ if and only if $\mathcal{P}(M)(p,p) = \mathbf{PaB}^f_g(\mathbf{2}; M)(p,p)$, which we prove from now on.

Firstly, we have $\mathbf{PaB}^f_g(\mathbf{2}; M)(p,p) \cong \mathrm{PB}^f_{g,\mathbf{2}; M}$. In the case of $M = \varnothing$, the group $\mathrm{PB}^f_{g,\mathbf{2}; \varnothing}$ is trivial, so we have nothing more to prove. Let $M$ be a non-empty finite set, which we can take (without loss of generality) to be $\{1,\dotsc, n\}$ for some $n\geq 1$. Take $p\in \mathbf{PaTO}(\{2,\dotsc, n\})$. By Theorem 7 in \cite{bg}, the group $\mathrm{PB}^f_{g,\mathbf{2}; n}$ is generated by the underlying braids of
\[
	(X^{1, 2} W_a^{1,2(\bar 1\bar 2)} (X^{1, 2})^{-1})\circ_2 \id_p, \quad C\circ_2 \id_p
\]
for $1\leq a\leq g$, $W = A, B$ and the conjugation of these by products of the image of half-twists $R^{i,j}$ by \eqref{eq:pabtop}. These elements are contained in $\mathcal{P}$ since they are obtained, via operadic compositions, from $S$, trivial braids, and the action of $R^{i,j} \in \mathbf{PaB}^f$. This shows $\mathcal{P}(M)(p,p) = \mathbf{PaB}^f_g(\mathbf{2}; M)(p,p)$ and therefore $\mathcal{P}(M) = \mathbf{PaB}^f_g(\mathbf{2};M)$.

Now that we have a set of generators $S$, we check the commutativity for elements in $S$. We have
\begin{align}\label{eq:mgvalues}
	m_{g;2}(X^{1, 2} W_a^{1,2(\bar 1\bar 2)} (X^{1, 2})^{-1}) = W^{1,2}_a \quad \mbox{and} \quad m_{g;2}(C) = A^{1,2}_{g+1}(F^{1,2})^{-1},
\end{align}
both in $\mathbf{PaB}^f_{g+1}(12,12)$, by consulting Figure \ref{fig:generators}. It should be remarked that our convention of braid diagrams (see Section \ref{sec:gda}) is that the tangent vectors are pointing rightwards, while the generator $W_a^{1,2}$ is equipped with the velocity vectors; this is why we need the factor $(F^{1,2})^{-1}$ in the above. Then, \eqref{eq:mgvalues} implies that the definition of $I_g(Z_g)$ is exactly the commutativity of the above diagram for these generators. This completes the proof.
\end{proof}

\subsection{Equivariance of $I_g$}
Lastly, we discuss the bi-torsor aspect of the map $I_g\colon \mathbf{Ass}_g \to \mathbf{Ass}_{g+1}$.

\begin{lemma}\label{lem:torsor}
Let $G$, $G'$ be groups and $Y$ (resp.\ $Y'$) be a $G$- (resp.\ a $G'$-) torsor. If a map $f\colon Y \to Y'$ of sets satisfies the condition
\begin{align}\label{eq:torsorcond}
	\forall g\in G, \exists g'\in G', \forall y\in Y, f(gy) = g' f(y),
\end{align}
then there is a unique group morphism $\varphi\colon G \to G'$ such that $f$ is $\varphi$-equivariant.
\end{lemma}
\begin{proof}
Since $Y'$ is a $G'$-torsor, for each $g\in G$, an element $g' \in G'$ such as in \eqref{eq:torsorcond} is unique. Define $\varphi\colon G\to G'$ by $\varphi(g) = g'$. Then, for $g_1, g_2\in G$ and any $y\in Y$, we have
\[
	\varphi(g_1g_2)f(y) = f(g_1g_2y) = \varphi(g_1) f(g_2y) = \varphi(g_1) \varphi(g_2)f(y),
\]
which shows $\varphi(g_1g_2) = \varphi(g_1) \varphi(g_2)$.
\end{proof}

\begin{lemma}\label{lem:bitorsor}
Let $G$, $G'$, $Y$, and $Y'$ as above with the condition \eqref{eq:torsorcond}. Furthermore, let $H$ and $H'$ be groups, and suppose that the $G$-torsor structure on $Y$ (resp.\ the $G'$-torsor structure on $Y'$) extends to a $(G,H)$-bi-torsor structure (resp.\ a $(G',H')$-bi-torsor structure). Then, there is a unique group morphism $\psi\colon H \to H'$ such that $f$ is $\psi$-equivariant.
\end{lemma}
\begin{proof}
For $y\in Y$, we define $\psi_y \colon H \to H'$ by $f(y)\psi_y(h) = f(y h)$ for each $h\in H$. We show that $\psi_y$ does not depend on the choice of $y$. For any $g\in G$ and $h\in H$, we have
\[
	f(gy) \psi_{gy}(h) = f(g y h) = \varphi(g) f(y h) = \varphi(g) f(y)\psi_y(h) = f(g y) \psi_y(h).
\]
Since $Y'$ is a $H'$-torsor, we have $\psi_{gy}(h) = \psi_y(h)$. This shows the identity $\psi_y(h) = \psi_{y'}(h)$ for any $h \in H$ and $y,y' \in Y$. For $h\in H$, we define $\psi(h)$ as the common value of all $\psi_y(h)$ for $y\in Y$. Then, we have
\[
	f(yh) = f(y)\psi(h)
\]
for any $h\in H$ and $y\in Y$ by its definition. We can apply Lemma \ref{lem:torsor} for the pairs $(Y, H)$ and $(Y', H')$ to conclude that $\psi$ is a group morphism, and that $f$ is $\psi$-equivariant.
\end{proof}

We proceed to construct a morphism $\mathbf{GT}_g(-) \to \mathbf{GT}_{g+1}(-)$. Let $(\mathsf{F}, \mathsf{F}_g) \in \mathbf{GT}_g(\mathbb{K})$. Since $\mathsf{F}_g$ is a morphism of operad modules, it restricts to an automorphism denoted again by
\[
	\mathsf{F}_g\colon \widehat{\mathbb{K}\mathbf{PaB}}{}^f_g(\mathbf{2}; -) \to  \widehat{\mathbb{K}\mathbf{PaB}}{}^f_g(\mathbf{2}; -).
\]
Similarly to the definition of $Z'_g$ in \eqref{def:zgg}, we put 
\begin{align}\label{def:fgg}
	\mathsf{F}'_g &\colon \widehat{\mathbb{K}\mathbf{PaB}}{}^f_g(\mathbf{2}; -) \xrightarrow{\mathsf{F}_g} \widehat{\mathbb{K}\mathbf{PaB}}{}^f_g(\mathbf{2}; -) \xrightarrow{m_{g;-}} \widehat{\mathbb{K}\mathbf{PaB}}{}^f_{g+1}.
\end{align}

\begin{lemma}\label{lem:torsor_inductive}
There exists a unique isomorphism
\[
	J_g(\mathsf{F}_g)\colon \widehat{\mathbb{K}\mathbf{PaB}}{}^f_{g+1} \to \widehat{\mathbb{K}\mathbf{PaB}}{}^f_{g+1}
\]
of modules over $\mathsf{F}$ satisfying
\begin{align*}
	J_g(\mathsf{F}_g)(W_a^{1,2}) &= \mathsf{F}'_g(X^{1, 2} W_a^{1,2(\bar 1\bar 2)} (X^{1, 2})^{-1}),\\
	J_g(\mathsf{F}_g)(A_{g+1}^{1,2}) &= \mathsf{F}'_g\bigg( \braid[0.6]{
		\pp{[\bar 1, \bar 2], [1, 2]}
		\br{1/1, 2/3, 3/2, 4/4}
		\br{1/1, 2/3, 3/2, 4/4}
		\pp{[\bar 1, \bar 2], [1, 2]}
	} \bigg) F^{1,2},\mbox{ and}\\
	J_g(\mathsf{F}_g)(B_{g+1}^{1,2}) &= m_{g;2}\Bigg( \mathsf{F}_g\bigg( \braid{
		\pp{[\bar 1, \bar 2], [1, 2]}
		\br{1/2, 2/3, 3/1, 4/4}
		\pp{[[1, \bar 1], \bar 2], 2}
	} \bigg) \braid{
		\pp{[[1, \bar 1], \bar 2], 2}
		\br{2/1, 3/2, 1/3, 4/4}
		\pp{[\bar 1, \bar 2], [1, 2]}
	} \Bigg)B_{g+1}^{1,2} m_{g;2}\Bigg( \braid[1]{
		\pp{[\bar 1, \bar 2], [1, 2]}
		\br{1/1, 2/2, 3/3, 4/4}
		\pp{[\bar 1, [\bar 2, 1]], 2}
	} \mathsf{F}'_g\bigg( \braid[1]{
		\pp{[\bar 1, [\bar 2, 1]], 2}
		\br{1/1, 2/2, 3/3, 4/4}
		\pp{[\bar 1, \bar 2], [1, 2]}
	}\bigg) \Bigg)
\end{align*}
in $\widehat{\mathbb{K}\mathbf{PaB}}{}^f_{g+1}(12,12)$.
\end{lemma}
\begin{proof}
(Uniqueness) Since the above specifies the values on generators as a module over $\mathsf{F}$, it is necessarily unique.

\noindent (Existence) Take $(Z, Z_g) \in \mathbf{Ass}_g(\mathbb{K})$. This is possible since $\mathbf{Ass}_g(\mathbb{K})$ is non-empty as we have seen. Then, we have equalities
\begin{align}\label{eq:muzf}
	 \mu_{g;-}\circ Z_{g}\circ \mathsf{F}_g = I_g(Z_g)\circ m_{g;-}\circ \mathsf{F}_g =  I_g(Z_g)\circ \mathsf{F}'_g 
\end{align}
as module morphisms $\widehat{\mathbb{K}\mathbf{PaB}}{}^f_g(\mathbf{2}; -) \to \mathbf{PaCD}^f_{g+1}$, where the first equality is the statement of Theorem \ref{thm:mg}, and the second equality comes from \eqref{def:fgg}. We define $J_g(\mathsf{F}_g; Z_g)$ as the composition
\begin{align}\label{eq:JgFg}
	J_g(\mathsf{F}_g; Z_g) \colon \widehat{\mathbb{K}\mathbf{PaB}}{}^f_{g+1} \xrightarrow{I_g(Z_g\circ\mathsf{F}_g)} \mathbf{PaCD}^f_{g+1} \xrightarrow{I_g(Z_g)^{-1}} \widehat{\mathbb{K}\mathbf{PaB}}{}^f_{g+1}.
\end{align}
This is an isomorphism of operad modules over $\mathsf{F}$ since both $I_g(Z_g)$ and $I_g(Z_g\circ\mathsf{F}_g)$ are isomorphisms over $Z$ and $Z \circ \mathsf{F}$, respectively. We show that $J_g(\mathsf{F}_g; Z_g)$ satisfies the equalities in the statement where $J_g(\mathsf{F}_g)$ is replaced by $J_g(\mathsf{F}_g; Z_g)$; then, $J_g(\mathsf{F}_g; Z_g)$ does not depend on $Z_g$ by the uniqueness above, and it is justified to be called $J_g(\mathsf{F}_g)$. We have
\begin{align*}
	I_g(Z_g)\circ J_g(\mathsf{F}_g; Z_g)(W_a^{1,2}) &= I_g(Z_g\circ\mathsf{F}_g)(W_a^{1,2}) \\
	&= \mu_{g;2}\circ Z_{g}\circ \mathsf{F}_g(X^{1, 2} W_a^{1,2(\bar 1\bar 2)} (X^{1, 2})^{-1}),\\
	&= I_g(Z_g)\circ \mathsf{F}'_g(X^{1, 2} W_a^{1,2(\bar 1\bar 2)} (X^{1, 2})^{-1}).
\end{align*}
Here, the first equality is the definition of $J_g(\mathsf{F}_g; Z_g)$, the second comes from the definition of $I_g$, and the third is \eqref{eq:muzf}.  Applying $I_g(Z_g)^{-1}$ yields the equality between $J_g(\mathsf{F}_g; Z_g)(W_a^{1,2})$ and the right-hand side of the formula for $J_g(\mathsf{F}_g)(W_a^{1,2})$ as claimed. For the remaining two, we proceed likewise:
\begin{align*}
	I_g(Z_g)\circ J_g(\mathsf{F}_g; Z_g)(A_{g+1}^{1,2}) &= I_g(Z_g\circ\mathsf{F}_g)(A_{g+1}^{1,2})\\
	&= \mu_{g;2}\circ Z_{g}\circ \mathsf{F}_g\bigg( \braid[0.6]{
		\pp{[\bar 1, \bar 2], [1, 2]}
		\br{1/1, 2/3, 3/2, 4/4}
		\br{1/1, 2/3, 3/2, 4/4}
		\pp{[\bar 1, \bar 2], [1, 2]}
	} \bigg) \cdot e^{t_{11}/2}\\
	&= I_g(Z_g)\circ \mathsf{F}'_g\bigg( \braid[0.6]{
		\pp{[\bar 1, \bar 2], [1, 2]}
		\br{1/1, 2/3, 3/2, 4/4}
		\br{1/1, 2/3, 3/2, 4/4}
		\pp{[\bar 1, \bar 2], [1, 2]}
	} \bigg) \cdot I_g(Z_g)(F^{1,2})\\
	&= I_g(Z_g)\Bigg(\mathsf{F}'_g\bigg( \braid[0.6]{
		\pp{[\bar 1, \bar 2], [1, 2]}
		\br{1/1, 2/3, 3/2, 4/4}
		\br{1/1, 2/3, 3/2, 4/4}
		\pp{[\bar 1, \bar 2], [1, 2]}
	} \bigg) F^{1,2}\Bigg),
\end{align*}
where we used \eqref{eq:muzf} in the third equality, and
\begin{align*}
	I_g(Z_g)\circ J_g(\mathsf{F}_g; Z_g)(B_{g+1}^{1,2}) &= I_g(Z_g\circ\mathsf{F}_g)(B_{g+1}^{1,2})\\
	&= \mu_{g;2}\circ Z_{g}\circ \mathsf{F}_g\bigg( \braid{
		\pp{[\bar 1, \bar 2], [1, 2]}
		\br{1/2, 2/3, 3/1, 4/4}
		\pp{[[1, \bar 1], \bar 2], 2}
	} \bigg) \cdot e^{-x^{g+1}_1}\cdot  \mu_{g;2}\circ Z_{g}\circ \mathsf{F}_g\bigg( \braid{
		\pp{[\bar 1, [\bar 2, 1]], 2}
		\br{1/1, 2/2, 3/3, 4/4}
		\pp{[\bar 1, \bar 2], [1, 2]}
	}\bigg)\cdot e^{t_{11}/2}\\
	&= Z'_g\circ \mathsf{F}_g \bigg( \braid{
		\pp{[\bar 1, \bar 2], [1, 2]}
		\br{1/2, 2/3, 3/1, 4/4}
		\pp{[[1, \bar 1], \bar 2], 2}
	} \bigg) \cdot Z'_g\bigg( \braid{
		\pp{[[1, \bar 1], \bar 2], 2}
		\br{2/1, 3/2, 1/3, 4/4}
		\pp{[\bar 1, \bar 2], [1, 2]}
	} \bigg) \cdot Z'_g\bigg( \braid{
		\pp{[\bar 1, \bar 2], [1, 2]}
		\br{1/2, 2/3, 3/1, 4/4}
		\pp{[[1, \bar 1], \bar 2], 2}
	} \bigg) \cdot e^{-x^{g+1}_1}\\
	&\qquad Z'_g\bigg( \braid{
		\pp{[\bar 1, [\bar 2, 1]], 2}
		\br{1/1, 2/2, 3/3, 4/4}
		\pp{[\bar 1, \bar 2], [1, 2]}
	}\bigg) \cdot e^{t_{11}/2} \cdot Z'_g \bigg( \braid{
		\pp{[\bar 1, \bar 2], [1, 2]}
		\br{1/1, 2/2, 3/3, 4/4}
		\pp{[\bar 1, [\bar 2, 1]], 2}
	}\bigg) \cdot Z'_g\circ \mathsf{F}_g \bigg( \braid{
		\pp{[\bar 1, [\bar 2, 1]], 2}
		\br{1/1, 2/2, 3/3, 4/4}
		\pp{[\bar 1, \bar 2], [1, 2]}
	}\bigg)\\
	&= Z'_g\circ \mathsf{F}_g \bigg( \braid{
		\pp{[\bar 1, \bar 2], [1, 2]}
		\br{1/2, 2/3, 3/1, 4/4}
		\pp{[[1, \bar 1], \bar 2], 2}
	} \bigg)\cdot Z'_g \bigg( \braid{
		\pp{[[1, \bar 1], \bar 2], 2}
		\br{2/1, 3/2, 1/3, 4/4}
		\pp{[\bar 1, \bar 2], [1, 2]}
	} \bigg) \cdot I_g(Z_g)(B_{g+1}^{1,2})\\
	&\qquad  Z'_g \bigg( \braid[1]{
		\pp{[\bar 1, \bar 2], [1, 2]}
		\br{1/1, 2/2, 3/3, 4/4}
		\pp{[\bar 1, [\bar 2, 1]], 2}
	}\bigg) \cdot Z'_g\circ \mathsf{F}_g \bigg( \braid[1]{
		\pp{[\bar 1, [\bar 2, 1]], 2}
		\br{1/1, 2/2, 3/3, 4/4}
		\pp{[\bar 1, \bar 2], [1, 2]}
	}\bigg).
\end{align*}
Again, applying $I_g(Z_g)^{-1}$ yields the claimed formulae using $Z'_g = \mu_{g;-}\circ Z_g = I_g(Z_g) \circ m_{g;-}$.
\end{proof}

\begin{theorem}\label{thm:torsorind}
There is a unique pair of morphisms
\[
	\mathbf{GT}_g(-) \to \mathbf{GT}_{g+1}(-) \quad\mbox{and}\quad \mathbf{GRT}_g \to \mathbf{GRT}_{g+1},
\]
of group schemes, over which $I_g$ is equivariant. The first map is given in $(\mathsf{F}, \mathsf{F}_g) \mapsto (\mathsf{F}, J_g(\mathsf{F}_g))$ given by Lemma \ref{lem:torsor_inductive}.
\end{theorem}
\begin{proof}
We want to apply Lemma \ref{lem:bitorsor} to the map $I_g$, so we check the condition \eqref{eq:torsorcond}. For any $(\mathsf{F}, \mathsf{F}_g) \in \mathbf{GT}_g(\mathbb{K})$, the pair $(\mathsf{F}, J_g(\mathsf{F}_g)) \in \mathbf{GT}_{g+1}(\mathbb{K})$ constructed in the previous lemma satisfies
\[
	I_g(Z_g)\circ J_g(\mathsf{F}_g) = I_g(Z_g\circ\mathsf{F}_g)
\]
for any $(Z, Z_g) \in \mathbf{Ass}_g(\mathbb{K})$ by \eqref{eq:JgFg}. Therefore, the necessary condition is fulfilled, and we obtain the group morphisms
\[
	\mathbf{GT}_g(\mathbb{K}) \to \mathbf{GT}_{g+1}(\mathbb{K}) \quad\mbox{and}\quad \mathbf{GRT}_g(\mathbb{K}) \to \mathbf{GRT}_{g+1}(\mathbb{K}).
\]
The first map is given by $(\mathsf{F}, \mathsf{F}_g) \mapsto (\mathsf{F}, J_g(\mathsf{F}_g))$ as claimed. Finally, these morphisms are functorial in $\mathbb{K}$, so they give morphisms of group schemes as claimed. 
\end{proof}

\begin{remark}\label{rem:inductive}
The formula in Theorem \ref{thm:inductive} and hence for Theorem \ref{thm:torsorind} is associated with a particular choice of parenthesisation over $\{\bar 1, \bar 2, 1\}$. We have used $(\bar 1\bar 2)1$: this is reflected to the braids on the right-hand side of formulae in Theorem \ref{thm:inductive} starting and ending at $(\bar 1\bar 2) (12)$, and also the objects of $\mathbf{PaB}^f_g(\mathbf{2};-)$ being $(\bar1 \bar2)p$ with $p \in \mathbf{PaTO}(M)$. We will discuss other choices in Section \ref{sec:iii}.\\
\end{remark}

\noindent\textbf{Part II: The Fusion Construction.}

We present our second construction of genus $g$ GD associators. This corresponds to a gluing of two surfaces (say of genus $g$ and $h$) with one boundary component along their boundary to obtain a genus $g+h$ surface, giving a map
\[
	I_{g,h}\colon \mathbf{Ass}_g \times_\mathbf{Ass} \mathbf{Ass}_h \to \mathbf{Ass}_{g+h}
\]
of schemes over $\mathbf{Ass}$.

Let us briefly discuss a relation to the \emph{Kashiwara--Vergne (KV) equations} in higher genera formulated in \cite{akkn}. In \cite{toyo}, it was shown that a genus $g$ GD associator gives rise to a solution to the KV equations for genus $g$. On the other hand, Section 7 of \cite{akkn} explains how we can combine two KV solutions (one for genus $g$ and the other for genus $h$) to obtain a new solution, provided their \emph{Duflo functions} coincide. In view of the correspondence given in \cite{toyo}, the Duflo function is provided by the underlying Drinfeld associator $Z$ of a pair $(Z, Z_g)$, and there should be an analogous construction to merge two GD associators to get a higher-genus one if their underlying Drinfeld associators are the same. This section exactly explains that; in this sense, this construction is parallel to \cite{akkn}.

\section{The Fusion Construction}

\begin{figure}[t]
\centerline{\includegraphics[scale=0.8]{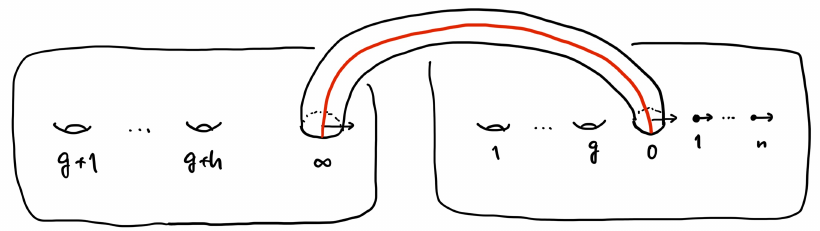}}
\caption{A picture of gluing $\Sigma_{g,1}$ and  $\Sigma_{h,1}$ by a cylinder with a seam (red).}
\label{fig:fusion}
\end{figure}

Consider the gluing of two surfaces $\Sigma_{g,1}$ and $\Sigma_{h,1}$ as in Figure \ref{fig:fusion}. We translate this picture into the defining formula of a genus $(g+h)$ GD associator. First of all, we define Lie algebra morphisms $\mathbf{i}_g, \mathbf{i}_h$ corresponding to the above picture as follows. Let $M$ be a finite set where letters $0$ and $\infty$ are disjoint from $M$.

\begin{lemdef}\label{lemdef:igih}
There are unique Lie algebra morphisms $\mathbf{i}_g$ and $\mathbf{i}_h$ satisfying
\begin{align*}
	\begin{aligned}
	\mathbf{i}_g\colon \mathfrak{t}_{g,\{0\};M}^f& \to \mathfrak{t}_{g+h;M}^f\\
	t_{mn} &\mapsto t_{mn}\\
	x_m^a &\mapsto x_m^a\\
	y_m^a &\mapsto y_m^a
	\end{aligned}\qquad
	\begin{aligned}
	\mathbf{i}_h\colon \mathfrak{t}_{h,\{\infty\};M}^f& \to \mathfrak{t}_{g+h;M}^f\\
	t_{mn} &\mapsto t_{mn}\\
	x_m^b &\mapsto x_m^{g + b}\\
	y_m^b &\mapsto y_m^{g + b}
	\end{aligned}
\end{align*}
for $m,n\in M$, $1\leq a\leq g$ and $1\leq b\leq h$. In addition, for any map $\phi\colon M \to M'$ between finite sets, we have
\begin{align}
	\begin{aligned}\label{eq:igih_operadic}
		\phi^*\circ\mathbf{i}_g &= \mathbf{i}_g \circ (\phi\sqcup \id_{\{0\}})^*\colon \mathfrak{t}_{g,\{0\};M'}^f \to \mathfrak{t}_{g+h;M}^f \mbox{ and}\\
		\phi^*\circ\mathbf{i}_h &= \mathbf{i}_h \circ (\phi\sqcup \id_{\{\infty\}})^*\colon \mathfrak{t}_{h,\{\infty\};M'}^f \to \mathfrak{t}_{g+h;M}^f.
	\end{aligned}
\end{align}
\end{lemdef}
\begin{proof}
We only deal with $\mathbf{i}_g$. The proof for $\mathbf{i}_h$ is similar.

\noindent (Well-definedness) By the presentation of $\mathfrak{t}_{g,\{0\};M}^f$ given in Lemma \ref{lem:oncepunctured}, it is immediate that $\mathbf{i}_g$ preserves all required relations.

\noindent (Compatibility) Since $\mathfrak{t}_{g,\{0\};M}^f$ is generated by $t_{mn}$ and $v_m$, it is enough to check the compatibility with $\phi^*$ on these generators, which is clear from the definition.
\end{proof}

\begin{remark}
We have a group morphism $\mathrm{PB}^f_{g,\{0\}; M} \to \mathrm{PB}^f_{g+h; M}$ corresponding to Figure \ref{fig:fusion}. We endow $\mathrm{PB}^f_{g+h; M}$ with the filtration by the lower central series (LCS), and $\mathrm{PB}^f_{g,\{0\}; M}$ with the induced filtration from the LCS on $\mathrm{PB}^f_{g;\{0\}\sqcup M}$. Then, we expect that this morphism preserves the filtration, and that the associated graded Lie algebra morphism $\mathfrak{t}_{g,\{0\};M}^f \to \mathfrak{t}_{g+h;M}^f$ coincides with $\mathbf{i}_g$. The same applies to $\mathbf{i}_h$.
\end{remark}

\begin{theorem}\label{thm:fusion}
Let $(Z, Z_g)\in \mathbf{Ass}_g(\mathbb{K})$ and $(Z, Z_h)\in \mathbf{Ass}_h(\mathbb{K})$. (Note that they have the same Drinfeld associator.) Then, we have
\begin{align}\label{eq:fusionformula}
	\begin{aligned}
	Z_g\Bigg(\braid{
		\pp{0, [1, 2]}
		\br{1/2, 2/1, 3/3}
		\pp{1, [0, 2]}
	} W^{1, 02}_a \braid{
		\pp{1, [0, 2]}
		\br{2/1, 1/2, 3/3}
		\pp{0, [1, 2]}
	}\Bigg) &\in \exp(\mathfrak{t}_{g,\{0\};2}^f), \mbox{and}\\
	Z_h\Bigg(\braid{
		\pp{[1, 2], \infty}
		\br{1/1, 2/2, 3/3}
		\pp{1, [2, \infty]}
	} W^{1, 2\infty}_b \braid{
		\pp{1, [2, \infty]}
		\br{1/1, 2/2, 3/3}
		\pp{[1, 2], \infty}
	}\Bigg) &\in \exp(\mathfrak{t}_{h,\{\infty\};2}^f),
	\end{aligned}
\end{align}
and there exists a unique morphism $I_{g,h}(Z_g, Z_h)\colon \widehat{\mathbb{K}\mathbf{PaB}}{}^f_{g+h} \to \mathbf{PaCD}^f_{g+h}$ of operad modules over $Z$ satisfying
\begin{align*}
	I_{g,h}(Z_g, Z_h)(W_a^{1,2}) &= \mathbf{i}_gZ_g\Bigg(\braid{
		\pp{0, [1, 2]}
		\br{1/2, 2/1, 3/3}
		\pp{1, [0, 2]}
	} W^{1, 02}_a \braid{
		\pp{1, [0, 2]}
		\br{2/1, 1/2, 3/3}
		\pp{0, [1, 2]}
	}\Bigg),\mbox{ and}\\
	I_{g,h}(Z_g, Z_h)(W_{g+b}^{1,2}) &= \mathbf{i}_hZ_h\Bigg(\braid{
		\pp{[1, 2], \infty}
		\br{1/1, 2/2, 3/3}
		\pp{1, [2, \infty]}
	} W^{1, 2\infty}_b \braid{
		\pp{1, [2, \infty]}
		\br{1/1, 2/2, 3/3}
		\pp{[1, 2], \infty}
	}\Bigg),
\end{align*}
in $\exp(\mathfrak{t}^f_{g+h;2})$ for $1\leq a\leq g$, $1\leq b\leq h$ and $W\in\{A,B\}$. Here, the right-hand sides of the both expressions are well-defined by \eqref{eq:fusionformula}. This gives a map
\[	
	I_{g,h}\colon \mathbf{Ass}_g \times_\mathbf{Ass} \mathbf{Ass}_h \to \mathbf{Ass}_{g+h}: (Z; Z_g, Z_h) \mapsto (Z, I_{g,h}(Z_g, Z_h))
\]
of $\mathbb{Q}$-schemes over $\mathbf{Ass}$.
\end{theorem}

\begin{remark}
Analogous to Remark \ref{rem:dehn}, the Dehn twist applied to the cylinder in Figure \ref{fig:fusion} defines an element of the mapping class group $\Gamma_{g+h,1}$. This makes $I_{g,h}$ on $\mathbb{K}$-points into a one-parameter family $I^\nu_{g,h}$ depending on $\nu\in\mathbb{K}$, and we obtain the following formula:
\begin{align*}
	I^\nu_{g,h}(Z_g, Z_h)(W_a^{1,2}) &= \mathbf{i}_gZ_g\Bigg(\braid{
		\pp{0, [1, 2]}
		\br{1/2, 2/1, 3/3}
		\pp{1, [0, 2]}
	} W^{1, 02}_a \braid{
		\pp{1, [0, 2]}
		\br{2/1, 1/2, 3/3}
		\pp{0, [1, 2]}
	}\Bigg),\\
	I^\nu_{g,h}(Z_g, Z_h)(W_{g+b}^{1,2}) &= \mathbf{i}_hZ_h\Bigg(\braid{
		\pp{[1, 2], \infty}
		\br{1/1, 2/2, 3/3}
		\pp{1, [2, \infty]}
	} (R^{1, 2\infty}R^{2\infty, 1})^\nu \,W^{1, 2\infty}_b (R^{1, 2\infty}R^{2\infty, 1})^{-\nu} \braid{
		\pp{1, [2, \infty]}
		\br{1/1, 2/2, 3/3}
		\pp{[1, 2], \infty}
	}\Bigg).
\end{align*}
\end{remark}

Recall the shorthand $t_{Mm} = \sum_{r\in M} t_{rm}$.
\begin{lemma}\label{lem:igihtransport}
For any $m\in M$, we have $\mathbf{i}_h(z^\infty_m) = \mathbf{i}_g(-z^0_m - t_{Mm})$ in $\mathfrak{t}^f_{g+h; M}$.
\end{lemma}
\begin{proof}
We compute
\begin{align*}
	\mathbf{i}_h(z^\infty_m) &= -\sum_{1\leq b\leq h} [x_m^{g+b}, y_m^{g+b}] - \sum_{r\in M \setminus\{m\}} t_{rm} + (h-1)t_{mm}\\
	&= \sum_{1\leq a\leq g} [x_m^a, y_m^a] - gt_{mm}\\
	&= \Big( \sum_{1\leq a\leq g} [x_m^a, y_m^a] + \sum_{r\in M\setminus \{m\}} t_{rm} - (g-1)t_{mm} \Big) - t_{Mm}\\
	&= \mathbf{i}_g(-z^0_m - t_{Mm}).
\end{align*}
This completes the proof.
\end{proof}

\noindent\textbf{Proof of Theorem \ref{thm:fusion}.} First of all, we check the claim \eqref{eq:fusionformula}. We have
\[
	\varepsilon^{\mathbf{PaB}^f_g}_{\{0\}, \{1,2\}} \bigg( \braid{
		\pp{0, [1, 2]}
		\br{1/2, 2/1, 3/3}
		\pp{1, [0, 2]}
	} W^{1, 02}_a \braid{
		\pp{1, [0, 2]}
		\br{2/1, 1/2, 3/3}
		\pp{0, [1, 2]}
	} \bigg) = \id_0
\]
by $(\mathrm{R}_g)$. Since $Z_g$ is a morphism of operad modules, this implies
\[
	Z_g\bigg(\braid{
		\pp{0, [1, 2]}
		\br{1/2, 2/1, 3/3}
		\pp{1, [0, 2]}
	} W^{1, 02}_a \braid{
		\pp{1, [0, 2]}
		\br{2/1, 1/2, 3/3}
		\pp{0, [1, 2]}
	}\bigg) \in \exp\big(\Ker (\mathfrak{t}^f_{g;\{0,1,2\}} \xrightarrow{\varepsilon_{\{0\}, \{1,2\}}} \mathfrak{t}^f_{g;\{0\}} )\big) = \exp(\mathfrak{t}^f_{g,\{0\}; 2}),
\]
which shows the first of \eqref{eq:fusionformula}. The second is similarly done.

Next, we show that the $2(g+h)$-tuple
\[
	\big(I_{g,h}(Z_g, Z_h)(A_a^{1,2}), I_{g,h}(Z_g, Z_h)(B_a^{1,2})\big)_{1\leq a\leq g+h}
\]
satisfies the condition in Lemma \ref{lem:finpres}. We proceed similarly to the proof of Theorem \ref{thm:inductive}. We note that the compositions $\mathbf{i}_gZ_g$ and $\mathbf{i}_hZ_h$ are compatible with any operadic maps $\phi^*$ by Lemma-Definition \ref{lemdef:igih}; for example, we have $\mathbf{i}_gZ_g(W_a^{1,0(23)}) = \mathbf{i}_gZ_g(W_a^{1,02})^{1,23}$.\\

\noindent $(\mathrm{R}_{g+h})$ $W^{\varnothing, 1}_a = \id_1$ for $1\leq a\leq g+h$.

For $1\leq a\leq g$, we have
\begin{align*}
I_{g,h}(Z_g, Z_h)(W_a^{1,2})^{\varnothing,1} 
	&= \mathbf{i}_gZ_g\Bigg(\braid{
		\pp{0, [1, 2]}
		\br{1/2, 2/1, 3/3}
		\pp{1, [0, 2]}
	} W^{1, 02}_a \braid{
		\pp{1, [0, 2]}
		\br{2/1, 1/2, 3/3}
		\pp{0, [1, 2]}
	} \Bigg)^{\varnothing, 1}\\
	&= \mathbf{i}_g\Bigg( Z_g\bigg(\braid{
		\pp{0, [1, 2]}
		\br{1/2, 2/1, 3/3}
		\pp{1, [0, 2]}
	} W^{1, 02}_a \braid{
		\pp{1, [0, 2]}
		\br{2/1, 1/2, 3/3}
		\pp{0, [1, 2]}
	} \bigg)^{0,\varnothing, 1} \Bigg)\\
	&= \mathbf{i}_gZ_g\Bigg( \bigg(\braid{
		\pp{0, [1, 2]}
		\br{1/2, 2/1, 3/3}
		\pp{1, [0, 2]}
	} W^{1, 02}_a \braid{
		\pp{1, [0, 2]}
		\br{2/1, 1/2, 3/3}
		\pp{0, [1, 2]}
	}\bigg)^{0,\varnothing, 1} \Bigg)\\
	&= \mathbf{i}_gZ_g\Bigg(\braid{
		\pp{0, 1}
		\br{1/1, 2/2}
		\pp{0,1}
	} W^{\varnothing, 01}_a \braid{
		\pp{0, 1}
		\br{1/1, 2/2}
		\pp{0,1}
	}\Bigg) = 1
\end{align*}
using $(\mathrm{R}_{g})$. Similarly, for $1\leq b\leq h$, we have $I_{g,h}(Z_g, Z_h)(W_{g+b}^{1,2})^{\varnothing,1} = 1$ by $(\mathrm{R}_{h})$.\\

\noindent $(\mathrm{D}'_{g+h})$ $W^{12,3}_a = \Phi^{1,2,3}W^{1,23}_a(\Phi^{1,2,3})^{-1}R^{1,2}\Phi^{2,1,3}W^{2,13}_a(\Phi^{2,1,3})^{-1}R^{2,1}$ for $W = A, B$ and $1\leq a \leq g+h$.

Let $1\leq a\leq g$. In this case, we have
\begin{align*}
	&\varphi(t_{12}, t_{23}) I_{g,h}(Z_g, Z_h)(W_a^{1,2})^{1,23} \varphi(t_{12}, t_{23})^{-1} e^{t_{12}/2} \varphi(t_{21}, t_{13}) I_{g,h}(Z_g, Z_h)(W^{1,2}_a)^{2,13} \varphi(t_{21}, t_{13})^{-1} e^{t_{12}/2}\\
	&= \mathbf{i}_gZ_g\Bigg(\braid[0.6]{
		\pp{0, [[1, 2], 3]}
		\br{1/1, 2/2, 3/3, 4/4}
		\pp{0, [1, [2, 3]]}
		\br{1/2, 2/1, 3/3, 4/4}
		\pp{1, [0, [2, 3]]}
	} W^{1, 0(23)}_a \braid[0.6]{
		\pp{1, [0, [2, 3]]}
		\br{2/1, 1/2, 3/3, 4/4}
		\pp{0, [1, [2, 3]]}
		\br{1/1, 2/3, 3/2, 4/4}
		\pp{0, [2, [1, 3]]}
		\br{1/2, 2/1, 3/3, 4/4}
		\pp{2, [0, [1, 3]]}
	} W^{2, 0(13)}_a \braid[0.6]{
		\pp{2, [0, [1, 3]]}
		\br{2/1, 1/2, 3/3, 4/4}
		\pp{0, [2, [1, 3]]}
		\br{1/1, 2/3, 3/2, 4/4}
		\pp{0, [[1, 2], 3]}
	}\Bigg),\\
	&= \mathbf{i}_gZ_g\Bigg(\braid[0.6]{
		\pp{0, [[1, 2], 3]}
		\br{1/2, 2/1, 3/3, 4/4}
		\pp{1, [0, [2, 3]]}
		\br{1/1, 2/3, 3/2, 4/4}
		\pp{1, [2, [0, 3]]}
	} W^{1, 2(03)}_a \braid[0.6]{
		\pp{1, [2, [0, 3]]}
		\br{1/1, 3/2, 2/3, 4/4}
		\pp{1, [0, [2, 3]]}
		\br{2/1, 1/2, 3/3, 4/4}
		\br{1/1, 2/3, 3/2, 4/4}
		\br{1/2, 2/1, 3/3, 4/4}
		\pp{2, [0, [1, 3]]}
		\br{1/1, 2/3, 3/2, 4/4}
		\pp{2, [1, [0, 3]]}
	} W^{2, 1(03)}_a \braid[0.6]{
		\pp{2, [1, [0, 3]]}
		\br{1/1, 3/2, 2/3, 4/4}
		\pp{2, [0, [1, 3]]}
		\br{2/1, 1/2, 3/3, 4/4}
		\br{1/1, 2/3, 3/2, 4/4}
		\pp{0, [[1, 2], 3]}
	}\Bigg)\\
	&= \mathbf{i}_gZ_g\Bigg(\braid{
		\pp{0, [[1, 2], 3]}
		\br{1/3, 2/1, 3/2, 4/4}
		\pp{1, [2, [0, 3]]}
	} W^{1,2(03)}_a \braid{
		\pp{1, [2, [0, 3]]}
		\br{1/2, 2/1, 3/3, 4/4}
		\pp{2, [1, [0, 3]]}
	} W^{2,1(03)}_a \braid[0.6]{
		\pp{2, [1, [0, 3]]}
		\br{1/2, 2/1, 3/3, 4/4}
		\br{3/1, 1/2, 2/3, 4/4}
		\pp{0, [[1, 2], 3]}
	}\Bigg)\\
	&\overset{(\mathrm{D}'_{g})}= \mathbf{i}_gZ_g\Bigg(\braid{
		\pp{0, [[1, 2], 3]}
		\br{1/3, 2/1, 3/2, 4/4}
		\pp{[1, 2], [0, 3]}
	} W^{12, 03}_a \braid{
		\pp{[1, 2], [0, 3]}
		\br{3/1, 1/2, 2/3, 4/4}
		\pp{0, [[1, 2], 3]}
	}\Bigg)\\
	&= I_{g,h}(Z_g, Z_h)(W_a^{1,2})^{12,3}.	
\end{align*}

Let $1\leq b\leq h$. For $a = g + b$, we have
\begin{align*}
	&\varphi(t_{12}, t_{23}) I_{g,h}(Z_g, Z_h)(W_a^{1,2})^{1,23} \varphi(t_{12}, t_{23})^{-1} e^{t_{12}/2} \varphi(t_{21}, t_{13}) I_{g,h}(Z_g, Z_h)(W^{1,2}_a)^{2,13} \varphi(t_{21}, t_{13})^{-1} e^{t_{12}/2}\\
	&= \mathbf{i}_hZ_h\Bigg(\braid[0.6]{
		\pp{[[1, 2], 3], \infty}
		\br{1/1, 2/2, 3/3, 4/4}
		\pp{1, [[2, 3], \infty]}
	} W^{1, (23)\infty}_b \braid{
		\pp{1, [[2, 3], \infty]}
		\br{1/2, 2/1, 3/3, 4/4}
		\pp{2, [[1, 3], \infty]}
	} W^{2, (13)\infty}_b \braid{
		\pp{2, [[1, 3], \infty]}
		\br{1/2, 2/1, 3/3, 4/4}
		\pp{[[1, 2], 3], \infty}
	}\Bigg)\\
	&= \mathbf{i}_hZ_h\Bigg(\braid{
		\pp{[[1, 2], 3], \infty}
		\br{1/1, 2/2, 3/3, 4/4}
		\pp{1, [2, [3, \infty]]}
	} W^{1, 2(3\infty)}_b \braid{
		\pp{1, [2, [3, \infty]]}
		\br{1/2, 2/1, 3/3, 4/4}
		\pp{2, [1, [3, \infty]]}
	} W^{2, 1(3\infty)}_b \braid{
		\pp{2, [1, [3, \infty]]}
		\br{1/2, 2/1, 3/3, 4/4}
		\pp{[[1, 2], 3], \infty}
	}\Bigg)\\
	&\overset{(\mathrm{D}'_{h})} = \mathbf{i}_hZ_h\Bigg(\braid{
		\pp{[[1, 2], 3], \infty}
		\br{1/1, 2/2, 3/3, 4/4}
		\pp{[1, 2], [3, \infty]}
	} W^{12, 3\infty}_b \braid{
		\pp{[1, 2], [3, \infty]}
		\br{1/1, 2/2, 3/3, 4/4}
		\pp{[[1, 2], 3], \infty}
	}\Bigg)\\
	&= I_{g,h}(Z_g, Z_h)(W_a^{1,2})^{12,3}.\\
\end{align*}

\noindent $(\mathrm{N}_{g+h})$ $\left( \Phi^{1,2,3}W_b^{1,23}(\Phi^{1,2,3})^{-1}, R^{1,2}\Phi^{2,1,3}V_a^{2,13}(\Phi^{2,1,3})^{-1} (R^{1,2})^{-1} \right) = \id_{(12)3}$ for $W, V\in \{A,B\}$ and $1\leq a<b\leq g + h$.

For $1\leq a<b\leq g$, we have
\begin{align*}
	&\left( \varphi(t_{12}, t_{23}) I_{g,h}(Z_g, Z_h)(W_b^{1,2})^{1,23} \varphi(t_{12}, t_{23})^{-1}, e^{t_{12}/2} \varphi(t_{21}, t_{13}) I_{g,h}(Z_g, Z_h)(V_a^{1,2})^{2,13} \varphi(t_{21}, t_{13})^{-1} e^{-t_{12}/2} \right)\\
	&= \mathbf{i}_gZ_g\left(\braid{
		\pp{0, [[1, 2], 3]}
		\br{1/2, 2/1, 3/3, 4/4}
		\pp{1, [0, [2, 3]]}
	} W^{1, 0(23)}_b \braid{
		\pp{1, [0, [2, 3]]}
		\br{2/1, 1/2, 3/3, 4/4}
		\pp{0, [[1, 2], 3]}
	}, \braid[0.6]{
		\pp{0, [[1, 2], 3]}
		\br{1/1, 2/3, 3/2, 4/4}
		\pp{0, [[2, 1], 3]}
		\br{1/2, 2/1, 3/3, 4/4}
		\pp{2, [0, [1, 3]]}
	} V^{2, 0(13)}_a \braid[0.6]{
		\pp{2, [0, [1, 3]]}
		\br{2/1, 1/2, 3/3, 4/4}
		\pp{0, [[2, 1], 3]}
		\br{1/1, 3/2, 2/3, 4/4}
		\pp{0, [[1, 2], 3]}
	} \right)\\
	&= \mathbf{i}_gZ_g\left(\braid[0.6]{
		\pp{0, [[1, 2], 3]}
		\br{1/2, 2/1, 3/3, 4/4}
		\pp{1, [0, [2, 3]]}
		\br{1/1, 2/3, 3/2, 4/4}
		\pp{1, [2, [0, 3]]}
	} W^{1, 2(03)}_b \braid[0.6]{
		\pp{1, [2, [0, 3]]}
		\br{1/1, 3/2, 2/3, 4/4}
		\pp{1, [0, [2, 3]]}
		\br{2/1, 1/2, 3/3, 4/4}
		\pp{0, [[1, 2], 3]}
	}, \braid[0.6]{
		\pp{0, [[1, 2], 3]}
		\br{1/1, 2/3, 3/2, 4/4}
		\br{1/2, 2/1, 3/3, 4/4}
		\pp{2, [0, [1, 3]]}
		\br{1/1, 2/3, 3/2, 4/4}
		\pp{2, [1, [0, 3]]}
	} V^{2, 1(03)}_a \braid[0.6]{
		\pp{2, [1, [0, 3]]}
		\br{1/1, 3/2, 2/3, 4/4}
		\pp{2, [0, [1, 3]]}
		\br{2/1, 1/2, 3/3, 4/4}
		\br{1/1, 3/2, 2/3, 4/4}
		\pp{0, [[1, 2], 3]}
	} \right)\\
	&= \mathbf{i}_gZ_g\left(\braid{
		\pp{0, [[1, 2], 3]}
		\br{1/3, 2/1, 3/2, 4/4}
		\pp{[1, 2], [0, 3]}
	} \Bigg( \braid{
		\pp{[1, 2], [0, 3]}
		\br{1/1, 2/2, 3/3, 4/4}
		\pp{1, [2, [0, 3]]}
	} W^{1, 2(03)}_b \braid{
		\pp{1, [2, [0, 3]]}
		\br{1/1, 2/2, 3/3, 4/4}
		\pp{[1, 2], [0, 3]}
	}, \braid{
		\pp{[1, 2], [0, 3]}
		\br{1/2, 2/1, 3/3, 4/4}
		\pp{2, [1, [0, 3]]}
	} V^{2, 1(03)}_a \braid{
		\pp{2, [1, [0, 3]]}
		\br{2/1, 1/2, 3/3, 4/4}
		\pp{[1, 2], [0, 3]}
	}\Bigg) \braid{
		\pp{[1, 2], [0, 3]}
		\br{3/1, 1/2, 2/3, 4/4}
		\pp{0, [[1, 2], 3]}
	} \right)\\
	&\overset{(\mathrm{N}_{g})} = 1.
\end{align*}
Let $1\leq c< d\leq h$. For $a = g + c$ and $b = g + d$, we have
\begin{align*}
	&\left( \varphi(t_{12}, t_{23}) I_{g,h}(Z_g, Z_h)(W_b^{1,2})^{1,23} \varphi(t_{12}, t_{23})^{-1}, e^{t_{12}/2} \varphi(t_{21}, t_{13}) I_{g,h}(Z_g, Z_h)(V_a^{1,2})^{2,13} \varphi(t_{21}, t_{13})^{-1} e^{-t_{12}/2} \right)\\
	&= \mathbf{i}_hZ_h\left( \braid{
		\pp{[[1, 2], 3], \infty}
		\br{1/1, 2/2, 3/3, 4/4}
		\pp{1, [[2, 3], \infty]}
	} W^{1, (23)\infty}_d \braid{
		\pp{1, [[2, 3], \infty]}
		\br{1/1, 2/2, 3/3, 4/4}
		\pp{[[1, 2], 3], \infty}
	}, \braid{
		\pp{[[1, 2], 3], \infty}
		\br{1/2, 2/1, 3/3, 4/4}
		\pp{2, [[1, 3], \infty]}
	} V^{2, (13)\infty}_c \braid{
		\pp{2, [[1, 3], \infty]}
		\br{2/1, 1/2, 3/3, 4/4}
		\pp{[[1, 2], 3], \infty}
	} \right)\\
	&= \mathbf{i}_hZ_h\left( \braid{
		\pp{[[1, 2], 3], \infty}
		\br{1/1, 2/2, 3/3, 4/4}
		\pp{[1, 2], [3, \infty]}
	} \!\left(\braid{
		\pp{[1, 2], [3, \infty]}
		\br{1/1, 2/2, 3/3, 4/4}
		\pp{1, [2, [3, \infty]]}
	} W^{1, 2(3\infty)}_d \braid{
		\pp{1, [2, [3, \infty]]}
		\br{1/1, 2/2, 3/3, 4/4}
		\pp{[1, 2], [3, \infty]}
	}, \braid{
		\pp{[1, 2], [3, \infty]}
		\br{1/2, 2/1, 3/3, 4/4}
		\pp{2, [1, [3, \infty]]}
	} V^{2, 1(3\infty)}_c \braid{
		\pp{2, [1, [3, \infty]]}
		\br{2/1, 1/2, 3/3, 4/4}
		\pp{[1, 2], [3, \infty]}
	} \right) \! \braid{
		\pp{[1, 2], [3, \infty]}
		\br{1/1, 2/2, 3/3, 4/4}
		\pp{[[1, 2], 3], \infty}
	}\right)\\
	&\overset{(\mathrm{N}_{h})} = 1.
\end{align*}
Before we move on to the last case, we compute
\begin{align*}
	\mathbf{i}_hZ_h\Bigg(\braid{
		\pp{[[1, 2], 3], \infty}
		\br{1/1, 2/2, 3/3, 4/4}
		\pp{1, [[2, 3], \infty]}
	} \Bigg) &= \mathbf{i}_h(\varphi(t_{12}, t_{23})\varphi(t_{1,23}, z^\infty_{23}))\\
	&=\mathbf{i}_g(\varphi(t_{12}, t_{23})\varphi(t_{1,23}, - z^0_{23} - t_{1,23}))\\
	&=\mathbf{i}_g(\varphi(t_{12}, t_{23})\varphi(t_{1,23}, z^0_1))\\
	&= \mathbf{i}_gZ_g\Bigg(\braid{
		\pp{0, [[1, 2], 3]}
		\br{1/1, 2/2, 3/3, 4/4}
		\pp{[0, 1], [2, 3]}
	} \Bigg).
\end{align*}
Here, in the second equality, we used $\mathbf{i}_h(z_{23}^\infty) = - \mathbf{i}_g(z_{23}^0 + t_{1,23}) + t_{23,23}$ from Lemma \ref{lem:igihtransport} and the fact that $t_{23,23}$ commutes with both $t_{1,23}$ and $- z^0_{23} - t_{1,23}$. Finally, for $1\leq a\leq g$ and $1\leq h\leq c$ with $b = g + c$, we have
\begin{align*}
	&\left( \varphi(t_{12}, t_{23}) I_{g,h}(Z_g, Z_h)(W_b^{1,2})^{1,23} \varphi(t_{12}, t_{23})^{-1}, e^{t_{12}/2} \varphi(t_{21}, t_{13}) I_{g,h}(Z_g, Z_h)(V_a^{1,2})^{2,13} \varphi(t_{21}, t_{13})^{-1} e^{-t_{12}/2} \right)\\
	&= \left( \mathbf{i}_hZ_h\Bigg(\braid{
		\pp{[[1, 2], 3], \infty}
		\br{1/1, 2/2, 3/3, 4/4}
		\pp{1, [[2, 3], \infty]}
	} W^{1, (23)\infty}_c \braid{
		\pp{1, [[2, 3], \infty]}
		\br{1/1, 2/2, 3/3, 4/4}
		\pp{[[1, 2], 3], \infty}
	}\Bigg), \mathbf{i}_gZ_g\Bigg(\braid[0.6]{
		\pp{0, [[1, 2], 3]}
		\br{1/1, 2/3, 3/2, 4/4}
		\br{1/2, 2/1, 3/3, 4/4}
		\pp{2, [0, [1, 3]]}
	} V^{2, 0(13)}_a \braid[0.6]{
		\pp{2, [0, [1, 3]]}
		\br{2/1, 1/2, 3/3, 4/4}
		\br{1/1, 3/2, 2/3, 4/4}
		\pp{0, [[1, 2], 3]}
	}\Bigg) \right)\\
	&= \mathbf{i}_gZ_g\Bigg(\braid{
		\pp{0, [[1, 2], 3]}
		\br{1/1, 2/2, 3/3, 4/4}
		\pp{[0, 1], [2, 3]}
	} \Bigg) \left( \mathbf{i}_hZ_h(W^{1, (23)\infty}_c), \mathbf{i}_gZ_g\Bigg(\braid[0.6]{
		\pp{[0, 1], [2, 3]}
		\br{1/1, 2/3, 3/2, 4/4}
		\br{1/2, 2/1, 3/3, 4/4}
		\pp{2, [[0, 1], 3]}
	} V^{2, (01)3}_a \braid[0.6]{
		\pp{2, [[0, 1], 3]}
		\br{2/1, 1/2, 3/3, 4/4}
		\br{1/1, 3/2, 2/3, 4/4}
		\pp{[0, 1], [2, 3]}
	}\Bigg) \right) \mathbf{i}_gZ_g\Bigg(\braid{
		\pp{[0, 1], [2, 3]}
		\br{1/1, 2/2, 3/3, 4/4}
		\pp{0, [[1, 2], 3]}
	} \Bigg).
\end{align*}
On the one hand, we have $Z_h(W^{1, (23)\infty}_c) \in \exp(\mathfrak{t}^f_{h, \{2,3,\infty\}; \{1\}})$. On the other hand, we have
\[
	Z_g\Bigg(\braid[0.6]{
		\pp{[0, 1], [2, 3]}
		\br{1/1, 2/3, 3/2, 4/4}
		\br{1/2, 2/1, 3/3, 4/4}
		\pp{2, [[0, 1], 3]}
	} V^{2, (01)3}_a \braid[0.6]{
		\pp{2, [[0, 1], 3]}
		\br{2/1, 1/2, 3/3, 4/4}
		\br{1/1, 3/2, 2/3, 4/4}
		\pp{[0, 1], [2, 3]}
	}\Bigg) \in \exp(\mathfrak{t}^f_{g, \{0,1,3\}; \{2\}})
\]
since removing the strand labelled by $2$ results in the trivial braid. At this point, it suffices to show that the images
\[
	\mathbf{i}_h(\mathfrak{t}^f_{h, \{2,3,\infty\}; \{1\}}) \quad\mbox{and}\quad \mathbf{i}_g(\mathfrak{t}^f_{g, \{0,1,3\}; \{2\}})
\]
within $\mathfrak{t}^f_{g+h;3}$ are mutually commutative. By Lemma \ref{lem:oncepunctured}, $\mathfrak{t}^f_{h, \{2,3,\infty\}; \{1\}}$ is generated by $\{x_1^{g+d}, y_1^{g+d}, t_{11}: 1\leq d\leq h\}$, and $\mathfrak{t}^f_{g, \{0,1,3\}; \{2\}}$ is generated by $\{x_2^p, y_2^p, t_{22}: 1\leq p\leq g\}$. It follows from the relations in $\mathfrak{t}^f_{g+h;3}$ that the images of these elements are mutually commutative. This completes the case $(\mathrm{N}_{g+h})$.\\

\noindent $(\mathrm{E}1_{g+h})$ $R^{1,2}R^{2,1} = \left( R^{1,2}\Phi^{2,1,3}A_a^{2,13}(\Phi^{2,1,3})^{-1}R^{2,1}, \Phi^{1,2,3}B_a^{1,23}(\Phi^{1,2,3})^{-1} \right)$ for $1\leq a\leq g+h$.

For $1\leq a\leq g$, we have
\begin{align*}
	&\left( e^{t_{12}/2} \varphi(t_{21}, t_{13}) I_{g,h}(Z_g, Z_h)(A_a^{1,2})^{2,13} \varphi(t_{21}, t_{13})^{-1}e^{t_{12}/2}, \varphi(t_{12}, t_{23}) I_{g,h}(Z_g, Z_h)(B_a^{1,2})^{1,23} \varphi(t_{12}, t_{23})^{-1} \right)\\
	&= \mathbf{i}_gZ_g\left( \braid[0.6]{
		\pp{0, [[1, 2], 3]}
		\br{1/1, 2/3, 3/2, 4/4}
		\br{1/2, 2/1, 3/3, 4/4}
		\pp{2, [0, [1, 3]]}
	} A^{2, 0(13)}_a \braid[0.6]{
		\pp{2, [0, [1, 3]]}
		\br{2/1, 1/2, 3/3, 4/4}
		\br{1/1, 2/3, 3/2, 4/4}
		\pp{0, [[1, 2], 3]}
	}, \braid{
		\pp{0, [[1, 2], 3]}
		\br{1/2, 2/1, 3/3, 4/4}
		\pp{1, [0, [2, 3]]}
	} B^{1, 0(23)}_a \braid{
		\pp{1, [0, [2, 3]]}
		\br{2/1, 1/2, 3/3, 4/4}
		\pp{0, [[1, 2], 3]}
	} \right)\\
	&= \mathbf{i}_gZ_g\left( \braid[0.6]{
		\pp{0, [[1, 2], 3]}
		\br{1/2, 2/3, 3/1, 4/4}
		\pp{2, [0, [1, 3]]}
		\br{1/1, 2/3, 3/2, 4/4}
		\pp{2, [1, [0, 3]]}
	} A^{2, 1(03)}_a \braid[0.6]{
		\pp{2, [1, [0, 3]]}
		\br{1/1, 3/2, 2/3, 4/4}
		\pp{2, [0, [1, 3]]}
		\br{2/1, 1/3, 3/2, 4/4}
		\pp{0, [[1, 2], 3]}
	}, \braid[0.6]{
		\pp{0, [[1, 2], 3]}
		\br{1/2, 2/1, 3/3, 4/4}
		\pp{1, [0, [2, 3]]}
		\br{1/1, 2/3, 3/2, 4/4}
		\pp{1, [2, [0, 3]]}
	} B^{1, 2(03)}_a \braid[0.6]{
		\pp{1, [2, [0, 3]]}
		\br{1/1, 3/2, 2/3, 4/4}
		\pp{1, [0, [2, 3]]}
		\br{2/1, 1/2, 3/3, 4/4}
		\pp{0, [[1, 2], 3]}
	} \right)\\
	&= \mathbf{i}_gZ_g\left( \braid{
		\pp{0, [[1, 2], 3]}
		\br{1/3, 2/1, 3/2, 4/4}
		\pp{[1, 2], [0, 3]}
	} \Bigg(\braid{
		\pp{[1, 2], [0, 3]}
		\br{1/2, 2/1, 3/3, 4/4}
		\pp{2, [1, [0, 3]]}
	} A^{2, 1(03)}_a \braid{
		\pp{2, [1, [0, 3]]}
		\br{1/2, 2/1, 3/3, 4/4}
		\pp{[1, 2], [0, 3]}
	}, \braid{
		\pp{[1, 2], [0, 3]}
		\br{1/1, 2/2, 3/3, 4/4}
		\pp{1, [2, [0, 3]]}
	} B^{1, 2(03)}_a \braid{
		\pp{1, [2, [0, 3]]}
		\br{1/1, 2/2, 3/3, 4/4}
		\pp{[1, 2], [0, 3]}
	}\Bigg) \braid{
		\pp{[1, 2], [0, 3]}
		\br{3/1, 1/2, 2/3, 4/4}
		\pp{0, [[1, 2], 3]}
	}\right)\\
	&\overset{(\mathrm{E}1_{g})}= \mathbf{i}_gZ_g\left( \braid[0.6]{
		\pp{0, [[1, 2], 3]}
		\br{1/3, 2/1, 3/2, 4/4}
		\pp{[1, 2], [0, 3]}
		\br{1/2, 2/1, 3/3, 4/4}
		\br{1/2, 2/1, 3/3, 4/4}
		\pp{[1, 2], [0, 3]}
		\br{3/1, 1/2, 2/3, 4/4}
		\pp{0, [[1, 2], 3]}
	}\right) = \mathbf{i}_gZ_g\left( \braid[0.6]{
		\pp{0, [[1, 2], 3]}
		\br{1/1, 2/3, 3/2, 4/4}
		\br{1/1, 2/3, 3/2, 4/4}
		\pp{0, [[1, 2], 3]}
	}\right) = e^{t_{12}}.
\end{align*}
Let $1\leq b\leq h$. For $a = g + b$, we have
\begin{align*}
	&\left( e^{t_{12}/2} \varphi(t_{21}, t_{13}) I_{g,h}(Z_g, Z_h)(A_a^{1,2})^{2,13} \varphi(t_{21}, t_{13})^{-1}e^{t_{12}/2}, \varphi(t_{12}, t_{23}) I_{g,h}(Z_g, Z_h)(B_a^{1,2})^{1,23} \varphi(t_{12}, t_{23})^{-1} \right)\\
	&=  \mathbf{i}_hZ_h\left(\braid{
		\pp{[[1, 2], 3], \infty}
		\br{1/2, 2/1, 3/3, 4/4}
		\pp{2, [[1, 3], \infty]}
	} A^{2, (13)\infty}_b \braid{
		\pp{2, [[1, 3], \infty]}
		\br{1/2, 2/1, 3/3, 4/4}
		\pp{[[1, 2], 3], \infty}
	}, \braid{
		\pp{[[1, 2], 3], \infty}
		\br{1/1, 2/2, 3/3, 4/4}
		\pp{1, [[2, 3], \infty]}
	} B^{1, (23)\infty}_b \braid{
		\pp{1, [[2, 3], \infty]}
		\br{1/1, 2/2, 3/3, 4/4}
		\pp{[[1, 2], 3], \infty}
	} \right)\\
	&= \mathbf{i}_hZ_h\left(\braid{
		\pp{[[1, 2], 3], \infty}
		\br{1/2, 2/1, 3/3, 4/4}
		\pp{2, [1, [3, \infty]]}
	} A^{2, 1(3\infty)}_b \braid{
		\pp{2, [1, [3, \infty]]}
		\br{1/2, 2/1, 3/3, 4/4}
		\pp{[[1, 2], 3], \infty}
	}, \braid{
		\pp{[[1, 2], 3], \infty}
		\br{1/1, 2/2, 3/3, 4/4}
		\pp{1, [2, [3, \infty]]}
	} B^{1, 2(3\infty)}_b \braid{
		\pp{1, [2, [3, \infty]]}
		\br{1/1, 2/2, 3/3, 4/4}
		\pp{[[1, 2], 3], \infty}
	} \right)\\
	&= \mathbf{i}_hZ_h\left( \braid{
		\pp{[[1, 2], 3], \infty}
		\br{1/1, 2/2, 3/3, 4/4}
		\pp{[1, 2], [3, \infty]}
	} \Bigg(\braid{
		\pp{[1, 2], [3, \infty]}
		\br{1/2, 2/1, 3/3, 4/4}
		\pp{2, [1, [3, \infty]]}
	} \!A^{2, 1(3\infty)}_b\! \braid{
		\pp{2, [1, [3, \infty]]}
		\br{1/2, 2/1, 3/3, 4/4}
		\pp{[1, 2], [3, \infty]}
	}, \braid{
		\pp{[1, 2], [3, \infty]}
		\br{1/1, 2/2, 3/3, 4/4}
		\pp{1, [2, [3, \infty]]}
	} \!B^{1, 2(3\infty)}_b\! \braid{
		\pp{1, [2, [3, \infty]]}
		\br{1/1, 2/2, 3/3, 4/4}
		\pp{[1, 2], [3, \infty]}
	} \Bigg) \braid{
		\pp{[1, 2], [3, \infty]}
		\br{1/1, 2/2, 3/3, 4/4}
		\pp{[[1, 2], 3], \infty}
	}\right)\\
	&\overset{(\mathrm{E}1_{h})}= \mathbf{i}_hZ_h\left( \braid[0.6]{
		\pp{[[1, 2], 3], \infty}
		\br{1/2, 2/1, 3/3, 4/4}
		\br{1/2, 2/1, 3/3, 4/4}
		\pp{[[1, 2], 3], \infty}
	}\right) = e^{t_{12}}.\\
\end{align*}

\noindent $(\mathrm{E}2_{g+h})$ $R^{1,2}R^{2,1}(F^{1,2})^{2(1-g-h)} = ((A_{g+h}^{1,2})^{-1}, B^{1,2}_{g+h})\cdots ((A^{1,2}_1)^{-1}, B^{1,2}_1)$.

We first compute
\begin{align*}
	\mathbf{i}_hZ_h\Bigg(\braid[0.6]{
		\pp{[1, 2], \infty}
		\br{1/3, 2/1, 3/2}
		\br{1/2, 2/3, 3/1}
		\pp{[1, 2], \infty}
	}\Bigg) &= \mathbf{i}_h \Big( \varphi(t_{12}, z_2^\infty)
	e^{t_{12} + z_1^\infty} \varphi(t_{12}, z_2^\infty)^{-1}\Big)\\
	&= \mathbf{i}_g \Big(\varphi(t_{12}, -z_2^0 - t_{12}) e^{-z_1^0 - t_{11}} \varphi(t_{12}, -z_2^0 - t_{12})^{-1} \Big)\\
	&= \mathbf{i}_g \Big(\varphi(t_{12}, z_1^0) e^{-z_1^0 - t_{11}} \varphi(t_{12}, z_1^0)^{-1} \Big)\\
	&= \mathbf{i}_g Z_g\Bigg( \braid[0.6]{
		\pp{0, [1, 2]}
		\br{2/1, 1/2, 3/3}
		\br{2/1, 1/2, 3/3}
		\pp{0, [1, 2]}
	}\Bigg) e^{- t_{11}},
\end{align*}
where the second equality comes from Lemma \ref{lem:igihtransport} and that $t_{22}$ is central, and the third comes from that $z_1^0 + z^0_2 + t_{12}$ commutes with $t_{12}$ and $z_1^0$. Then, we have
\begin{align*}
	&\big( I_{g,h}(Z_g, Z_h)(A_{g+h}^{1,2})^{-1}, I_{g,h}(Z_g, Z_h)(B^{1,2}_{g+h}) \big) \cdots \big( I_{g,h}(Z_g, Z_h)(A_1^{1,2})^{-1}, I_{g,h}(Z_g, Z_h)(B^{1,2}_1) \big)\\
	&= \big( I_{g,h}(Z_g, Z_h)(A_{g+h}^{1,2})^{-1}, I_{g,h}(Z_g, Z_h)(B^{1,2}_{g+h}) \big) \cdots \big( I_{g,h}(Z_g, Z_h)(A_{g+1}^{1,2})^{-1}, I_{g,h}(Z_g, Z_h)(B^{1,2}_{g+1}) \big)\\
	&\qquad \cdot \big( I_{g,h}(Z_g, Z_h)(A_{g}^{1,2})^{-1}, I_{g,h}(Z_g, Z_h)(B^{1,2}_{g}) \big) \cdots \big( I_{g,h}(Z_g, Z_h)(A_1^{1,2})^{-1}, I_{g,h}(Z_g, Z_h)(B^{1,2}_1) \big)\\
	&= \mathbf{i}_hZ_h\Bigg(\braid{
		\pp{[1, 2], \infty}
		\br{1/1, 2/2, 3/3}
		\pp{1, [2, \infty]}
	} ((A_{h}^{1,2\infty})^{-1}, B^{1,2\infty}_{h})\cdots ((A^{1,2\infty}_{1})^{-1}, B^{1,2\infty}_{1}) \braid{
		\pp{1, [2, \infty]}
		\br{1/1, 2/2, 3/3}
		\pp{[1, 2], \infty}
	}\Bigg)\\
	&\qquad \cdot \mathbf{i}_gZ_g\Bigg(\braid{
		\pp{0, [1, 2]}
		\br{1/2, 2/1, 3/3}
		\pp{1, [0, 2]}
	} ((A_{g}^{1,02})^{-1}, B^{1,02}_{g})\cdots ((A^{1,02}_1)^{-1}, B^{1,02}_1) \braid{
		\pp{1, [0, 2]}
		\br{2/1, 1/2, 3/3}
		\pp{0, [1, 2]}
	}\Bigg)\\
	&\overset{(\mathrm{E}2_{g}), (\mathrm{E}2_{h})}= \mathbf{i}_hZ_h\Bigg(\braid[0.6]{
		\pp{[1, 2], \infty}
		\br{1/3, 2/1, 3/2}
		\br{1/2, 2/3, 3/1}
		\pp{[1, 2], \infty}
	}\Bigg) e^{(1-h)t_{11}} \mathbf{i}_gZ_g\Bigg(\braid[0.6]{
		\pp{0, [1, 2]}
		\br{1/2, 2/1, 3/3}
		\pp{1, [0, 2]}
		\br{1/3, 2/1, 3/2}
		\br{1/2, 2/3, 3/1}
		\pp{1, [0, 2]}
		\br{2/1, 1/2, 3/3}
		\pp{0, [1, 2]}
	}\Bigg) e^{(1-g)t_{11}} \\
	&=\mathbf{i}_g Z_g\Bigg( \braid[0.6]{
		\pp{0, [1, 2]}
		\br{2/1, 1/2, 3/3}
		\br{2/1, 1/2, 3/3}
		\pp{0, [1, 2]}
	}\Bigg) e^{-ht_{11}} \mathbf{i}_gZ_g\Bigg(\braid[0.6]{
		\pp{0, [1, 2]}
		\br{1/2, 2/1, 3/3}
		\br{1/3, 2/1, 3/2}
		\br{1/1, 2/3, 3/2}
		\pp{0, [1, 2]}
	}\Bigg) e^{(1-g)t_{11}}\\
    	&= \mathbf{i}_g Z_g\Bigg( \braid[0.6]{
		\pp{0, [1, 2]}
		\br{1/1, 2/3, 3/2}
		\br{1/1, 2/3, 3/2}
		\pp{0, [1, 2]}
	}\Bigg) e^{(1-g-h)t_{11}} = e^{t_{12} + (1-g-h)t_{11}}.
\end{align*}
Thus, we have checked all the relations, and this completes the proof.\qed\\

As in the previous section, we have a corresponding bi-torsor structure. 
\begin{theorem}\label{thm:torsorfus}
There is a unique pair of morphisms
\[
	\mathbf{GT}_g(-)\times_{\mathbf{GT}(-)}\mathbf{GT}_h(-) \to \mathbf{GT}_{g+h}(-) \quad\mbox{and}\quad \mathbf{GRT}_g\times_{\mathbf{GRT}} \mathbf{GRT}_h \to \mathbf{GRT}_{g+h},
\]
of group schemes, over which $I_{g,h}$ is equivariant.
\end{theorem}

The construction and the proof is similar to Theorem \ref{thm:torsorind}. In fact, for $(\mathsf{F}; \mathsf{F}_g, \mathsf{F}_h) \in (\mathbf{GT}_g\times_{\mathbf{GT}}\mathbf{GT}_h)(\mathbb{K})$, the formula for the image $\mathsf{F}_{g+h}$ by the above morphism is given by
\begin{align*}
	\mathsf{F}_{g+h}(W_a^{1,2}) &= j_g\circ\mathsf{F}_g\Bigg(\braid{
		\pp{0, [1, 2]}
		\br{1/2, 2/1, 3/3}
		\pp{1, [0, 2]}
	} W^{1, 02}_a \braid{
		\pp{1, [0, 2]}
		\br{2/1, 1/2, 3/3}
		\pp{0, [1, 2]}
	}\Bigg),\mbox{ and}\\
	\mathsf{F}_{g+h}(W_{g+b}^{1,2}) &= j_h\circ \mathsf{F}_h\Bigg(\braid{
		\pp{[1, 2], \infty}
		\br{1/1, 2/2, 3/3}
		\pp{1, [2, \infty]}
	} W^{1, 2\infty}_b \braid{
		\pp{1, [2, \infty]}
		\br{1/1, 2/2, 3/3}
		\pp{[1, 2], \infty}
	}\Bigg)
\end{align*}
for $1\leq a\leq g$ and $1\leq b\leq h$. Here,
\begin{align*}
	j_g&\colon \mathbf{PaB}^f_g(\{0\}; -) \to \mathbf{PaB}^f_{g+h},\mbox{ and}\\
	j_h&\colon \mathbf{PaB}^f_h(\{\infty\}; -) \to \mathbf{PaB}^f_{g+h}
\end{align*}
are similarly defined to $\mathbf{PaB}^f_g(\mathbf{2}; -)$ appeared in the previous section, using the gluing given in Figure \ref{fig:fusion}.\\

\begin{remark}
Again, we have several choices for the parenthesised bijections on $\{0,1\}$ and $\{1, \infty\}$ for the formula; we have used $(01)$ and $(1\infty)$. For other choices, see the next section.\\
\end{remark}

\section{Actions of GT Groups}\label{sec:iii}

In this section, we discuss the choice of parenthesisations used in the constructions of maps $I_g$ and $I_{g,h}$, and we show that their difference is absorbed in the action of GT groups.\\

We start with the relation between mapping class groups and the GT group. Recall that we fixed an embedding $D^2 \to \Sigma_g$. Let $\iota \colon D^2 \to D^2$ be the reflection by the real axis. For a subset $A\subset \Sigma_g$, put
\begin{align*}
	\mathrm{Diff}(\Sigma_g | D^2) &= \{\varphi \colon \Sigma_g \to \Sigma_g \mbox{ diffeomorphism}: \varphi(D^2) = D^2, \varphi|_{D^2} = \id_{D^2}\,\mbox{or }\iota \},\\
	\mathrm{Diff}^+(\Sigma_g | A) &= \{\varphi \colon \Sigma_g \to \Sigma_g \mbox{ diffeomorphism}: \varphi(A) = A, \varphi|_{A} = \id_{A}\}
\end{align*}
and define the \emph{mapping class group} (resp.\ the \emph{extended mapping class group}) of the $\Sigma_g$ relative to $D^2$ by $\Gamma_{g,1} = \pi_0(\mathrm{Diff}^+(\Sigma_g | D^2))$ (resp.\ $\tilde\Gamma_{g,1} = \pi_0(\mathrm{Diff}(\Sigma_g | D^2))$). We have the exact sequence
\begin{align}\label{eq:extended_mcg}
	1 \to \Gamma_{g,1} \to \tilde\Gamma_{g,1} \to \{\id_{D^2}, \iota\} \to 1.
\end{align}

Next, we define the operad $\mathbf{B}^f$ over the SMC of groupoids and a $\mathbf{B}^f$-module $\mathbf{B}^f_g$. Recall that the embedding $D^2 \to \Sigma_g$ realises an element of $\mathbf{TO}(M)$ as a simply connected region (which we simply refer to as a base point) of $\mathrm{Conf}^f_M(D^2) \subset \mathrm{Conf}^f_M(\Sigma_g)$. Then, $\mathbf{B}^f$ is defined by
\begin{align*}
	\mathrm{Ob}(\mathbf{B}^f)(M) &= \mathbf{TO}(M),\\
	\mathbf{B}^f(M)(s,t) &= \pi_1(\mathrm{Conf}^f_M(D^2); s,t)
\end{align*}
for any finite set $M$ and $s, t\in \mathbf{TO}(M)$, and $\mathbf{B}^f_g$ by
\begin{align*}
	\mathrm{Ob}(\mathbf{B}^f_g)(M) &= \mathbf{TO}(M),\\
	\mathbf{B}^f_g(M)(s,t) &= \pi_1(\mathrm{Conf}^f_M(\Sigma_g); s,t).
\end{align*}
The $\mathbf{B}^f$-module structure on $\mathbf{B}^f_g$ is similarly defined to $\mathbf{PaB}^f_g$. We use the same symbols $R^{1,2}, F^{1,2}, W_a^{1,2}$ for generators of $\mathbf{B}^f$ and $\mathbf{B}^f_g$. The operad $\mathbf{B}^f$ has appeared in Section 6 of \cite{cob} under the name $\mathsf{CoRB}$, and it was also denoted as $\mathbf{CoB}^f$ in Definition 3.1 of \cite{gonzalez}.

There is a natural morphism $\mathbf{PaB}^f \to \mathbf{B}^f$ of operads, and $\mathbf{B}^f$ is obtained by imposing the relation $\Phi^{1,2,3} = \id$; namely, $\mathbf{B}^f$ is the universal operad over the SMC of groupoids such that any morphism $\mathsf{F}\colon \mathbf{PaB}^f \to \mathbf{O}$ in the same category with $\mathsf{F}(1(23)) = \mathsf{F}((12)3) =: s$ and $\mathsf{F}(\Phi^{1,2,3}) = \id_s$ is uniquely factored as $\mathbf{PaB}^f \to \mathbf{B}^f \to \mathbf{O}$. Likewise, there is a natural morphism $\mathbf{PaB}^f_g \to \mathbf{B}^f_g$ of operad modules over $\mathbf{PaB}^f \to \mathbf{B}^f$, and we have the universality $\mathbf{B}^f_g = \mathbf{PaB}^f_g/(\mbox{the action of }\Phi^{1,2,3})$.

\begin{lemdef}\label{lem:autgt}\ 
\begin{enumerate}[(a)]
	\item The groups $\Aut(\mathbf{B}^f)$ and $\Aut(\mathbf{PaB}^f)$ of object-preserving automorphisms of operads are isomorphic. We call these isomorphic groups $\mathbf{GT}$. 
	\item The groups $\Aut(\mathbf{B}^f, \mathbf{B}^f_g)$ and $\Aut(\mathbf{PaB}^f, \mathbf{PaB}^f_g)$ of object-preserving automorphisms of operad modules are isomorphic. We call these isomorphic groups $\mathbf{GT}_g$. 
	\item The forgetful maps $\Aut(\mathbf{B}^f, \mathbf{B}^f_g) \to \Aut(\mathbf{B}^f)$ and $\Aut(\mathbf{PaB}^f, \mathbf{PaB}^f_g) \to \Aut(\mathbf{PaB}^f)$ are naturally identified under the above isomorphisms.
\end{enumerate}
\end{lemdef}
\begin{proof}
(a) We define the subgroup $\Aut^\Phi(\mathbf{PaB}^f) \subset \Aut(\mathbf{PaB}^f)$ by 
\[
	\Aut^\Phi(\mathbf{PaB}^f) = \{\mathsf{F} \in \Aut(\mathbf{PaB}^f): F(\Phi^{1,2,3}) = \Phi^{1,2,3}\}.
\]
Then, we have a natural group morphism $\Aut^\Phi(\mathbf{PaB}^f) \to \Aut(\mathbf{B}^f)$ by the universality of $\mathbf{B}^f$. We also have a group morphism $\Aut(\mathbf{B}^f) \to \Aut^\Phi(\mathbf{PaB}^f)$ defined as follows.   For a finite set $M$ and $p,q \in \mathbf{PaTO}(M)$, denote by $s, t$ their image by the projection $\mathbf{PaTO}(M) \to \mathbf{TO}(M)$. Then, $p$ and $s$ (resp.\ $q$ and $t$) specify the same base point in $\mathrm{Conf}^f_M(D^2)$. We lift $\bar{\mathsf{F}} \in \Aut(\mathbf{B}^f)$ to $\mathsf{F} \in \Aut(\mathbf{PaB}^f)$ by declaring
\[
	\mathsf{F}\colon \mathbf{PaB}^f(p,q) \to \mathbf{PaB}^f(p,q)
\]
is a copy of $\bar{\mathsf{F}}\colon \mathbf{B}^f(s,t) \to \mathbf{B}^f(s,t)$
via the identification
\[
	\mathbf{B}^f(s,t) = \pi_1(\mathrm{Conf}^f_M(D^2); s, t) = \pi_1(\mathrm{Conf}^f_M(D^2); p, q) = \mathbf{PaB}^f(p,q).
\]
This $\mathsf{F}$ is again a morphism of operads. These give the isomorphism $\Aut^\Phi(\mathbf{PaB}^f) \cong \Aut(\mathbf{B}^f)$.

On the other hand, the homeomorphisms $\id_{D^2}$ and $\iota$ preserve the real axis in $D^2$, and hence the base points $\mathbf{PaTO}(M)$ of $\mathrm{Conf}^f_M(D^2)$. Therefore, these induce automorphisms of the groupoid $\mathbf{PaB}^f(M)$ for each $M$. This is checked to be an automorphism of an operad, and defines a natural morphism
\[
	\{\id_{D^2}, \iota\} \hookrightarrow \Aut^\Phi(\mathbf{PaB}^f) \subset  \Aut(\mathbf{PaB}^f).
\]
Now we invoke Proposition 4.1 of \cite{drinfeld}, which states that $\Aut(\mathbf{PaB}^f)$ coincides with the image of $\{\id_{D^2}, \iota\}$, so we have $ \Aut^\Phi(\mathbf{PaB}^f) =  \Aut(\mathbf{PaB}^f)$. Combining all of these yields the isomorphism as claimed.

\noindent (b) By (a), any element $(\mathsf{F}, \mathsf{F}_g) \in \Aut(\mathbf{PaB}^f, \mathbf{PaB}^f_g)$ satisfies $\mathsf{F}(\Phi^{1,2,3}) = \Phi^{1,2,3}$. Therefore, by constructing similar isomorphisms to (a), we conclude $\Aut(\mathbf{PaB}^f, \mathbf{PaB}^f_g) \cong \Aut(\mathbf{B}^f, \mathbf{B}^f_g)$.

\noindent (c) is clear.
\end{proof}

Now we construct a group morphism
\begin{align}\label{eq:Bmcg}
	B\colon \tilde\Gamma_{g,1} \to \mathbf{GT}_g = \Aut(\mathbf{B}^f, \mathbf{B}^f_g).
\end{align}
Take $\gamma\in \tilde\Gamma_{g,1}$. Then, any representative of $\gamma$ preserves the real axis in $D^2$ by its definition, and induces a homeomorphism from $\mathrm{Conf}^f_M(\Sigma_g)$ to itself while preserving the base points $\mathbf{TO}(M)$. Therefore, it naturally gives an automorphism $\gamma_*$ of the groupoid $\mathbf{B}^f_g(M)$ for each finite set $M$. Next, $\gamma|_{D^2} \in \{\id_{D^2}, \iota\}$ induces an operad automorphism $(\gamma|_{D^2})_*$ of $\mathbf{B}^f$ as explained above. Then, the pair $((\gamma|_{D^2})_*, \gamma_*)$ is an automorphism of operad modules since $\gamma_*$ is compatible with the operadic composition of braids. Lastly, these are independent of a representative of $\gamma$, we have a well-defined map $B(\gamma) = ((\gamma|_{D^2})_*, \gamma_*)$, which is readily checked to be a group morphism.

Put $K = \Ker(\mathbf{GT}_g \to \mathbf{GT})$. Then, we have the commutative diagram
\[\begin{tikzcd}[cramped, ampersand replacement=\&]
	1 \arrow[r]\&  \Gamma_{g,1} \arrow[r]\arrow[d, "B|_{\Gamma_{g,1}}"]\& \tilde\Gamma_{g,1} \arrow[r]\arrow[d, "B"]\& \{\id_{D^2}, \iota\} \arrow[r]\arrow[d, "\cong"]\& 1\\
	1 \arrow[r]\& K\arrow[r] \& \mathbf{GT}_g \arrow[r]\& \mathbf{GT} \& \phantom{1}
\end{tikzcd}\]
with the rows exact. It follows that the forgetful map $\mathbf{GT}_g \to \mathbf{GT}$ is surjective, which implies the exactness of
\begin{align}\label{eq:gt_exact}
	1 \to K \to \mathbf{GT}_g \to \mathbf{GT} \to 1.
\end{align}

\begin{proposition}\label{prop:mcgex}
The group morphism $B$ gives the isomorphism between \eqref{eq:extended_mcg} and \eqref{eq:gt_exact}.
\end{proposition}
\begin{proof}
By Five Lemma, it is enough to show that
\[
	B|_{\Gamma_{g,1}}\colon \Gamma_{g,1} \to K
\]
is an isomorphism using the above diagram.

We first recall the Dehn--Nielsen--Baer-type theorem for a surface with boundary. Let $u,v\in D^2$ be two distinguished points, such that the closed $2$-disk $D = D(v; |u-v|)$ centred at $v$ with the radius $|u-v|$ lies inside $D^2$, and denote by $\partial D \in \pi_1(\Sigma_g \setminus \mathring{D}; u)$ the boundary loop with the induced orientation. Then, we have a natural isomorphism
\begin{align}\label{eq:DNB}
	P\colon \Gamma_{g,1} \xrightarrow{\cong} \Aut_\partial(\pi_1(\Sigma_g \setminus \mathring{D}; u)) := \{\theta\in \Aut (\pi_1(\Sigma_g \setminus \mathring{D}; u)) : \theta(\partial D) = \partial D\}.
\end{align}
In fact, the natural inclusion $\mathrm{Diff}^+(\Sigma_g | D^2) \hookrightarrow \mathrm{Diff}^+(\Sigma_g | D)$ is a homotopy equivalence and hence $\Gamma_{g,1} = \pi_0(\mathrm{Diff}^+(\Sigma_g | D^2)) \to \pi_0(\mathrm{Diff}^+(\Sigma_g | D))$ is an isomorphism, and the further isomorphism with $\Aut_\partial(\pi_1(\Sigma_g \setminus \mathring{D}; u))$ can be found in \cite{wang}, for example.

From now on, we fix $u, v \in {]}{-}1, 1{[} \subset D^2$ with $u < v$ representing the points labelled by $1$ and $2$ as in Figure \ref{fig:generators}. Let $\vec u, \vec v \in UTD^2\subset UT\Sigma_g$ be the points $u, v$ equipped with the rightward unit tangent vectors, and
\[
	\varpi\colon \mathrm{PB}^f_{g,\{2\};\{1\}} = \pi_1(UT(\Sigma_g \setminus \mathring{D}); \vec u) \to \pi_1(\Sigma_g \setminus \mathring{D}; u)
\]
the quotient map induced by the projection of the fibre bundle $UT(\Sigma_g \setminus \mathring{D}) \to \Sigma_g \setminus \mathring{D}$. The element $F^{1,2} \in \mathrm{PB}^f_{g,\{2\};\{1\}}$ represents the fibre class, and we have $\varpi(F^{1,2}) = 1$ in $\pi_1(\Sigma_g \setminus \mathring{D}; u)$.

Next, we define a group morphism $C\colon K \to \Aut_\partial(\pi_1(\Sigma_g \setminus \mathring{D}; u))$. For $(\id, \mathsf{F}_g) \in K$, we can restrict the automorphism $\mathsf{F}_g$ of $\mathbf{B}^f_g$ to obtain $\mathsf{F}_g|_{ \mathrm{PB}^f_{g,\{2\};\{1\}}}$ on \vspace{-10pt}
\[
	\Ker \big( \mathbf{B}^f_g(12,12) \xrightarrow{\varepsilon^{\mathbf{PaB}^f_g}_{\{2\},\{1\}}} \mathbf{B}^f_g(2,2)\big)\cong \mathrm{PB}^f_{g,\{2\};\{1\}}.
\]
We also have $\mathsf{F}_g(F^{1,2}) = F^{1,2}$. Therefore, the automorphism $\mathsf{F}_g|_{\mathrm{PB}^f_{g,\{2\};\{1\}}}$ further induces a unique automorphism $\theta_{\mathsf{F}_g}$ of $\pi_1(\Sigma_g \setminus \mathring{D}; u)$ satisfying
\begin{align}\label{eq:theta_varpi}
	\theta_{\mathsf{F}_g} \circ \varpi = \varpi \circ \mathsf{F}_g|_{ \mathrm{PB}^f_{g,\{2\};\{1\}}}.
\end{align}
In addition, we have $R^{1,2}R^{2,1} \in \mathrm{PB}^f_{g,\{2\};\{1\}}$, $\mathsf{F}_g(R^{1,2}R^{2,1}) = R^{1,2}R^{2,1}$ and $\varpi(R^{1,2}R^{2,1}) = \partial D$, so we conclude that $\theta_{\mathsf{F}_g}$ preserves the boundary loop $\partial D$. This gives a group morphism
\[
	C\colon K \to \Aut_\partial(\pi_1(\Sigma_g \setminus \mathring{D}; u)): (\id, \mathsf{F}_g) \mapsto \theta_{\mathsf{F}_g}.
\]

We shall show $P = C\circ B|_{\Gamma_{g,1}}$. For $\gamma \in \Gamma_{g,1}$, we have
\begin{align*}
	C\circ B|_{\Gamma_{g,1}} (\gamma) &= C(\gamma_*) = \theta_{\gamma_*}
\end{align*}
in $\Aut_\partial(\pi_1(\Sigma_g \setminus \mathring{D}; u))$. Since $\theta_{\gamma_*}$ is an induced morphism by $\gamma$ on $\pi_1(\Sigma_g \setminus \mathring{D}; u)$, this is equal to $P(\gamma)$ by its definition.

Since $P$ is an isomorphism, we know that $C$ is a surjection. It only remains to show that $C$ is injective. Take $(\id, \mathsf{F}_g) \in \Ker C$ and fix $1\leq a\leq g$ and $W = A,B$. Then, $\varpi(W_a^{1,2}) \in \pi_1(\Sigma_g \setminus \mathring{D}; u)$ and we have
\begin{align*}
	\varpi(W_a^{1,2}) = C(\id, \mathsf{F}_g)(\varpi(W_a^{1,2})) = \theta_{\mathsf{F}_g}(\varpi(W_a^{1,2})) = \varpi (\mathsf{F}_g(W_a^{1,2}))
\end{align*}
where the last equality follows from \eqref{eq:theta_varpi}. Therefore, using the exact sequence
\[
	1 \to \mathbb{Z} \to \mathrm{PB}^f_{g,\{2\};\{1\}} \xrightarrow{\varpi} \pi_1(\Sigma_g \setminus \mathring{D}; u) \to 1
\]
with $\mathbb{Z}$ generated by $F^{1,2}$, we obtain
\begin{align}\label{eq:commonimage}
	\mathsf{F}_g(W_a^{1,2})  = W_a^{1,2} (F^{1,2})^r
\end{align}
for some $r\in \mathbb{Z}$. We have a relation in $\mathbf{B}^f_g$ corresponding to $(\mathrm{D}'_g)$ which reads
\[
	W^{12,3}_a = W^{1,23}_a R^{1,2} W^{2,13}_a R^{2,1}.
\]
Since both $\mathsf{F}_g$ is a morphism of $\mathbf{B}^f$-modules, we have
\begin{align*}
	\mathsf{F}_g(W^{12,3}_a) &= \mathsf{F}_g(W^{1,23}_a R^{1,2} W^{2,13}_a R^{2,1})\\
	&= W^{1,23}_a (F^{1,23})^r R^{1,2} W^{2,13}_a (F^{2,13})^r R^{2,1}\\
	&= W^{1,23}_a R^{1,2} W^{2,13}_a R^{2,1} \cdot (F^{1,23})^r ((R^{2,1})^{-1} F^{2,13} R^{2,1})^r\\
	&= W^{12,3}_a (F^{1,23})^r ((R^{2,1})^{-1} F^{2,13} R^{2,1})^r,
\end{align*}
where the third equality comes from the fact that $F^{1,23}$ is central in $\mathbf{B}^f(3)(123,123)$. On the other hand, we have $\mathsf{F}_g(W^{12,3}_a) = W^{12,3}_a (F^{12,3})^r$ by applying the operadic map $(-)^{12,3}$ to \eqref{eq:commonimage}. These imply
\[
	(F^{1,23})^r ((R^{2,1})^{-1} F^{2,13} R^{2,1})^r = (F^{12,3})^r,
\]
and comparing the underlying braids yields $r = 0$ and hence $\mathsf{F}_g(W_a^{1,2}) = W_a^{1,2}$ for any $1\leq a\leq g$ and $W = A, B$. Since $\{W_a^{1,2}: 1\leq a\leq g, \,W = A, B\}$ generates $\mathbf{B}^f_g$ as $\mathbf{B}^f$-modules, $\mathsf{F}_g$ is the identity map, and $C$ is injective.
\end{proof}

We also have a group morphism $\mathrm{PB}^f_{g;1} \to \Gamma_{g,1}$ as a part of the exact sequence (for example, see Chapter 4 of \cite{birman})
\[
	\cdots \to \mathrm{PB}^f_{g;1} \to \Gamma_{g,1} \to \Gamma_{g,0} \to 1,
\]
where $\Gamma_{g,0}$ is the orientation-preserving mapping class group of $\Sigma_g$. The composition $\mathrm{PB}^f_{g;1} \to \Gamma_{g,1} \to \mathbf{GT}_g$ gives the action of $\mathrm{PB}^f_{g;1}$ on $\mathbf{PaB}^f_g$ by conjugation. There is an analogous statement for the GRT group.

\begin{proposition}\label{prop:grt}
Let $\xi \in \mathfrak{t}^f_{g;1}$, and $\xi^M \in \mathfrak{t}^f_{g;M}$ be the image of $\xi$ by the operadic map $\mathfrak{t}^f_{g;1} \to \mathfrak{t}^f_{g;M}$ associated with the unique map $M \to \{1\}$ of finite sets. Then, the conjugation action
\[
	\exp(\ad \xi^M) \colon U(\mathfrak{t}^f_{g;M}) \to U(\mathfrak{t}^f_{g;M})
\]
for a finite set $M$ defines a group morphism
\[
	\exp(\mathfrak{t}^f_{g;1})\to \Ker\big(\mathbf{GRT}_g(\mathbb{K}) \to \mathbf{GRT}(\mathbb{K})\big).
\]
\end{proposition}
\begin{proof}
Recall that an element of $\Ker\big(\mathbf{GRT}_g(\mathbb{K}) \to \mathbf{GRT}(\mathbb{K})\big)$ is an automorphism of a $\mathbf{PaCD}^f$-module $\mathsf{G}\colon \mathbf{PaCD}^f_g \to \mathbf{PaCD}^f_g$, which is a collection of automorphisms $\mathsf{G}(M)\colon \mathbf{PaCD}^f_g(M) \to \mathbf{PaCD}^f_g(M)$ of completed Hopf groupoids compatible with the $\mathbf{PaCD}^f$-action induced by \eqref{eq:PaCD_action}.

Now we prove that the collection $\{\exp(\ad \xi^M): M \mbox{ finite set}\}$ assembles into an automorphism of $\mathbf{PaCD}^f_g$ as a $\mathbf{PaCD}^f$-module. Firstly, the map $\exp(\ad \xi^M)$ gives an automorphism of the completed Hopf groupoid $\mathbf{PaCD}^f_g(M)$ for each finite set $M$ since each coalgebra $\mathbf{PaCD}^f_g(p,q)$ of morphisms for $p,q\in \mathbf{PaTO}(M)$ is a copy of $U(\mathfrak{t}^f_{g;M})$, the product is also given by the multiplication on $U(\mathfrak{t}^f_{g;M})$, and $\exp(\ad \xi^M)$ is an automorphism of the Hopf algebra $U(\mathfrak{t}^f_{g;M})$.

Next, for any map $\phi\colon M\to M'$ of finite sets, the composition of $\phi$ with the unique map $M' \to \{1\}$ is indeed the unique map $M \to \{1\}$, and hence $\phi^*(\xi^{M'}) = \xi^M$. Therefore, the operadic map $\phi^*\colon \mathfrak{t}^f_{g;M'} \to \mathfrak{t}^f_{g;M}$ satisfies $\phi^*\circ \exp(\ad \xi^{M'}) = \exp(\ad \xi^M) \circ \phi^*$. In addition, $\xi^M$ commutes with the image of $\mathfrak{t}^f_M \to \mathfrak{t}^f_{g;M}$ (see \eqref{eq:0tog}). We then have the commutative diagram
\[\begin{tikzcd}[cramped, ampersand replacement=\&]
	\mathfrak{t}^f_{g;M} \oplus \bigoplus_{m\in M} \mathfrak{t}^f_{N_m} \arrow[r, " \eqref{eq:PaCD_action}"]\arrow[d, "\exp(\ad \xi^M)\oplus \id"] \& \mathfrak{t}^f_{g; N} \arrow[d, "\exp(\ad \xi^N)"]\\
	\mathfrak{t}^f_{g;M} \oplus \bigoplus_{m\in M} \mathfrak{t}^f_{N_m} \arrow[r, " \eqref{eq:PaCD_action}"] \& \mathfrak{t}^f_{g; N}
\end{tikzcd}\]
for finite sets $M$, $N_m$ $(m\in M)$ and $N = \coprod_{m\in M}N_m$. Applying the universal enveloping algebra functor to this diagram of Lie algebras, we obtain a diagram of Hopf algebras, implying that the collection $\{\exp(\ad \xi^M): M \mbox{ finite set}\}$ defines an automorphism of $\mathbf{PaCD}^f_g$ as a $\mathbf{PaCD}^f$-module, and therefore an element of
\[
	\Ker\big(\mathbf{GRT}_g(\mathbb{K}) \to \mathbf{GRT}(\mathbb{K})\big).
\]
It is clear that thusly obtained map $\exp(\mathfrak{t}^f_{g;1})\to \mathbf{GRT}_g(\mathbb{K})$ is a group morphism.
\end{proof}

Now we describe a ``change of parenthesisations'' as mentioned in Remark \ref{rem:inductive}. So far, we have used
\[
	(\bar1\bar2) 1\in\mathbf{PaTO}(\{\bar 1,\bar 2,1\})
\]
for the formula in Theorem \ref{thm:inductive}, but we have an equally valid other choice of an element (e.g.\ $\bar 1(\bar 2 1)$) in $\mathbf{PaTO}(\{\bar 1,\bar 2,1\})$. The following explains how to construct a family of scheme morphisms $\mathbf{Ass}_g \to \mathbf{Ass}_{g+1}$ over $\mathbf{Ass}$ by modifying $I_g$, starting from a suitable choice of $p\in \mathbf{PaTO}(\{\bar 1,\bar 2,1\})$.

Let $g\geq 0$, $p\in E^\mathbf{PaTO}_{\{1\}}$, and $\alpha\in E^{\mathbf{PaB}^f_g}_{\{1\}}(p, (\bar 1\bar 2)1)$; see Section \ref{subsec:formula_for_g+1} for the notation. We define $L_\alpha$ as the composition
\begin{align*}
	L_\alpha\colon \mathbf{Ass}_g(\mathbb{K}) &\xrightarrow{\mathrm{ev}_\alpha}  \exp(\mathfrak{t}^f_{g,\mathbf{2}; 1}) \xrightarrow{\mu_{g;1}} \exp(\mathfrak{t}^f_{g+1;1}) \to \mathbf{GRT}_{g+1}(\mathbb{K}),
\end{align*}
where the first map is defined by $\mathrm{ev}_\alpha(Z, Z_g) = Z_g(\alpha)$, and the last map is the one constructed in Proposition \ref{prop:grt}. Then, we obtain a morphism of schemes $I_g[\alpha] \colon \mathbf{Ass}_g \to \mathbf{Ass}_{g+1}$ by twisting $I_g$ by $L_\alpha$, namely such that the map at $\mathbb{K}$-points is defined by
\begin{align*}
	 I_g[\alpha](\mathbb{K}) \colon \mathbf{Ass}_g(\mathbb{K}) &\to \mathbf{Ass}_{g+1}(\mathbb{K})\\
	 (Z, Z_g) &\mapsto (Z, L_\alpha(Z, Z_g) \circ I_g(Z_g)).
\end{align*}
Then, $I_g[\alpha]$ is again a morphism of schemes.
 
We illustrate $I_g[\alpha]$ in the case of $p = \bar 1(\bar 2 1)$ and $\alpha = \Phi^{\bar 1, \bar 2, 1}$. Unpacking the definition, a part of $I_g[\alpha](Z, Z_g)$ reads
\[
	A_{g+1}^{1,2} \mapsto Z'_g\bigg( \braid[0.6]{
		\pp{\bar 1, [\bar 2, [1, 2]]}
		\br{1/1, 2/3, 3/2, 4/4}
		\br{1/1, 2/3, 3/2, 4/4}
		\pp{\bar 1, [\bar 2, [1, 2]]}
	} \bigg)e^{t_{11}/2},
\]
which changes the parenthesisation in Theorem \ref{thm:inductive} from the original $(\bar 1\bar 2)1$ to $p$, and it is similar for other generators. Thus, we call this construction ``a change of parenthesisations''.

In the case of $\varepsilon^\mathbf{PaTO}_{\mathbf{2}, \{1\}}(p) = \bar 2\bar 1$, the image of the evaluation at $\alpha\in \mathbf{PaB}^f_g(p, (\bar 1\bar 2)1)$ is not contained in $\exp(\mathfrak{t}^f_{g,\mathbf{2}; 1}) \subset \exp(\mathfrak{t}^f_{g;\mathbf{2}\sqcup\{1\}})$, so the above construction cannot be applied. Nevertheless, $\exp(\mathfrak{t}^f_{g;\mathbf{2}\sqcup\{1\}})$ acts on $\exp(\mathfrak{t}^f_{g,\mathbf{2}; 1})$ by conjugation.

\[\begin{tikzcd}[cramped]
	\exp(\mathfrak{t}^f_{g,\mathbf{2};1}) \arrow[r,"\mu_{g;1}"]\arrow[d, "r_{\varnothing, \mathbf{2},1}", hook] &\exp(\mathfrak{t}^f_{g+1;1}) \arrow[r]& \mathbf{GRT}_{g+1}(\mathbb{K})\\
	\exp(\mathfrak{t}^f_{g;\mathbf{2}\sqcup \{1\}})&&
\end{tikzcd}\]

\begin{question}
Does there exist a diagonal arrow $\exp(\mathfrak{t}^f_{g;\mathbf{2}\sqcup \{1\}}) \to \mathbf{GRT}_{g+1}(\mathbb{K})$ so that the above diagram commutes? In other words, does the action of $\exp(\mathfrak{t}^f_{g;\mathbf{2}\sqcup \{1\}})$ extend to an operadic automorphism of $\mathfrak{t}^f_{g+1;M}$ for each finite set $M$ along $\mu_{g;M}$?
\end{question}

If the answer is affirmative, we can proceed similarly by replacing the role of $L_\alpha$ with this diagonal arrow. The case of fusion construction (Theorem \ref{thm:fusion}) can be similarly dealt with to the above: use $\mathbf{i}_g$ and $\mathbf{i}_h$ in place of $\mu_{g;-}$.\\

\appendix
\section{The Equivalence of Elliptic Associators and Genus 1 GD Associators}\label{sec:equiv}

In this section, we will show that elliptic associators introduced in \cite{elliptic} and genus $1$ GD associator in \cite{gonzalez} are naturally identified. This claim is based on the last part of Section 4 in \cite{gonzalez}.

\subsection{The Comparison Map}

Let $\mathfrak{t}_{g,n}$ be the quotient of $\mathfrak{t}^f_{g,n}$ by the ideal generated by $t_{ii}$ for $1\leq i\leq n$. In the special case of $g=1$, the opeadic maps $\phi^*$ descend to $\mathfrak{t}_{1,n}$. Next, we recall the Lie algebra $\bar{\mathfrak{t}}_{1,n}$ in \cite{elliptic}.

\begin{definition}
For $n\geq 0$, the Lie algebra $\bar{\mathfrak{t}}_{1,n}$ is generated by
\[
	x_i, y_i \;(1\leq i\leq n)
\]
and the relations are given, for $1\leq i,j,k\leq n$, by
\begin{align*}
	\sum_{1\leq i\leq n} x_i = \sum_{1\leq i\leq n} y_i &= 0,\\
	[x_i, x_j] = [y_i,y_j] &= 0,\\
	t_{ij} := [x_i, y_j] = [x_j, y_i] &\quad (i\neq j),\\
	[x_k, t_{ij}] =[y_k, t_{ij}] = 0&\quad (i, j, k\mbox{ distinct}).
\end{align*}
We have a natural quotient map $q_n\colon \mathfrak{t}_{1,n} \to \bar{\mathfrak{t}}_{1,n}$, which is compatible with operadic maps.
\end{definition}

Now, let us unfold the definition of these two associators in detail.\\

\noindent\textbf{Genus 1 Gonzalez--Drinfeld associators.} (Theorem 3.6 of \cite{gonzalez})

Let $(\varphi, \lambda)\in \exp(\mathfrak{t}_3)\times \mathbb{K}^\times$ be a Drinfeld associator over $\mathbb{K}$:
\begin{itemize}
	\item[(I)] $(\varphi^{1,2,3})^{-1} = \varphi^{3,2,1}$;
	\item[(P)] $\varphi^{1,2,3} \varphi^{1,23,4}\varphi^{2,3,4} = \varphi^{12,3,4}\varphi^{1,2,34}$;
	\item[(H)] $\varphi^{2,3,1}e^{\lambda t_{13}/2}\varphi^{3,1,2}e^{\lambda t_{12}/2}\varphi^{1,2,3}e^{\lambda t_{23}/2} = e^{\lambda (t_{12} + t_{13} + t_{23})/2}$.
\end{itemize}
The relations (H) and (I) also imply
\begin{itemize}
	\item[(H2)] $\varphi^{2,3,1}e^{-\lambda t_{13}/2}\varphi^{3,1,2}e^{-\lambda t_{12}/2}\varphi^{1,2,3}e^{-\lambda t_{23}/2} = e^{-\lambda (t_{12} + t_{13} + t_{23})/2}$.
\end{itemize}
In fact, we have
\begin{align*}
	\mathrm{(H)} &\Leftrightarrow e^{-\lambda t_{23}/2} (\varphi^{1,2,3})^{-1} e^{-\lambda t_{12}/2} (\varphi^{3,1,2})^{-1} e^{-\lambda t_{13}/2} (\varphi^{2,3,1})^{-1} = e^{-\lambda (t_{12} + t_{13} + t_{23})/2}\\
	&\overset{\mathrm{(I)}}{\Leftrightarrow} e^{-\lambda t_{23}/2} \varphi^{3,2,1} e^{-\lambda t_{12}/2} \varphi^{2,1,3} e^{-\lambda t_{13}/2} \varphi^{1,3,2} = e^{-\lambda (t_{12} + t_{13} + t_{23})/2}\\
	&\Leftrightarrow  \varphi^{3,2,1} e^{-\lambda t_{12}/2} \varphi^{2,1,3} e^{-\lambda t_{13}/2} \varphi^{1,3,2} e^{-\lambda t_{23}/2} = e^{-\lambda (t_{12} + t_{13} + t_{23})/2}\\
	&\overset{(2\,3)}{\Leftrightarrow} \varphi^{2,3,1} e^{-\lambda t_{13}/2} \varphi^{3,1,2} e^{-\lambda t_{12}/2} \varphi^{1,2,3} e^{-\lambda t_{23}/2} = e^{-\lambda (t_{12} + t_{13} + t_{23})/2}\\
	&\overset{\mathrm{def}}{\Leftrightarrow} \mathrm{(H2)}
\end{align*}
since $t_{12} + t_{13} + t_{23}$ is central in $\mathfrak{t}_3$.

A genus $1$ GD associator over $\mathbb{K}$ is given as a tuple $(\varphi, \lambda; X, Y)\in \exp(\mathfrak{t}_{1,2}^f)^{\times 2}$ where $(\varphi, \lambda)$ is as above, and
\begin{itemize}
	\item[(R)$_W$] $W^{\varnothing, 1} = 1$;
	\item[(D)$_W$] $W^{(12)3,\varnothing} = \varphi^{1,2,3}W^{1,23}e^{\lambda(t_{12} + t_{13})/2} \cdot (2\,3\,1) \cdot (3\,1\,2)$;
	\item[(E1)] $e^{\lambda t_{12}} = \left( e^{\lambda t_{12}/2}\varphi^{2,1,3}X^{2,13}(\varphi^{2,1,3})^{-1}e^{\lambda t_{12}/2}, \varphi^{1,2,3}Y^{1,23}(\varphi^{1,2,3})^{-1} \right)$;
	\item[(E2)] $e^{\lambda t_{12}} = ((X^{1,2})^{-1}, Y^{1,2})$
\end{itemize}
for $W = X, Y$. We denoted by $\mathbf{Ass}_1(\mathbb{K})$ the set of such $(\varphi, \lambda; X,Y)$; see Section \ref{sec:gda}.

\begin{lemma}\label{lem:norotation}
Under the decomposition
\[
	\mathfrak{t}_{1,2}^f = \mathfrak{t}_{1,2} \oplus \mathbb{K}\{t_{11}, t_{22}\},
\]
the relations $(\mathrm{R})_W$ and $(\mathrm{D})_W$ imply $W \in \exp(\mathfrak{t}_{1,2})$.
\end{lemma}

We will provide a proof at the end of this section.\\

\noindent\textbf{Elliptic associators.} (Section 4.1 of \cite{elliptic})

Let $(\Phi, \mu)\in \exp(\mathfrak{t}_3)\times \mathbb{K}^\times$ be a Drinfeld associator over $\mathbb{K}$ (in another convention):
\begin{itemize}
	\item[(I')] $(\Phi^{1,2,3})^{-1} = \Phi^{3,2,1}$;
	\item[(P')] $\Phi^{2,3,4}\Phi^{1,23,4}\Phi^{1,2,3} = \Phi^{1,2,34}\Phi^{12,3,4}$;
	\item[(H')] $e^{\mu t_{23}/2} \Phi^{1,2,3}e^{\mu t_{12}/2}\Phi^{3,1,2}e^{\mu t_{13}/2}\Phi^{2,3,1} = e^{\mu (t_{12} + t_{13} + t_{23})/2}$.
\end{itemize}
$\varphi$ and $\Phi$ are related by $\Phi = \varphi^{-1}$. An \emph{elliptic associator} over $\mathbb{K}$ is a tuple $(\Phi, \mu; A_+, A_-) \in \exp(\bar{\mathfrak{t}}_{1,2})^{\times 2}$ where $(\Phi,\mu)$ is as above, and
\begin{itemize}
	\item[(25)$_\pm$] $e^{\pm \mu(t_{12} + t_{13})/2} A_\pm^{1,23} \Phi^{1,2,3} \cdot (3\,1\,2)\cdot (2\,3\,1) = 1$;
	\item[(26)] $e^{\mu t_{12}} = \Big( (\Phi^{1,2,3})^{-1} A_-^{1,23} \Phi^{1,2,3}, \, e^{-\mu t_{12}/2} (\Phi^{2,1,3})^{-1} (A^{2,13}_+)^{-1} \Phi^{2,1,3} e^{-\mu t_{12}}\Big)$.
\end{itemize}
We denote by $\mathbf{Ell}(\mathbb{K})$ the set of such $(\Phi, \mu; A_+, A_-)$. As a consequence, we obtain
\begin{itemize}
	\item[(E2')] $e^{\mu t_{12}} = (A_-, A_+)$
\end{itemize}
by Remark 4.2 of \cite{elliptic}.

\begin{lemma}\label{lem:25}
The relation $(25)_-$ is equivalent to
\begin{align}\label{eq:25minus}
	(\Phi^{1,2,3})^{-1} A_-^{1,23} e^{-\mu(t_{12} + t_{13})/2} \cdot (2\,3\,1)\cdot (3\,1\,2) = 1.
\end{align}
\end{lemma}
\begin{proof} We compute
\begin{align*}
	(25)_- &\overset{\mathrm{def}}{\Leftrightarrow}  e^{-\mu(t_{12} + t_{13})/2} A_-^{1,23} \Phi^{1,2,3} \cdot e^{-\mu(t_{13} + t_{23})/2} A_-^{3,12} \Phi^{3,1,2}\cdot e^{-\mu(t_{23} + t_{12})/2} A_-^{2,31} \Phi^{2,3,1} = 1\\
	&\Leftrightarrow  A_-^{1,23} \Phi^{1,2,3} e^{-\mu(t_{13} + t_{23})/2} \cdot A_-^{3,12} \Phi^{3,1,2} e^{-\mu(t_{23} + t_{12})/2} \cdot A_-^{2,31} \Phi^{2,3,1} e^{-\mu(t_{12} + t_{13})/2} = 1\\
	&\Leftrightarrow  A_-^{1,23} e^{-\mu t_{23}/2}e^{-\mu(t_{13} + t_{12})/2}\Phi^{1,2,3} e^{\mu t_{12}/2} \cdot A_-^{3,12} e^{-\mu t_{12}/2}e^{-\mu(t_{32} + t_{31})/2}\Phi^{3,1,2} e^{\mu t_{31}/2}\\
	&\qquad \cdot A_-^{2,31} e^{-\mu t_{31}/2}e^{-\mu(t_{21} + t_{23})/2}\Phi^{2,3,1} e^{\mu t_{23}/2} = 1\\
	&\Leftrightarrow  A_-^{1,32} e^{-\mu(t_{13} + t_{12})/2}\Phi^{1,2,3} \cdot A_-^{3,21} e^{-\mu(t_{32} + t_{31})/2}\Phi^{3,1,2} \cdot A_-^{2,13} e^{-\mu(t_{21} + t_{23})/2}\Phi^{2,3,1} = 1\\
	&\overset{(2\,1)}{\Leftrightarrow} A_-^{2,31} e^{-\mu(t_{23} + t_{12})/2}\Phi^{2,1,3} \cdot A_-^{3,12} e^{-\mu(t_{31} + t_{32})/2}\Phi^{3,2,1} \cdot A_-^{1,23} e^{-\mu(t_{12} + t_{13})/2}\Phi^{1,3,2} = 1\\
	&\Leftrightarrow \Phi^{3,2,1} A_-^{1,23} e^{-\mu(t_{12} + t_{13})/2} \cdot \Phi^{1,3,2} A_-^{2,31} e^{-\mu(t_{23} + t_{12})/2}\cdot \Phi^{2,1,3} A_-^{3,12} e^{-\mu(t_{31} + t_{32})/2} = 1\\
	&\Leftrightarrow \eqref{eq:25minus}.
\end{align*}
This completes the proof.\end{proof}

\begin{theorem}
Let $q_n\colon \mathfrak{t}_{1,n} \to \bar{\mathfrak{t}}_{1,n}$ be the quotient map as above. The map
\begin{align*}
	\Omega\colon \mathbf{Ass}_1(\mathbb{K}) \to \mathbf{Ell}(\mathbb{K}): (\varphi, \lambda; X, Y) \mapsto (\Phi, \mu; A_+, A_-) = (\varphi^{-1}, -\lambda; q_2(X^{-1}), q_2(Y))
\end{align*}
is well-defined.
\end{theorem}
\begin{proof} First of all, we have $X, Y\in \exp(\mathfrak{t}_{1,2}) \subset  \exp(\mathfrak{t}^f_{1,2})$ by Lemma \ref{lem:norotation}, so we can apply $q_2$ to these. Then, the relations (I), (P), (H), (D)$_X$, (E1), (E2) are sent to (I'), (P'), (H'), (25)$_+$, (26), (E2') since $q_n$ is compatible with operadic maps. The relation (R)$_W$ is sent to the tautological $1 = 1$ since $\bar{\mathfrak{t}}_{1,1} = 0$. The only remaining one is (D)$_Y$. By Lemma \ref{lem:25}, the relation $(25)_-$ is equivalent to \eqref{eq:25minus}, which is the image of (D)$_Y$ by $\Omega$. This completes the proof.\end{proof}

\subsection{The Proof of the Equivalence}

\begin{lemma}\label{lem:inj}
The map $\Omega$ is injective.
\end{lemma}
\begin{proof} If $\Omega(\varphi, \lambda; X, Y) = \Omega(\varphi', \lambda'; X', Y')$, we have $\varphi = \varphi'$ and $\lambda= \lambda'$. Furthermore, we necessarily have
\begin{align*}
	X' &= X e^{a_1(x_1+ x_2) + a_2(y_1 + y_2)},\\
	Y' &= Y e^{a_3(x_1+ x_2)+ a_4(y_1 + y_2)}
\end{align*}
for some $a_i\in\mathbb{K}$. Then, (D)$_W$ forces $a_i = 3a_i$ for all $i$. Therefore, we have $a_i = 0$.\end{proof}

Now we prove the surjectivity. Below is a re-statement of Lemma \ref{lem:gonz38} ($=$ Lemma 3.8 of \cite{gonzalez}).

\begin{lemma}\label{lem:17}
Using $\mathrm{(I)}$, $\mathrm{(H)}$ and $\mathrm{(R)}_W$, the relation $\mathrm{(D)}_W$ is equivalent to
\begin{itemize}
	\item[$(\mathrm{D}')_W$] $W^{12,3} = \varphi^{1,2,3}W^{1,23}(\varphi^{1,2,3})^{-1} \cdot e^{\lambda t_{12}/2}\varphi^{2,1,3}W^{2,13}(\varphi^{2,1,3})^{-1}e^{\lambda  t_{12}/2}$.
\end{itemize}
\end{lemma}
\begin{proof}
For the sake of clarity, we present the proof here. Deleting the label $3$ from $(\mathrm{D})_W$ and $(\mathrm{D}')_W$ results in the same relation
\begin{align*}
	W^{12,\varnothing} = W^{1,2}e^{\lambda t_{12}/2} W^{2,1}e^{\lambda t_{12}/2}
\end{align*}
with the help of $\mathrm{(R)}_W$. Applying $(1\,2) \mapsto ((1\,2)\,3)$ yields
\begin{align*}
	W^{(12)3,\varnothing} = W^{12,3}e^{\lambda (t_{13} + t_{23})/2} W^{3,12}e^{\lambda (t_{13} + t_{23})/2}. \tag{$*$}
\end{align*}
Then, we have
\begin{align*}
	&\mathrm{(D)}_W\\
	&\overset{\mathrm{def}}{\Leftrightarrow} W^{(12)3,\varnothing} = \varphi^{1,2,3}W^{1,23}\Big( e^{\lambda(t_{12} + t_{13})/2} \varphi^{2,3,1} \Big) W^{2,31}e^{\lambda(t_{23} + t_{12})/2} \varphi^{3,1,2} W^{3,12}e^{(t_{13} + t_{23})/2}\\
	&\overset{\mathrm{(H2)}}{\Leftrightarrow} W^{(12)3,\varnothing} = \varphi^{1,2,3}W^{1,23}\Big( 
	(\varphi^{1,2,3})^{-1} e^{\lambda t_{12}/2} \varphi^{2,1,3} e^{\lambda t_{13}/2}
	 \Big) W^{2,31}e^{\lambda(t_{23} + t_{12})/2} \varphi^{3,1,2} \Big( W^{3,12}e^{(t_{13} + t_{23})/2} \Big)\\
	 &\overset{\mathrm{(*)}}{\Leftrightarrow} W^{(12)3,\varnothing} = \varphi^{1,2,3}W^{1,23}
	(\varphi^{1,2,3})^{-1} e^{\lambda t_{12}/2} \varphi^{2,1,3} e^{\lambda t_{13}/2}
	W^{2,31}e^{\lambda(t_{23} + t_{12})/2} \varphi^{3,1,2} \Big(e^{-\lambda (t_{13} + t_{23})/2} (W^{12,3})^{-1} W^{(12)3,\varnothing} \Big)\\
	&\Leftrightarrow W^{12,3} = \varphi^{1,2,3}W^{1,23} (\varphi^{1,2,3})^{-1} \cdot e^{\lambda t_{12}/2} \varphi^{2,1,3} e^{\lambda t_{13}/2} W^{2,31} \Big( e^{\lambda(t_{23} + t_{12})/2} \varphi^{3,1,2} e^{-\lambda (t_{13} + t_{23})/2} \Big)\\
	&\overset{\mathrm{(I)}}{\Leftrightarrow} W^{12,3} = \varphi^{1,2,3}W^{1,23} (\varphi^{1,2,3})^{-1} \cdot e^{\lambda t_{12}/2} \varphi^{2,1,3} e^{\lambda t_{13}/2} W^{2,31} \Big( e^{-\lambda t_{13}/2} (\varphi^{2,1,3})^{-1} e^{\lambda t_{12}/2} \Big)\\
	&\Leftrightarrow W^{12,3} = \varphi^{1,2,3}W^{1,23} (\varphi^{1,2,3})^{-1} \cdot e^{\lambda t_{12}/2} \varphi^{2,1,3} W^{2,13}(\varphi^{2,1,3})^{-1} e^{\lambda t_{12}/2}\\
	&\overset{\mathrm{def}}{\Leftrightarrow} (\mathrm{D}')_W.
\end{align*}
This completes the proof.\end{proof}

\begin{lemma}\label{lem:17p}
Using $\mathrm{(I}${\rm '}$)$ and $\mathrm{(H}${\rm '}$)$, the relation $\mathrm{(25)}_\pm$ is equivalent to
\begin{itemize}
	\item[$(17${\rm '}$)_\pm$] $(A_\pm^{12,3})^{\mp 1} = (\Phi^{1,2,3})^{-1} (A_\pm^{1,23})^{\mp 1} \Phi^{1,2,3} \cdot e^{-\mu t_{12}/2} (\Phi^{2,1,3})^{-1} (A_\pm^{2,13})^{\mp 1} \Phi^{2,1,3} e^{-\mu t_{12}/2}$.
\end{itemize}
\end{lemma}
\begin{proof} By Lemma \ref{lem:25}, we have
\begin{align*}
	(25)_\pm &\Leftrightarrow 1 = (\Phi^{1,2,3})^{-1} (A_\pm^{1,23})^{\mp 1} e^{-\mu(t_{12} + t_{13})/2} \cdot (2\,3\,1)\cdot (3\,1\,2).
\end{align*}
Keeping in mind that this is the image of (D)$_W$ by $\Omega$ (where $X$ corresponds to $+$, and $Y$ to $-$), we can repeat the proof of Lemma \ref{lem:17}.\end{proof}

\begin{lemma}
The map of Lie algebras $s_n$ uniquely specified by
\[
	s_n\colon \bar{\mathfrak{t}}_{1,n} \to \mathfrak{t}_{1,n}: x_i,y_i \mapsto x_i, y_i \,(1\leq i < n)
\]
is well-defined, and we have the following (non-canonical) splitting
\[\begin{tikzcd}
	0 \arrow[r]& \mathfrak{z}_n \arrow[r]& \mathfrak{t}_{1,n} \arrow[r, "q_n", yshift = 2pt]& \bar{\mathfrak{t}}_{1,n} \arrow[r]\arrow[l, yshift = -2pt, "s_n"]& 0
\end{tikzcd}\]
for the central extension, where we put $\mathfrak{z}_n = \mathbb{K}\Big\{ \sum_{1\leq i\leq n} x_i, \sum_{1\leq i\leq n} y_i\Big\}$. Therefore, we have $\mathfrak{t}_{1,n} \cong \bar{\mathfrak{t}}_{1,n} \oplus \mathfrak{z}_n$ as Lie algebras.
\end{lemma}

\begin{proof}
Since $\mathfrak{z}_n$ is central and concentrated in degree $1$, any section of $q_n$ in degree $1$ defines a Lie algebra morphism.
\end{proof}

For $m,n\geq 0$ and a set map $\phi\colon \{1,\dotsc, m\} \to \{1,\dotsc, n\}$, we denote the associated operadic map by
\[
	\phi^* \colon \bar{\mathfrak{t}}_{1,n} \to \bar{\mathfrak{t}}_{1,m}.
\]

\begin{lemma}\label{lem:snoperadic}
Suppose $\phi(m) = n$. Then,
\begin{enumerate}[(1)]
	\item $\phi^*\circ s_n = s_m\circ \phi^*$ as Lie algebra morphisms $\bar{\mathfrak{t}}_{1,n} \to \mathfrak{t}_{1,m}$;
	\item $s_n$ is equivariant under the action of $S_{n-1}$ on $\{1,\dotsc, n-1\}$.
\end{enumerate}
\end{lemma}
\begin{proof} (1) It is enough to check on the generators. For $1\leq i<n$, we have
\[
	\phi^*\circ s_n(x_i) = \phi^*(x_i) = \sum_{j\in \phi^{-1}(i)} x_j = \sum_{j\in \phi^{-1}(i)} s_m(x_j) = s_m\circ \phi^*(x_i)
\]
since $j$ cannot be $m$ by the assumption $\phi(m) = n$ and $i\neq n$. The same applies to $y_i$. (2) can also be verified on the generators.\end{proof}

\begin{remark}
The map $s_n$ is \emph{not} $S_n$-equivariant.
\end{remark}

\begin{theorem}
Let $s_n$ be as above. The map
\begin{align*}
	\Psi\colon \mathbf{Ell}(\mathbb{K}) \to \mathbf{Ass}_1(\mathbb{K}): (\Phi, \mu; A_+, A_-) \mapsto (\varphi, \lambda; X, Y)  = (\Phi^{-1}, -\mu; s_2(A_+^{-1}), s_2(A_-))
\end{align*}
is well-defined.
\end{theorem}
\begin{proof}
First of all, notice that the relations (17')$_\pm$ and (26) only involve operadic maps of the form $\phi^*$ with $\phi(m) = n$. Then, by Lemma \ref{lem:snoperadic}, $\Psi$ sends the relations (I'), (P'), (H'), (17')$_\pm$, (26), (E2') to (I), (P), (H), $(\mathrm{D}')_W$, (E1), (E2). The relation (R)$_W$ is automatically satisfied since we have $s_2(u)^{\varnothing, 1} = 0$ for any $u\in\bar{\mathfrak{t}}_{1,2}$. By Lemmata \ref{lem:17} and \ref{lem:17p}, it follows that the image of $\Psi$ is in $\mathbf{Ass}_1(\mathbb{K})$.
\end{proof}

\begin{corollary}
The map $\Omega$ is bijective.
\end{corollary}
\begin{proof} It is readily seen that $\Omega\circ\Psi = \id$, showing that $\Omega$ is surjective. Combining with Lemma \ref{lem:inj}, the map $\Omega$ is indeed bijective.\end{proof}

\noindent\textbf{Proof of Lemma \ref{lem:norotation}.} This follows from the result of \cite{toyo}, but we provide a condensed version of the calculation, which has been omitted there. Using (R)$_W$, we have
\[
	W \in \exp(\Ker(\mathfrak{t}^f_{1,2} \to \mathfrak{t}^f_{1,1})) = \exp(L(x_1, y_1)\oplus \mathbb{K}t_{11}).
\]
Write $W = \exp(st_{11} + ax_1 + by_1 + c[x_1, y_1] + d[x_1, [x_1, y_1]] + e[y_1, [y_1, x_1]] + (\mbox{deg.} \geq 4))$. We substitute this into
\begin{align*}
	W^{12,\varnothing} = W^{1,2}e^{\lambda t_{12}/2} W^{2,1}e^{\lambda t_{12}/2}.
\end{align*}
First of all, we compute
\begin{align*}
	 W^{1,2}e^{\lambda t_{12}/2} &= \exp\Big(st_{11} + ax_1 + by_1 + c[x_1, y_1] + d[x_1, [x_1, y_1]] + e[y_1, [y_1, x_1]] \\
	 &\qquad +\frac12 \lambda t_{12} + \frac14 [ax_1 + by_1, \lambda t_{12}] + (\mbox{deg.} \geq 4)\Big)
\end{align*}
so that
\begin{align*}
	&W^{1,2}e^{\lambda t_{12}/2} W^{2,1}e^{\lambda t_{12}/2}\\
	&= \exp\Big(st_{11} + ax_1 + by_1 + c[x_1, y_1] + d[x_1, [x_1, y_1]] + e[y_1, [y_1, x_1]] +\frac12 \lambda t_{12} + \frac14 [ax_1 + by_1, \lambda t_{12}]\\
	&\qquad + st_{22} + ax_2 + by_2 + c[x_2, y_2] + d[x_2, [x_2, y_2]] + e[y_2, [y_2, x_2]] +\frac12 \lambda t_{12} + \frac14 [ax_2 + by_2, \lambda t_{12}]\\
	&\qquad + \frac12 \Big[ax_1 + by_1 + c[x_1, y_1] +\frac12 \lambda t_{12}] , ax_2 + by_2 + c[x_2, y_2] +\frac12 \lambda t_{12} \Big]\\
	&\qquad \frac1{12} [ax_1 + by_1, [ax_1 + by_1, ax_2 + by_2]] + \frac1{12}[ax_2 + by_2, [ax_2 + by_2, ax_1 + by_1]] + (\mbox{deg.} \geq 4)\Big)\\
	&= \exp\Big(st_{11} + ax_1 + by_1 + c[x_1, y_1] + d[x_1, [x_1, y_1]] + e[y_1, [y_1, x_1]] + \lambda t_{12} \\
	&\qquad + st_{22} + ax_2 + by_2 + c[x_2, y_2] + d[x_2, [x_2, y_2]] + e[y_2, [y_2, x_2]]\\	&\qquad + \frac12 (a(\lambda - 2c) [x_1, t_{12}] + b(\lambda - 2c) [y_1, t_{12}]) + (\mbox{deg.} \geq 4)\Big).
\end{align*}
On the other hand, we have
\begin{align*}
	W^{12,\varnothing} &= \exp\Big(s(t_{11} + t_{22} + 2t_{12}) + a(x_1 + x_2) + b(y_1 + y_2) + c[x_1 +x_2, y_1 + y_2]\\
	&\qquad + d[x_1 + x_2, [x_1 + x_2, y_1 + y_2]] + e[y_1 + y_2, [y_1 +y_2, x_1 + x_2]] + (\mbox{deg.} \geq 4)\Big)\\
	&= \exp\Big(s(t_{11} + t_{22} + 2t_{12}) + a(x_1 + x_2) + b(y_1 + y_2) + c([x_1, y_1] + 2t_{12} + [x_2, y_2])\\
	&\qquad + d ([x_1, [x_1, y_1]] + [x_2, [x_2, y_2]]) + e([y_1, [y_1, x_1]] + [y_2, [y_2, x_2]]) + (\mbox{deg.} \geq 4)\Big).
\end{align*}
Therefore, we have
\begin{align*}
	&\exp\Big(\lambda t_{12} + \frac12 (a(\lambda - 2c) [x_1, t_{12}] + b(\lambda - 2c) [y_1, t_{12}]) + (\mbox{deg.} \geq 4)\Big)\\
	&= \exp\Big(2st_{12} + 2ct_{12} + (\mbox{deg.} \geq 4)\Big),
\end{align*}
which implies
\begin{align*}
	\lambda  &= 2s+ 2c,\\
	a(\lambda- 2c) &= 0,\\
	b(\lambda - 2c) &= 0.
\end{align*}
We have $a\neq 0$ or $b \neq 0$, since $a = b = 0$ contradicts to (E2). This implies $\lambda  = 2c$ and therefore $s = 0$.\\

\section{Delayed Proofs}\label{sec:dproofs}

\subsection{Proof of Theorem \ref{thm:exact}}

If $I = \varnothing$, the map $r_{\varnothing, I, M}$ is the identity, and $ \mathfrak{t}^f_{g;I} = 0$ so we have nothing to prove. Now we suppose $I\neq\varnothing$ and fix an element $*\in I$.

\begin{lemdef}
We define the action of $\mathfrak{t}^f_{g;I}$ on $\mathfrak{t}^f_{g,I;M}$ associated with $*\in I$ by the table below, where the value in the $z$-row and the $w$-column computes $\ad_z \!w$.\\

\SetTblrInner{rowsep=0pt}
\centerline{
\begin{tabular}{|c||c|c|c|c|c|}\hline
	& $t_{mn}$ & $z_m^*$ & $z_m^k$ & $w_m$ \\\hhline{|=#=|=|=|=|}
	$t_{ij}$ & $0$ & $0$ & $(\delta_{ik} - \delta_{jk}) [z_m^i, z_m^j]$ & $0$ \\\hline
	$t_{i*}$ & $0$ & $0$ & $[z_m^i, z_m^k + \delta_{ik}(z_m^* + t_{M|m})]$ & $[z_m^i, w_m]$ \\\hline
	$t_{**}$ & $0$ & $0$ & $2[z_m^* + t_{M|m}, z_m^k]$ & $2[z_m^* + t_{M|m}, w_m]$ \\\hline
	$v_i$ & $0$ & $0$ & $\delta_{ik}[z_m^i, v_m]$ & $\langle v, w\rangle z_m^i$ \\\hline
	$v_*$ & $0$ & $0$ & $[v_m, z_m^k]$ & $[v_m, w_m] + \langle v, w\rangle (z_m^* + t_{M|m})$ \\\hline
\end{tabular}}\ \\
Here, $i,j,k \in I\setminus\{*\}$, $m,n \in M$ and $v, w\in V_g$. Here, we set $t_{M|m} = \sum_{r\in M\setminus\{m\}} t_{rm}$ for $m\in M$.
\end{lemdef}
\begin{proof} This is straightforward (but very tedious).\end{proof}

\noindent\textbf{Proof of Theorem \ref{thm:exact}.} Let $c\colon \mathfrak{t}^f_{g;I} \to  \mathfrak{t}^f_{g;I\sqcup M}$ be the operadic map replacing corresponding to $I\sqcup M \to I$ given by the disjoint union of $\id\colon I\setminus\{*\} \to  I\setminus\{*\}$ and $M\sqcup \{*\} \to \{*\}$. Then, the map
\[
	F = r_{\varnothing,I,M} + c\colon \mathfrak{t}^f_{g,I;M}\rtimes \mathfrak{t}^f_{g;I} \to \mathfrak{t}^f_{g;I\sqcup M}
\]
is well-defined since the action above is the one read off from $c$. The inverse map can be constructed as follows:
\begin{align*}
	 G\colon \mathfrak{t}^f_{g;I\sqcup M} &\to \mathfrak{t}^f_{g,I;M}\rtimes \mathfrak{t}^f_{g;I}
\end{align*}
\centerline{
\begin{tabular}{ccc}
	$t_{ij} \mapsto (0, t_{ij})$ & $t_{i*} \mapsto (-z^i_M, t_{i*})$ & $t_{**} \mapsto (-2 z^*_M - t_{MM}, t_{**})$\\
	$t_{im} \mapsto (z^i_m, 0)$ & $t_{*m} \mapsto (z^*_m, 0)$ & $t_{mn} \mapsto (t_{mn}, 0)$\\
	$v_i \mapsto (0, v_i)$ & $v_* \mapsto (- v_M, v_*)$ & $v_m \mapsto (v_m, 0)$\\
\end{tabular}}\ \\

\noindent where $i,j\in I\setminus\{*\}$, $m\in M$ and $v\in V_g$. The subscript $M$ is the shorthand for the sum over $m\in M$. This is also well-defined, and we can check that $F$ and $G$ are mutually inverse. For the calculation in the special case of $\# M = 1$, see \cite{toyo}. This completes the proof of Theorem \ref{thm:exact}.\qed

\subsection{Proof of Lemma \ref{lemdef:gplus1}}

Without loss of generality, we take $M$ to be $\{1,\dotsc, n\}$ for $n\geq 0$.\\[-5pt]

\noindent\textbf{Notation.} For $a_1,\dotsc,a_k,b\in\mathfrak{t}^f_{g;n}$ with $a_1,\ldots,a_k$ pairwise commuting and $f(t_1,\dotsc, t_k)\in\mathbb{K}[[t_1,\ldots,t_k]]$, set
\[
	f(a_1,\ldots,a_k)(b):=f(\ad a_1,\ldots,\ad a_k)(b).
\]

Let $1\leq i\neq j\leq n$ and $1\leq a\leq g$.

\begin{lemma}\label{lem:tij}
For $f(u,v) \in \mathbb{K}[[u,v]]$, we have
\[
	f(x_i^a,x_j^a)(t_{ij}) = f(x_i^a,-x_i^a)(t_{ij}).
\]
\end{lemma}
\begin{proof}
This follows from $[x_i^a + x_j^a, t_{ij}] = 0$ and $[x_i^a,x_j^a]=0$.
\end{proof}

\begin{lemma}\label{lem:lem3}
For $f(t) \in\mathbb{K}[[t]]$, we have 
\[
	f(x_i^a)(y_i^a)+f(x_j^a)(y_j^a)=f(x_i^a+x_j^a)(y_i^a+y_j^a)+g(x_i^a)(t_{ij}) 
\]
in $\mathfrak{t}^f_{g;n}$, where we set $g(t) = \frac{f(t)-f(-t)}{-t}$.   
\end{lemma}

\begin{proof}
We have
\begin{align*}
	&f(x_i^a+x_j^a)(y_i^a+y_j^a)-[f(x_i^a)(y_i^a)+f(x_j^a)(y_j^a)]\\
	&= [f(x_i^a+x_j^a)-f(x_i^a)](y_i^a)+[f(x_i^a+x_j^a)-f(x_j^a)](y_j^a)
    \\
	&= \frac{f(x_i^a+x_j^a)-f(x_i^a)}{x_j^a}[x_j^a,y_i^a] + \frac{f(x_i^a+x_j^a)-f(x_j^a)}{x_i^a}[x_i^a,y_j^a]\\
	&= \frac{f(x_i^a+x_j^a)-f(x_i^a)}{x_j^a}(t_{ij}) + \frac{f(x_i^a+x_j^a)-f(x_j^a)}{x_i^a}(t_{ij})\\
	&= \bigg( \frac{f(x_i^a+x_j^a)-f(x_i^a)}{x_j^a} + \frac{f(x_i^a+x_j^a)-f(x_j^a)}{x_i^a} \bigg)(t_{ij})\\
	&= \frac{f(-x_i^a)-f(x_i^a)}{-x_i^a}(t_{ij}), 
\end{align*}
where the third equality follows from $[x_i^a,y_j^a]=[x_j^a,y_i^a]=t_{ij}$, and the last equality from Lemma \ref{lem:tij}.
\end{proof}

We use the Sweedler-type notation $f(u,v) = f'(u)f''(v)$ for $f(u,v)\in\mathbb{K}[[u,v]]$.
\begin{lemma}\label{lem:abc}
For $a(u,v)\in\mathbb{K}[[u,v]]$, we have
\[
	[a'(x^a_i)(y^a_i),a''(x^a_i)(t_{ij})]+[b'(x^a_j)(y^a_j),b''(x^a_i)(t_{ij})]+[c'(x^a_i)(t_{ij}),c''(x^a_i)(t_{ij})]=0,
\]
where $b(u,v)=a(u,v-u)$ and $c(u,v)= \frac{a(u,v)-a(-u,u+v)}{u}$.
\end{lemma}

\begin{proof}
Firstly, for any $f(u,v) \in \mathbb{K}[[u,v]]$, we have
\begin{align*}
	f(x^a_i,x^a_j)(y^a_i+y^a_j) &=f(x^a_i,x^a_j)(y^a_i)+f(x^a_i,x^a_j)(y^a_j)\\
	&= f(x^a_i,0)(y^a_i)+f(0,x^a_j)(y^a_j) + (f(x^a_i,x^a_j)-f(x^a_i,0))(y^a_i) + (f(x^a_i,x^a_j)-f(0,x^a_j))(y^a_j)\\
	&= f(x^a_i,0)(y^a_i)+f(0,x^a_j)(y^a_j) + \bigg( \frac{f(x^a_i,x^a_j)-f(x^a_i,0)}{x^a_j} + \frac{f(x^a_i,x^a_j)-f(0,x^a_j)}{x^a_i} \bigg)(t_{ij})\\
	&= f(x^a_i,0)(y^a_i)+f(0,x^a_j)(y^a_j) + \bigg( \frac{f(x^a_i,-x^a_i)-f(x^a_i,0)}{-x^a_i} + \frac{f(x^a_i,-x^a_i)-f(0,-x^a_i)}{x^a_i}\bigg)(t_{ij})\\
	&= f(x^a_i,0)(y^a_i) + f(0,x^a_j)(y^a_j) + \frac{f(x^a_i,0)-f(0,-x^a_i)}{x^a_i}(t_{ij})
\end{align*}
where the fourth equality follows from Lemma \ref{lem:tij}. 

We use another Sweedler-type notation:
\[
	f(u + u',v + v') = f^1(u,v)f^2(u',v') \in \mathbb{K}[[u,v,u',v']].
\]
Applying $f(x^a_i,x^a_j)$ to $0 = [y^a_i+y^a_j,t_{ij}]$ yields
\begin{align*}
	0 &= [f^1(x^a_i,x^a_j)(y^a_i+y^a_j),f^2(x^a_i,x^a_j)(t_{ij})]\\
	&= \bigg[f^1(x^a_i,0)(y^a_i) + f^1(0,x^a_j)(y^a_j) + \frac{f^1(x^a_i,0)-f^1(0,-x^a_i)}{x^a_i}(t_{ij}),f^2(x^a_i,-x^a_i)(t_{ij}) \bigg]
\end{align*}
by the above computation.

Now we substitute $f(u,v) = a(u + v,-v)$ and rewrite this term-by-term.
\begin{itemize}
	\item We have
	\[
		a(u,v) = f(u + v, -v) = f^1(u,0)f^2(v,-v),
	\]
	and therefore $a'(u) = f^1(u,0)$ and $a''(v) = f^2(v,-v)$. The first term reads
	\[
		[f^1(x^a_i,0)(y^a_i),f^2(x^a_i,-x^a_i)(t_{ij})]=[a'(x^a_i)(y_i),a''(x^a_i)(t_{ij})].
	\]
	\item We have $b(u,v) = a(u, v - u) = f(v, u-v) = f^1(0,u)f^2(v,-v)$ so that the second term reads
	\[
		[f^1(0,x^a_j)(y^a_j),f^2(x^a_i,-x^a_i)(t_{ij})]=[b'(x^a_j)(y^a_j),b''(x^a_i)(t_{ij})].
	\]
	\item We have
	\[
		c(u,v) = \frac{a(u,v)-a(-u,u+v)}{u} = \frac{f(u + v,-v) - f(v, -u-v)}{u} = \frac{f^1(u,0)-f^1(0,-u)}{u}f^2(v,-v)
	\]
	so that the third term reads
	\[
		\bigg[\frac{f^1(x^a_i,0)-f^1(0,-x^a_i)}{x^a_i}(t_{ij}),f^2(x^a_i,-x^a_i)(t_{ij}) \bigg] = [c'(x^a_i)(t_{ij}),c''(x^a_i)(t_{ij})].
	\]
\end{itemize}
This shows
\[
	[a'(x^a_i)(y^a_i),a''(x^a_i)(t_{ij})]+[b'(x^a_j)(y^a_j),b''(x^a_i)(t_{ij})]+[c'(x^a_i)(t_{ij}),c''(x^a_i)(t_{ij})]=0
\]
as claimed.
\end{proof}

\begin{lemma}\label{lem:fghk}
For $f(u,v)\in\mathbb{K}[[u,v]]$, we have 
\[
	[f'(x^a_i)(y^a_i),f''(x^a_j)(y^a_j)]+[g'(x^a_i)(t_{ij}),g''(x^a_j)(y^a_j)]+[h'(x^a_i)(y^a_i),h''(x^a_i)(t_{ij})]+[k'(x^a_i)(t_{ij}),k''(x^a_i)(t_{ij})]=0 
\]
where 
\begin{align*}
g(u,v) &:= \frac{f(u,v-u)-f(u,v)}{-u},\quad h(u,v):= \frac{f(u+v,-v)-f(u,-v)}{v},\mbox{ and}\\
k(u,v) &:= \frac{f(u+v,-u-v)-f(u,-u-v)-f(u+v,-v)+f(u,-v)}{-uv}. 
\end{align*}
\end{lemma}
\begin{proof}
We have 
\begin{align*}
f(x^a_i,x^a_j)(y_i^a) &= f(x^a_i,0)(y^a_i) + \frac{f(x^a_i,x^a_j)-f(x^a_i,0)}{x^a_j}(t_{ij}) = f(x_i^a,0)(y^a_i) + \frac{f(x^a_i,-x^a_i)-f(x^a_i,0)}{-x^a_i}(t_{ij}),\\
f(x^a_i,x^a_j)(y_j^a) &= f(0,x^a_j)(y^a_j) + \frac{f(x^a_i,x^a_j)-f(0,x^a_j)}{x^a_i}(t_{ij}) = f(0,x^a_j)(y^a_j) + {f(x^a_i,-x^a_i)-f(0,-x^a_i)}{x^a_i}(t_{ij})
\end{align*}
using Lemma \ref{lem:tij}.

Applying $f(x^a_i,x^a_j)$ to $0 = [y^a_i,y^a_j]$, we obtain
\begin{align*}
	0 &= [f^1(x^a_i,x^a_j)(y^a_i),f^2(x^a_i,x^a_j)(y^a_j)]\\
	&= \bigg[ f^1(x^a_i,0)(y^a_i) + \frac{f^1(x^a_i,-x^a_i)-f^1(x^a_i,0)}{-x^a_i}(t_{ij}), f^2(0,x^a_j)(y^a_j) + \frac{f^2(x^a_i,-x^a_i)-f^2(0,-x^a_i)}{x^a_i}(t_{ij})\bigg].
\end{align*}
Now we have
\begin{align*}
	f^1(u,0)f^2(0,v) = f(u,v),\\
	\frac{f^1(u,-u)-f^1(u,0)}{-u}f^2(0,v) &= \frac{f(u,v-u)-f(u,v)}{-u} = g(u,v),\\
	f^1(u,0) \frac{f^2(v,-v)-f^2(0,-v)}{v} &= \frac{f(u+v,-v)-f(u,-v)}{v} = h(u,v),\\
	\frac{f^1(u,-u)-f^1(u,0)}{-u}\frac{f^2(v,-v)-f^2(0,-v)}{v} &= \frac{f(u+v,-u-v)-f(u,-u-v)-f(u+v,-v)+f(u,-v)}{-uv}\\
	&= k(u,v),
\end{align*}
which yields
\[
	[f'(x^a_i)(y^a_i),f''(x^a_j)(y^a_j)]+[g'(x^a_i)(t_{ij}),g''(x^a_j)(y^a_j)]+[h'(x^a_i)(y^a_i),h''(x^a_i)(t_{ij})]+[k'(x^a_i)(t_{ij}),k''(x^a_i)(t_{ij})] = 0
\]
as claimed.
\end{proof}

\begin{lemma}\label{lem:flm}
Let $f(u,v)\in\mathbb{K}[[u,v]]$, and $g(u,v),h(u,v),k(u,v)$ as above. We have
\[
	[f'(x^a_i)(y^a_i),f''(x^a_j)(y^a_j)] + [l'(x^a_j)(y^a_j),l''(x^a_i)(t_{ij})]
 + [n'(x^a_i)(t_{ij}),n''(x^a_i)(t_{ij})] = 0
\]
where 
\begin{align*}
	l(x,y) &:= -g(y,x) - h(x,y-x) = \frac{f(y,x-y)-f(y,x)}{y} - \frac{f(y,x-y)-f(x,x-y)}{y-x},\mbox{ and}\\
	n(x,y) &:= \frac{f(x,-x-y)y - f(-x,-x-y)y - f(y,-x-y)x + f(-y,-x-y)x}{2xy(x+y)}. 
\end{align*}
\end{lemma}

\begin{proof}
Combining Lemmata \ref{lem:abc} and \ref{lem:fghk} with $a(u,v) = h(u,v)$, we get
\begin{align*}
	&[f'(x^a_i)(y^a_i),f''(x^a_j)(y^a_j)]+[g'(x^a_i)(t_{ij}),g''(x^a_j)(y^a_j)]+[k'(x^a_i)(t_{ij}),k''(x^a_i)(t_{ij})]\\
	&= [b'(x^a_j)(y^a_j),b''(x^a_i)(t_{ij})]+[c'(x^a_i)(t_{ij}),c''(x^a_i)(t_{ij})],
\end{align*}
which is equivalent to
\[
	[f'(x^a_i)(y^a_i),f''(x^a_j)(y^a_j)]+[l'(x^a_j)(y^a_j),l''(x^a_i)(t_{ij})]+[m'(x^a_i)(t_{ij}),m''(x^a_i)(t_{ij})] = 0
\]
by putting
\begin{align*}
	m(x,y) &:= k(x,y) - c(x,y)\\
	&= \frac{f(x+y,-x-y)-f(x,-x-y)-f(x+y,-y)+f(x,-y)}{-xy} - \frac{h(x,y)-h(-x,x+y)}{x}\\
	&= \frac{f(x+y,-x-y)-f(x,-x-y)-f(x+y,-y)+f(x,-y)}{-xy}\\
	&\qquad - \frac1x \bigg(\frac{f(x+y,-y)-f(x,-y)}{y} - \frac{f(y,-x-y)-f(-x,-x-y)}{x+y}\bigg)\\
	&= \frac{-f(x+y,-x-y)(x+y)+f(x,-x-y)(x+y)+f(y,-x-y)y-f(-x,-x-y)y}{xy(x+y)}.
\end{align*}
Now we have
\begin{align*}
	2n(x,y) &= \frac{f(x,-x-y)y-f(-x,-x-y)y
	-f(y,-x-y)x + f(-y,-x-y)x}{xy(x+y)}\\
	&= \frac{1}{xy(x+y)} \bigg(f(x,-x-y)(x+y)+f(y,-x-y)y-f(-x,-x-y)y\\
	&\hspace{70pt} -f(y,-x-y)(x+y)-f(x,-x-y)x + f(-y,-x-y)x \bigg)\\
	&= m(x,y) - m(y,x). 
\end{align*}
This implies
\[
	[f'(x^a_i)(y^a_i),f''(x^a_j)(y^a_j)]+[l'(x^a_j)(y^a_j),l''(x^a_i)(t_{ij})]+[n'(x^a_i)(t_{ij}),n''(x^a_i)(t_{ij})] = 0
\]
as claimed.
\end{proof}

\begin{lemma}\label{lem:b6}
Putting $\phi(x)= \frac{x}{1-e^x}$, we have 
\begin{enumerate}[(1)]
	\item $[\phi(x_i^a)(y_i^a) + t_{ij}, \phi(x_j^a)(y_j^a)] = 0$ and
	\item $[\phi(x_i^a)(y_i^a), -\phi(-x_j^a)(y_j^a)] = 0$.
\end{enumerate}
\end{lemma}

\begin{proof}
(1) We set $f(x,y)=\phi(x)\phi(y)$. Then, $l(x,y)$ and $n(x,y)$ above are computed as 
\begin{align*}
	l(x,y) &= - \frac{\phi(x-y)\phi(y)-\phi(x)\phi(y)}{-y} - \frac{\phi(x-y)\phi(y)-\phi(x-y)\phi(x)}{y-x}\\
	&= \frac{\phi(x)\phi(y)\phi(x-y)}{xy(y-x)} \bigg(\frac{x(y-x)}{\phi(x)} - \frac{x(y-x)}{\phi(x-y)} - \frac{xy}{\phi(x)} + \frac{xy}{\phi(y)}\bigg)\\
	&= \frac{\phi(x)\phi(y)\phi(x-y)}{xy(y-x)} \Big((y-x)(1-e^x)+x(1-e^{x-y})-y(1-e^x)+x(1-e^y)\Big)\\
	&= \frac{\phi(x)\phi(y)\phi(x-y)}{xy(y-x)} x(1-e^y)(1-e^{x-y})\\
	&= -\phi(x),
\end{align*}
and
\begin{align*}
	2n(x,y)xy(x+y) &= \Big( \phi(x)(x+y)+\phi(y)y-\phi(-x)y -\phi(y)(x+y)-\phi(x)x+\phi(-y)x \Big) \phi(-x-y)\\
	&= \Big( \phi(x)y-\phi(-x)y -\phi(y)x+\phi(-y)x \Big) \phi(-x-y)\\
	&= 0
\end{align*}
since $\phi(x)-\phi(-x)= \frac{x}{1-e^x} - \frac{-x}{1-e^{-x}}=x$. By Lemma \ref{lem:flm}, we have
\[
	[\phi(x^a_i)(y^a_i), \phi(x^a_j)(y^a_j)] + [-\phi(x^a_j)(y^a_j), t_{ij}] = 0
\]
as claimed.

\noindent (2) Set $f(x,y)=\phi(x)\phi(-y)$, then 
\begin{align*}
	l(x,y) &= \frac {f(y,x-y)-f(y,x)}{y} - \frac{f(y,x-y)-f(x,x-y)}{y-x}\\
	&= \frac{-xf(y,x-y)-(y-x)f(y,x)+yf(x,x-y)}{y(y-x)}\\
	&= \frac{-x\phi(y)\phi(y-x)-(y-x)\phi(y)\phi(-x)+y\phi(x)\phi(y-x)}{y(y-x)}\\
	&= \frac{\phi(x)\phi(y)\phi(y-x)}{y(y-x)} \bigg(\!-\frac{x}{\phi(x)} + \frac{y}{\phi(y)} - \frac{(y-x)\phi(-x)}{\phi(y-x)\phi(x)} \bigg)\\
	&= 0.
\end{align*}
Also, we have
\begin{align*}
	n(x,y) &= \frac{f(x,-x-y)y - f(-x,-x-y)y -f(y,-x-y)x + f(-y,-x-y)x}{2xy(x+y)}\\
	&= \frac1{2xy(x+y)} \Big(\phi(x)\phi(x+y)y-\phi(-x)\phi(x+y)y -\phi(y)\phi(x+y)x+\phi(-y)\phi(x+y)x \Big)\\
	&= \frac{\phi(x+y)}{2xy(x+y)} \Big( \phi(x)y-\phi(-x)y -\phi(y)x+\phi(-y)x \Big)\\
	&= 0
\end{align*}
since $\phi(x)-\phi(-x)=x$. 
By Lemma \ref{lem:flm}, we have
\[
	[\phi(x^a_i)(y^a_i), -\phi(-x^a_j)(y^a_j)] = 0
\]
as claimed.
\end{proof}
 
\noindent\textbf{Proof of Lemma-Definition \ref{lemdef:gplus1}.} (1) We check that the relations
\begin{align*}
&\begin{aligned}
	&t_{mn} = t_{nm},\\
	&[t_{mn}, t_{pq}] = 0& &\mbox{if } \{m,n\}\cap\{p,q\}=\varnothing,\\
	&[t_{mn}, z_p^i] = 0& &\mbox{if } \{m,n\}\cap\{p\}=\varnothing,\\
	&[z_p^i, z_q^j] = 0& &\mbox{if } p\neq q\mbox{ and } i\neq j,\\
	&[t_{mn},t_{mp} + t_{np}] =  0,\\
	&[t_{mn}, z_m^i + z_n^i] =  0,\\
	&[z_m^i, z_n^i + t_{mn}] =  0,\\
	&[v_m, w_n] = \langle v,w\rangle t_{mn}& &\mbox{if } m\neq n,\\
	&[v_p, t_{mn}] = 0& &\mbox{if } \{m,n\}\cap\{p\}=\varnothing,\\
	&[v_p, z_m^i] = 0& &\mbox{if } m\neq p,\\
	&[v_m + v_n, t_{mn}] = 0,
\end{aligned}\\
&\sum_{1\leq a\leq g} [x_m^a, y_m^a] + \sum_{k\in I} z_m^k + \sum_{r\in M\setminus\{m\}} t_{rm}= (g-1) t_{mm},
\end{align*}
in $\mathfrak{t}^f_{g,\mathbf{2};M}$ are preserved by $\mu_{g;M}$. Here, $m,n,p,q\in M$ and $i\in I = \{\bar 1, \bar 2\}$.

By the definition of $\mu_{g;M}$, the relations not involving the generators $z_n^i$ are clearly preserved, so we only check the ones containing them.
\begin{itemize}
	\item $[t_{mn}, z_p^i] = 0$: For $i = \bar 1$, we have
	\[
		[t_{mn}, \phi(x_p^{g+1})(y_p^{g+1}) - \frac{t_{pp}}2] = 0
	\]
	since $[t_{mn}, v_p] = 0$ in $\mathfrak{t}^f_{g+1; M}$ by $\{m,n\}\cap \{p\} = \varnothing$. It is similar for $i = \bar 2$.
	\item $[z_p^i, z_q^j] = 0$: If $m = n$, $t_{mn}$ is central and the relation is trivially preserved. We may assume $m\neq n$ and $i=\bar 1$ and $j = \bar 2$, in which case, we have
	\[
		[ \phi(x_p^{g+1})(y_p^{g+1}), -\phi(-x_q^{g+1})(y_q^{g+1})] = 0
	\]
	by Lemma \ref{lem:b6} (2).
	\item $[t_{mn}, z_m^i + z_n^i] = 0$: By the same reason, we may assume $m\neq n$. For $i = \bar 1$, we have
	\begin{align*}
		[t_{mn}, \phi(x_m^{g+1})(y_m^{g+1}) +\phi(x_n^{g+1})(y_n^{g+1})]
		&= [ t_{mn},  \phi(x_m^{g+1} + x_n^{g+1})(y_m^{g+1} + y_n^{g+1}) - t_{mn}] = 0
	\end{align*}
	by Lemma \ref{lem:lem3} and the relation $[t_{mn}, v_m+ v_n] = 0$. It is similar for $i =\bar 2$.
	\item $[z_m^i, z_n^i + t_{mn}] = 0$: For $i = \bar 1$, we have 
	\[
		[\phi(x_m^{g+1})(y_m^{g+1}), \phi(x_n^{g+1})(y_n^{g+1}) +t_{mn}] = 0
	\]
	by Lemma \ref{lem:b6} (1). For $i = \bar 2$, applying the automorphism on $\mathfrak{t}^f_{g+1; M}$ given by
	\[
		v_m \mapsto -v_m,\quad t_{mn} \mapsto t_{mn}
	\]
	yields
	\[
		[-\phi(-x_m^{g+1})(y_m^{g+1}), -\phi(-x_n^{g+1})(y_n^{g+1}) + t_{mn}] = 0,
	\]
	which is the image of $[z_m^i, z_n^i + t_{mn}] = 0$ for $i = \bar 2$.
	\item $\sum_{1\leq a\leq g}[x_m^a, y_m^a] + \sum_{p\neq m} t_{pm} + z_m^1 + z_m^2 + (1-g)t_{mm} = 0$: We have
	\begin{align*}
		&\sum_{1\leq a\leq g}[x_m^a, y_m^a] + \sum_{p\neq m} t_{pm} + \phi(x_m^{g+1})(y_m^{g+1}) - \phi(-x_m^{g+1})(y_m^{g+1}) - t_{mm} + (1-g)t_{mm}\\
		 &=\sum_{1\leq a\leq g}[x_m^a, y_m^a] + \sum_{p\neq m} t_{pm} +[x_m^{g+1}, y_m^{g+1}] - t_{mm} + (1-g)t_{mm}\\
		 &= 0.
	\end{align*}
\end{itemize}
This completes the proof of (1).

\noindent (2) It is enough to check on the generators $t_{mn}, z_m^i$ and $v_m$, and it is obvious for $t_{mn}$ and $v_m$. For $z_m^i$ with $i = \bar 1$, Lemma \ref{lem:lem3} gives
\begin{align*}
	\mu_{g;M}(z_p^{\bar 1})^{p\mapsto mn} &= \phi(x_m^{g+1} + x_n^{g+1})(y_m^{g+1} + y_n^{g+1}) - \frac{t_{mm} + 2t_{mn} + t_{nn}}2\\
	&= \phi(x_m^{g+1})(y_m^{g+1}) + \phi(x_n^{g+1})(y_n^{g+1}) + t_{mn} - \frac{t_{mm} + 2t_{mn} + t_{nn}}2\\
	&= \mu_{g;M}(z_m^{\bar 1} + z_n^{\bar 1})\\
	&= \mu_{g;M}((z_p^{\bar 1})^{p\mapsto mn}).
\end{align*}
In addition, we have $\mu_{g;M}(z_p^{\bar 1})^{p\mapsto \varnothing} = 0 = \mu_{g;M}((z_p^{\bar 1})^{p\mapsto \varnothing})$. Since every map $\phi\colon M \to M'$ is decomposed as a sequence of maps of the forms $p\mapsto mn$ and $p\mapsto \varnothing$, this shows $\phi^*(\mu_{g;M}(z_p^{\bar 1})) = \mu_{g;M}(\phi^*(z_p^{\bar 1}))$ for any $\phi$. Applying the automorphism of $\mathfrak{t}^f_{g+1; M}$ above also shows the case $i = \bar 2$. Finally, (3) is clear.\qed\\

\small
\bibliographystyle{alphaurl}
\bibliography{glas.bib}

\end{document}